\documentclass[english, 11pt]{amsart}
\usepackage{graphicx}
\usepackage{bm}

\makeatletter
 \theoremstyle{plain}
\newtheorem{thm}{Theorem}[subsection]
\newtheorem{taggedthmx}{Theorem}
\newenvironment{taggedthm}[1]
 {\renewcommand\thetaggedthmx{#1}\taggedthmx}
 {\endtaggedthmx}
\theoremstyle{plain}
  \newtheorem{prop}[thm]{Proposition}
\theoremstyle{plain}

\theoremstyle{plain}
 \newtheorem{lemma}[thm]{Lemma}
\theoremstyle{plain}

\theoremstyle{plain}
\newtheorem{cor}[thm]{Corollary}

\theoremstyle{definition}
  \newtheorem{defn}[thm]{Definition}
 \theoremstyle{definition}

  \newtheorem*{question*}{Question}
\theoremstyle{remark}
\newtheorem{rmk}[thm]{Remark}
\numberwithin{equation}{section}

\usepackage{amsmath}
\usepackage{amssymb}
\usepackage{amscd}
\usepackage{amsthm}
\usepackage{array}
\usepackage[arrow,matrix,tips]{xy}

\usepackage{stmaryrd}
\usepackage{xcolor}
\usepackage{multicol}
\usepackage{enumitem}
\usepackage{hyperref}
\usepackage{wrapfig}
\usepackage{tikz-cd}

\pdfpageheight\paperheight
\pdfpagewidth\paperwidth
\newcommand{\Z}{\mathbb{Z}}

\newcommand{\Q}{\mathbb{Q}}
\newcommand{\Qbar}{{\overline{\Q}}}
\newcommand{\QQ}{\mathbb{Q}}
\newcommand{\Qp}{{\QQ_p}}
\newcommand{\Qpbar}{\overline{\QQ}_p}

\newcommand{\Oh}{\mathcal{O}}
\newcommand{\F}{\mathbb{F}}
\newcommand{\Fp}{\F_p}
\newcommand{\Fpbar}{\overline{\F}_p}
\newcommand{\N}{\mathbb{N}}

\newcommand{\T}{\mathbb{T}}

\newcommand{\fC}{\mathfrak{C}}

\newcommand{\fP}{\mathfrak{P}}
\newcommand{\fQ}{\mathfrak{Q}}

\newcommand{\fm}{\mathfrak{m}}
\newcommand{\fn}{\mathfrak{n}}
\newcommand{\fp}{\mathfrak{p}}
\newcommand{\fq}{\mathfrak{q}}
\newcommand{\fa}{\mathfrak{a}}

\newcommand{\bA}{\mathbb{A}}

\newcommand{\cC}{\mathcal{C}}
\newcommand{\cD}{\mathcal{D}}

\newcommand{\cH}{\mathcal{H}}

\newcommand{\cL}{\mathcal{L}}

\newcommand{\cO}{\mathcal{O}}

\newcommand{\cS}{\mathcal{S}}
\newcommand{\cT}{\mathcal{T}}

\newcommand{\cW}{\mathcal{W}}
\newcommand{\cX}{\mathcal{X}}

\newcommand{\cZ}{\mathcal{Z}}

\newcommand{\spz}{\mathrm{sp}}

\newcommand{\Zp}{\mathbb{Z}_p}

\newcommand{\cycl}{{\operatorname{cycl}}}
\newcommand{\latt}{\Theta}
\newcommand{\lattbar}{\overline{\Theta}}

\newcommand{\Gal}{\mathrm{Gal}}
\newcommand{\Hom}{\mathrm{Hom}}

\newcommand{\Res}{\mathrm{Res}}
\newcommand{\Ind}{\mathrm{Ind}}

\newcommand{\End}{\mathrm{End}}

\newcommand{\GL}{\mathrm{GL}}
\newcommand{\PGL}{\mathrm{PGL}}
\newcommand{\Gm}{\mathbb{G}_m}

\newcommand{\Spec}{\operatorname{Spec}}
\newcommand{\mSpec}{\operatorname{maxSpec}}

\newcommand{\Frob}{\mathrm{Frob}}

\DeclareMathOperator{\et}{{\acute et}}

\DeclareMathOperator{\Mod}{Mod}

\DeclareMathOperator{\Sym}{Sym}

\DeclareMathOperator{\rig}{rig}

\DeclareMathOperator{\len}{len}
\DeclareMathOperator{\Frac}{Frac}
\DeclareMathOperator{\supp}{supp}

\DeclareMathOperator{\Ann}{Ann}

\DeclareMathOperator{\JH}{JH}

\newcommand{\rhobar}{{\ovl{\rho}}}
\newcommand{\rbar}{{\ovl{r}}}
\newcommand{\rbarss}{{\ovl{r}^{\rm ss}}}
\newcommand{\sigmabar}{\ovl{\sigma}}
\newcommand{\Rbar}{\ovl{R}}
\newcommand{\Sbar}{\ovl{S}}
\newcommand{\Mbar}{\ovl{M}}
\DeclareMathOperator{\Rep}{Rep}
\newcommand{\crys}{\mathrm{crys}}

\newcommand{\WD}{{\rm WD}}

\newcommand{\ovl}{\overline}
\newcommand{\ra}{\rightarrow}

\newenvironment{smallpmatrix}
  {\left(\mkern-2mu\begin{smallmatrix}}
  {\end{smallmatrix}\mkern-2mu\right)}
  
\newcommand{\Min}{\operatorname{Min}}
\newcommand{\rank}{\operatorname{rank}}
\newcommand{\aut}{\mathrm{aut}}
\newcommand{\seed}{\mathrm{seed}}

\newcommand{\Iw}{\mathrm{Iw}}

\DeclareMathOperator{\ur}{ur}

\DeclareMathOperator{\new}{new}
\newcommand{\dur}{d^{\ur}}
\newcommand{\diw}{d^{\Iw}}
\newcommand{\dnew}{d^{\new}}

\newcommand{\nSt}{\mathrm{nSt}}

\DeclareMathOperator{\NP}{NP}

\newcommand{\sm}{\mathrm{sm}}
\newcommand{\pro}{\mathrm{pro}}

\newcommand{\cts}{\mathrm{cts}}

\newcommand{\soc}{\operatorname{soc}}
\newcommand{\univ}{\operatorname{univ}}

\newcommand{\ver}{{\rm ver}}
\newcommand{\irr}{{\rm irr}}
\newcommand{\Htilde}{\widetilde{\mathrm{H}}}
\newcommand{\Ptilde}{\widetilde{\mathrm{P}}}

\newcommand{\Maut}{\operatorname{\mathit{M}_{\mathrm{aut}}}}
\newcommand{\Xbar}{\overline X}
\newcommand{\Zbar}{\overline Z}
\newcommand{\ind}{\operatorname{ind}}

\newcommand{\GZp}{\GL_2(\Zp)}
\newcommand{\GQp}{\GL_2(\Qp)}
\newcommand{\GFp}{\GL_2(\Fp)}
\newcommand{\OGZp}{\cO\llbracket \GZp \rrbracket}

\makeatother
\title{On the distribution of modular points on deformation spaces}

\author{Chengyang Bao}
\address{Chengyang Bao\\Department of Mathematics\\ Huxley Building\\South Kensington Campus\\Imperial College London\\London, SW7 2AZ\\UK}
\email{c.bao@imperial.ac.uk}

\author{John Bergdall}
\address{John Bergdall\\Department of Mathematical Sciences\\University of Arkansas\\ 850 W Dickson Street \\Fayetteville, AR 72701\\USA}
\email{bergdall@uark.edu}

\author{Brandon Levin}
\address{Brandon Levin\\Department of Mathematics\\ Rice University\\6100 Main Street\\Houston, Texas 77005\\USA}
\email{bl70@rice.edu}

\subjclass[2020]{11F33 (11F80, 11F85)}

\keywords{Galois representations, potentially semistable representations, automorphic points, Breuil--M\'ezard conjecture, ghost conjecture}
 
\begin{document}

\begin{abstract}
We study the distribution of modular forms on local deformation spaces of mod-$p$ Galois representations. We show an exact formula: the number of eigenforms on a component equals a weighted sum of the component's multiplicities along Breuil--M\'ezard cycles, together with global seed data defined in low weight and small conductor. The analysis is based on commutative algebraic properties of patched modules. Applying the  analysis to local analogues of patched modules, and using the recent proof of the ghost conjecture, we also prove a lower bound on the number of components on crystalline deformation spaces for local mod-$p$ Galois representations that are reducible and sufficiently generic. In the case of non-split reducible representations, our bound implies the number of formally smooth components grows linearly in terms of Hodge--Tate weights.
\end{abstract}

\maketitle

\tableofcontents

\section{Introduction}

Let $p$ be an odd prime. This article focuses on the interaction between eigenforms and their $p$-adic Galois representations. Before the main theorems, we briefly provide  context.

\begin{figure}[htp]
\includegraphics[scale=0.82]{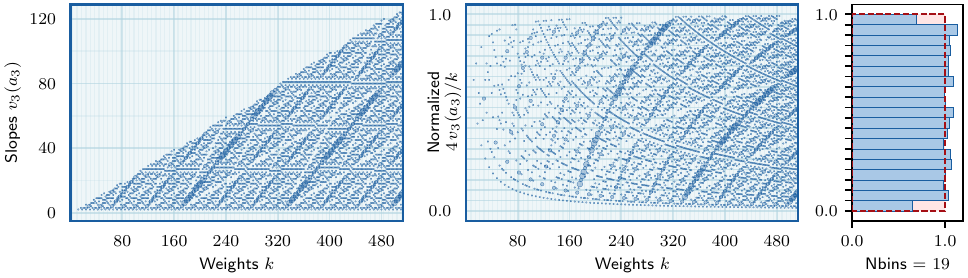}
\caption{Illustration of Gouv\^ea's distribution for $p = 3$ and $N = 1$. Left: Scatter plot of $v_3(a_3(f))$ for eigenforms of weight $k \leq 512$. Middle: Scatter plot of Gouv\^ea's normalized data. Right: Projection of normalized data onto a histogram.}
\label{fig:intro_gouvea}
\end{figure}

\subsection{Context} \label{subsec:context}
Consider eigenforms $f$ of a fixed level $N$ that is coprime to $p$. Their $p$-th Hecke eigenvalues $a_p(f)$ are algebraic integers, and so one can ask how $f \mapsto a_p(f)$ distributes in the $p$-adic unit disc as the weight of $f$ varies. 

The coarsest measurement of $a_p(f)$ is its {\em slope} $v_p(a_p(f))$, where $v_p(-)$ is the $p$-adic valuation on $\Qpbar$. Already slopes have interesting statistical properties. For instance, Gouv\^ea observed in \cite{Gouvea-WhereSlopesAre} that the normalized slopes $\frac{p+1}{k}v_p(a_p(f))$ seem to evenly distribute in $[0,1]$ as $k\rightarrow \infty$. See Figure~\ref{fig:intro_gouvea}. It is natural to group eigenforms by their mod-$p$ Galois representations and consider the distribution of slopes among  eigenforms with a fixed mod-$p$ Galois representation $\rhobar$, which we refer to as $\rhobar$-slopes. Liu, Truong, Xiao, and Zhao (\cite{LTXZ-GhostProof}) proved the $\rhobar$-slopes evenly distribute, if $\rhobar$ satisfies certain assumptions, as an outcome of their proof of the {\em ghost conjecture} (\cite{BergdallPollack-GhostPaperShort,BergdallPollack-GhostPaper-II}), which predicts slopes based on only elementary combinatorics.

We more generally study $f \mapsto a_p(f)$ with a fixed $\rhobar$ and fixed level $N$ as follows. Assume that $\rbar = \rhobar|_{\Gal(\Qpbar/\Qp)}$ has only scalar endomorphisms (just in the introduction). Let $X_{\rbar}$ be the universal {\em local} deformation space. Kisin (\cite{kisin2008potentially}) defined a closed subscheme $X_{\rbar,\crys}^k \subseteq X_{\rbar}$ whose generic fiber $\cX_{\rbar,\crys}^k$ parametrizes crystalline lifts with Hodge--Tate weights $\{0,k-1\}$. Since $p\nmid N$, the $p$-adic Galois representation $\rho_f:\Gal(\Qbar/\Q)\rightarrow \GL_2(\Qpbar)$ attached to an eigenform $f$ is crystalline at $p$ with Hodge--Tate weights $\{0,k-1\}$. So, weight $k$ eigenforms define {\em modular points} on $\cX_{\rbar,\crys}^k$. In fact, there exists $a_p:\cX_{\rbar,\crys}^k\rightarrow \bA^1$ interpolating $a_p(f)$ at the modular points, making modular points a useful way to study $f \mapsto a_p(f)$.

The challenge is that we know little about the deformation spaces upon which the modular points live. For instance, each generic fiber $\cX_{\rbar,\crys}^k$ is smooth, but relatively little is known about its irreducible components for arbitrary weight. Our main results address the following foundational questions:
\begin{enumerate}[label=(\arabic*)]
\item How many modular points lie on a fixed component in $X_{\rbar,\crys}^k$?\label{q:how_many_pts}
\item How many components does $X_{\rbar,\crys}^k$ have?\label{q:how_many_Z}
\end{enumerate}
The first is a local-global question in the Langlands program, while the second is purely local. Note that every component supports a modular point due to the landmark modularity results of Kisin (\cite{Kisin-FontaineMazur}). Our Theorem \ref{thm:intro_count_pts}  answers \ref{q:how_many_pts} in terms of the mod-$p$ geometry of $X_{\rbar,\crys}^k$. Theorem \ref{thm:intro_count_comps} gives a lower bound for the answer to \ref{q:how_many_Z} for a large class of $\rbar$.

\subsection{Counting modular points}\label{subsec:intro_mod_pts}

We now fix a $\rhobar:\Gal(\Qbar/\Q) \rightarrow \GL_2(\Fpbar)$ that is odd and irreducible. Let $N=N(\rhobar)$ be the (prime to $p$) Artin conductor, so $\rhobar$ is modular of level $N$ by Serre's conjecture. An eigenform $f$ is a {\em weight $k$ modular lift of $\rhobar$} if $f$ is a weight $k$ eigenform of level $N$ such that $\rhobar_f \simeq \rhobar$. Given $k$ and a component $Z \subseteq X_{\rbar,\crys}^k$, we aim to find a formula for
\begin{equation*}
N_{\aut,\rhobar}(Z) = \# \{\text{weight $k$ modular lifts $f$ of $\rhobar$ such that ${\rho_f}|_{\Gal(\Qpbar/\Qp)} \in Z$}\}.
\end{equation*}

Our formula uses two ingredients, both depending on the concept of a Serre weight. Recall, a Serre weight is a finite-dimensional, irreducible, $\Fp$-linear representation of $\GL_2(\Fp)$. The isomorphism classes are represented by the following finite list $\sigmabar = \sigmabar_{m,n} = \Sym^{n}(\Fp^2)\otimes{\det}^m$ where $0 \leq n \leq p-1$ and $0 \leq m \leq p-2$. Each local $\rbar$ has an associated list of Serre weights $W(\rbar)$; see \cite[Theorem 3.17]{BuzzardDiamondJarvis-SerresConjecture} for the  recipe.

The first ingredient for our formula is ``seed'' counts, depending on $\sigmabar = \sigmabar_{m,n}$, given by
\begin{equation*}
N_{\seed,\rhobar}(\sigmabar) = \# \{\text{weight $n+2$ modular lifts $f$ of $\rhobar\otimes \omega^{-m}$}\}.
\end{equation*}
These seeds count the number of modular lifts of $\rhobar$ up to twist to weights that are small relative to $p$.  For context, the weight part of Serre's conjecture implies that if $N_{\seed,\rhobar}(\sigmabar) > 0$, then $\sigmabar \in W(\rbar)$.

Although we know little about the components of $X_{\rbar,\crys}^k$, the {\em geometric Breuil--M\'ezard conjecture} (\cite{EmertonGee2014Geometric}) gives a rich description of the special fiber $\Xbar_{\rbar,\crys}^k$. To be precise, let $\cZ_2(\Xbar_{\rbar})$ be the abelian group of two-dimensional cycles on $\Xbar_{\rbar}$. It contains the cycle class $[\Xbar_{\rbar,\crys}^k]$ defined by the special fiber $\Xbar_{\rbar,\crys}^k\subseteq \Xbar_{\rbar}$. \footnote{In the body of the paper, we use the notation $Z_d(M)$ for the cycle associated to a module as opposed to the bracket notation.} For each $\sigmabar \in W(\rbar)$, it also contains a canonically defined {\em Breuil--M\'ezard cycle} $\cC(\sigmabar)$. One statement of the Breuil--M\'ezard conjecture is that for any $k\geq 2$ we have
\begin{equation}\label{eqn:BM_expansion_total}
[\Xbar_{\rbar,\crys}^k] = \sum_{\sigmabar \in W(\rbar)} \underset{\text{Jordan--H\"older mult.}}{\underbrace{(\Sym^{k-2}(\Fp^2) : \sigmabar)}} \cdot \cC(\sigmabar) \;\;\;\;\; (\text{as cycles on $\Xbar_{\rbar}$}).
\end{equation} 

Our formula's second ingredient is that such expansions exist component by component. Indeed, for every $k$, $\cZ_2(\Xbar_{\rbar,\crys}^k) \subseteq \cZ_2(\Xbar_\rbar)$ lies in the span of the
collection of $\cC(\sigmabar)$ (Theorem \ref{thm:main_cycle_exp}). Thus, the special fiber $\Zbar$ of an irreducible component $Z \subseteq X_{\rbar,\crys}^k$  has a {\em Breuil--M\'ezard expansion}
\begin{equation}\label{eqn:Zbar_expansion}
[\Zbar] = \sum_{\sigmabar \in W(\rbar)} a_{\sigmabar}(\Zbar)\cdot \cC(\sigmabar) \;\;\;\;\;\; (a_{\sigmabar}(\Zbar) \in \Z).
\end{equation}
The coefficients $a_{\sigmabar}(\Zbar)$ need not be unique, since distinct Serre weights may give rise to the same Breuil--M\'ezard cycle. Theorem \ref{thm:intro_count_pts} below holds for any choice of expansion in \eqref{eqn:Zbar_expansion}.
The expansion is not a formal consequence of the Breuil--M\'ezard conjecture. It requires an understanding of the formal branching behavior both in characteristic $p$ and mixed characteristic.  

Our formula for $N_{\aut,\rhobar}(Z)$ is given by the following theorem. The assumption $\rhobar|_{\Gal(\Qbar/\Q(\zeta_p))}$ is irreducible is the Taylor--Wiles assumption.

\begin{taggedthm}{A}[Theorem \ref{thm:intext_minimal_level}]\label{thm:intro_count_pts}
Assume $\rhobar|_{\Gal(\Qbar/\Q(\zeta_p))}$ is irreducible. Then, for any $k\geq 2$ and any irreducible component $Z \subseteq X_{\rbar,\crys}^k$,
\begin{equation}\label{eqn:expansion}
N_{\aut,\rhobar}(Z) = \sum_{\sigmabar \in W(\rbar)} a_{\sigmabar}(\overline Z)\cdot N_{\seed,\rhobar}(\sigmabar).
\end{equation}
\end{taggedthm}

\begin{rmk}
In the introduction, we simplified the setup to give the cleanest version of Theorem \ref{thm:intro_count_pts}. In the paper, we allow any local $\rbar$, arbitrary $p$-adic Hodge types, and general types at an arbitrary finite set of primes. See Theorems \ref{thm:fixed_type} and  \ref{thm:intext_minimal_level} for the more general statements. These theorems use a version of \eqref{eqn:Zbar_expansion} for $\ell \neq p$ local deformation rings. Also, for certain exceptional $\rbar$, the Breuil--M\'ezard cycles have to be modified.
\end{rmk}

\begin{rmk}  When  $W(\rbar)$ has size two, one can ask whether the seed data is balanced, i.e., the same for both weights. We have examples showing this need not be the case (see Remark~\ref{rmk:global_seed_data}). By choosing different globalizations of the same local representation, one can exploit this imbalance to obtain concrete local information about the coefficients $a_{\sigmabar}(\overline Z)$.  We illustrate this procedure in Section~\ref{subsec:illustrative_example}. 
\end{rmk}

\begin{rmk} The multiplicity formula underlying Theorem~\ref{thm:intro_count_pts} which connects point counts to mod $p$ geometry naturally extends to other patching settings beyond ${\GL_2}_{/\Q}$ (see Remark~\ref{rmk:formal_branching} and Theorem~\ref{thm:wpf_dist_text}).
\end{rmk}

We prove Theorem \ref{thm:intro_count_pts} as stated. However, we can also describe the theorem a second way. We thank Toby Gee for encouraging us to include this perspective. 

Let $\mathcal{Z}_{\crys}(X_{\rbar})$ be the free abelian group generated by all the geometrically irreducible components of $X_{\rbar,\crys}^{k}$ for all integers $k\ge 2.$  Let 
$\cZ_{\mathrm{BM}}(\Xbar_{\rbar})  \subseteq \cZ_2(\Xbar_\rbar)$ denote the subgroup generated by $\{ \cC(\sigmabar) \}$. By the above discussion, there is a homomorphism
$${\rm sp}:\mathcal{Z}_{\crys}(X_\rbar)\to \mathcal{Z}_{\mathrm{BM}}(\Xbar_\rbar)$$
induced by taking the cycle of the special fiber.  
We may then consider $N_{\aut,\rhobar}$ as a group homomorphism $N_{\aut,\rhobar} : \cZ_{\crys}(X_{\rbar}) \rightarrow \Z$, with a domain that is an infinitely generated free abelian group. We have the following reformulation of Theorem \ref{thm:intro_count_pts}:

\begin{taggedthm}{A$'$}\label{thm:intro_count_pts_2}
Assume $\rhobar|_{\Gal(\Qbar/\Q(\zeta_p))}$ is irreducible. Let $$N_{\seed, \rhobar}:\mathcal{Z}_{\mathrm{BM}}(\Xbar_\rbar)\to\Z$$ 
be the homomorphism with $N_{\seed, \rhobar}(\cC(\sigmabar)) = N_{\seed,\rhobar}(\sigmabar)$. Then the following diagram commutes: $$\begin{tikzcd}
    \mathcal{Z}_{\crys}(X_\rbar) \arrow[r,"N_{\aut,\rhobar}"]\arrow[d,"{\rm sp}"']& \Z\\
    \mathcal{Z}_{\mathrm{BM}}(\Xbar_\rbar) \arrow[ur,"N_{\seed,\rhobar}"']& 
    \end{tikzcd}.$$
\end{taggedthm}

The phrasing of Theorem \ref{thm:intro_count_pts_2} emphasizes that $N_{\aut,\rhobar}(-)$ depends just on geometric specialization and the {\em finite} data encoding $N_{\seed,\rhobar}(-)$. In fact, our more general Theorems \ref{thm:fixed_type} and \ref{thm:intext_minimal_level} use that every {\em prime} cycle in the support of a Breuil--M\'ezard cycle lies in the image of $\spz$, i.e., can be written as a linear combination of cycles coming from characteristic zero. They also use an analogue when $\ell \neq p$. We are not sure what to expect beyond the cases covered here, see Remarks~\ref{rmk:cycles}~and~\ref{rmk:BMgen}.

\subsection{Counting crystalline components}\label{subsec:counting_components}
The goal of Theorem \ref{thm:intro_count_pts} is to determine where the modular points lie on the crystalline deformation spaces. The theorem is valid whether there is just one component or many. It is widely believed, however, that there are many components and  that the number of them should grow with the weight. In fact, we show that the number of components that are themselves formally smooth grows linearly in the weight $k$ for a wide class of $\rbar$.

To set notation, let $I_{\Qp} \subseteq \Gal(\Qbar_p/\Q_p)$ be the inertia subgroup and $c^{\mathrm{sm}}_{\rbar}(k)$ be the number of {\em formally smooth} components on $X_{\rbar,\crys}^k$.

\begin{taggedthm}{B}[Theorem \ref{thm:count_body}]\label{thm:intro_count_comps}
Assume $p > 7$ and $\rbar$ is non-split and reducible such that
\begin{equation*}
\rbar|_{I_{\Qp}} \simeq \begin{pmatrix} \omega^{n+1} & \ast \\ 0 & 1 \end{pmatrix} \otimes \omega^m
\end{equation*}
with $2 \leq n \leq p-5$. Then, for every $k\geq 2$, we have
\begin{equation*}
c^{\mathrm{sm}}_{\rbar}(k) \geq \left( 1 - \frac{2}{p^{c_n-1}}\cdot \frac{1}{(1-p^{-(\frac{p-3}{2})})^2} + \epsilon(k) \right) \cdot (\Sym^{k-2}(\Fp^2): \sigmabar_{m,n})
\end{equation*} 
where $c_n = \lceil \frac{\min(n+2,p-1-n)}{2}\rceil$ and $\epsilon(k) = O(\frac{\log(k)^2}{k})$ as $k \rightarrow \infty$.
\end{taggedthm}

The precise statement here may be summarized as saying the majority of the components are formally smooth.  More specifically, in the theorem's context, $\rbar$ has one Serre weight $\sigmabar =\sigmabar_{m,n}$, and $\cC(\sigmabar)$ is the unique prime top-dimensional cycle on $\Xbar_{\rbar,\crys}^k$. Thus $c_{\rbar}^{\mathrm{sm}}(k) \leq (\Sym^{k-2}(\Fp^2):\sigmabar)$, by \eqref{eqn:BM_expansion_total}, and Theorem \ref{thm:intro_count_comps} implies the proportion of formally smooth components is at least roughly $1-\frac{2}{p}$ as $k\rightarrow \infty$. It would be interesting to determine whether the proportion converges to $1$.

\begin{rmk}
The restrictions to $p > 7$, and on the shape of $\rbar$, arise from our use of the ghost conjecture mentioned in Section \ref{subsec:context}. See Section \ref{subsec:thmB_comp} also for comments on related work.
\end{rmk}

\begin{rmk}
We establish an analogous result for framed crystalline deformation rings of split reducible $\rbar$, with the same genericity assumption on $n$ (Theorem~\ref{thm:split_rbar}). In this case, most components are formal annuli up to formally smooth factors: each has a coordinate ring isomorphic to a formal power series ring over
$
\mathcal O\llbracket x,y \rrbracket/(xy-\varpi^\nu),
$
for some $\nu\geq 1$ (for some $\cO, \varpi$ as below). We deduce this from Theorem~\ref{thm:intro_count_comps} by comparing deformation rings of split and non-split
representations with the same semisimplification, by a slight extension of
ideas and results from \cite{Kisin-FontaineMazur,Paskunas2017_2adicdeformations}.
\end{rmk}

\subsection{Local application of Theorem \ref{thm:intro_count_pts}}\label{subsec:illustrative_example}

Before sketching the proofs, we illustrate how to use global calculations and Theorem \ref{thm:intro_count_pts} to calculate the cycle class defined by a component of a local deformation ring. This {\em ad hoc} calculation complements the systematic analysis of Theorem \ref{thm:intro_count_comps}. The idea here is to play two examples of Theorem \ref{thm:intro_count_pts} off one another.

\begin{wrapfigure}{R}{0.60\textwidth}
\centering
\includegraphics[scale=.15]{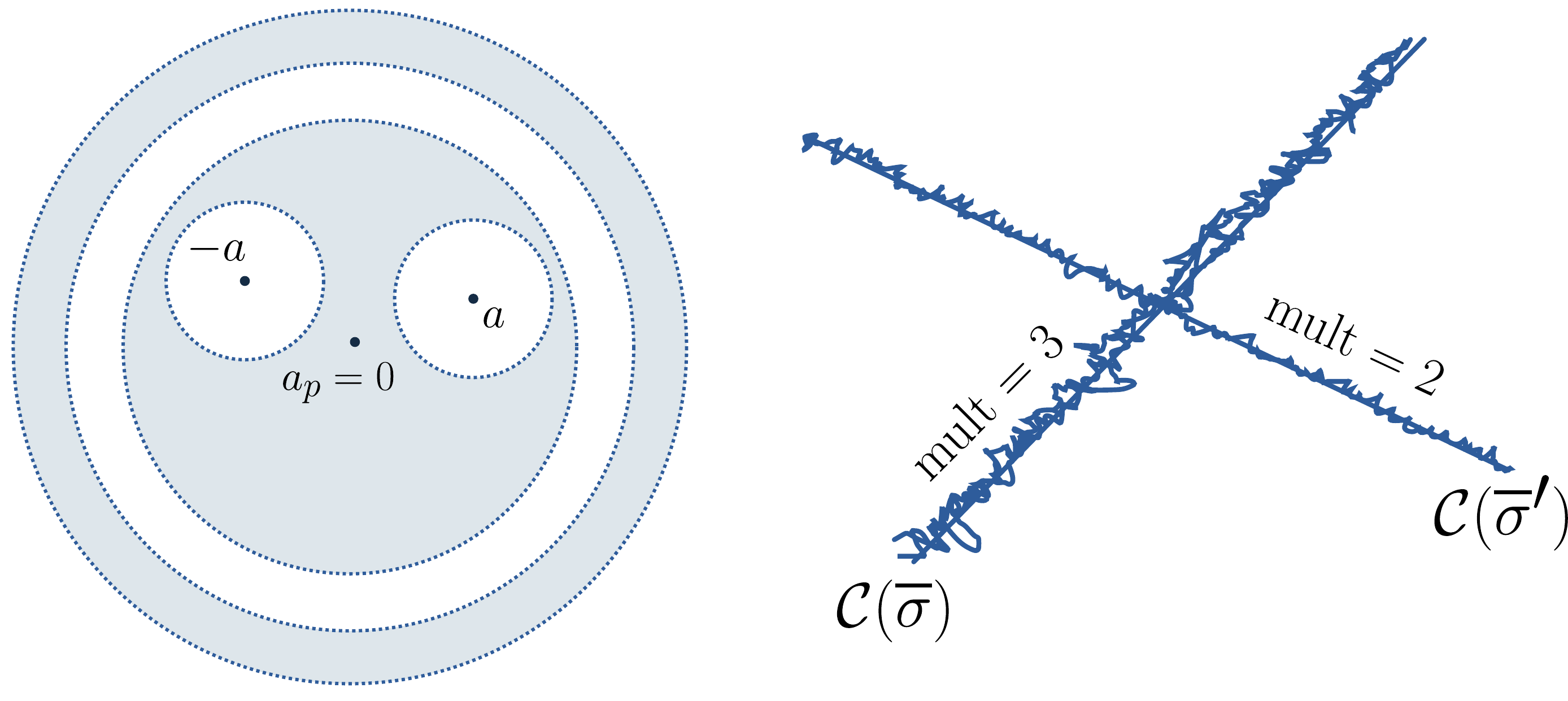}
\caption{Left: Image of $\cX_{\rbar,\crys}^{k=28,\rig}$ in $\cD$. Right: The special fiber $\Xbar_{\rbar,\crys}^{k=28}$.}
\label{fig:single_fig}
\end{wrapfigure}

Let $p = 5$ and let $\rbar = \ind(\omega_2^3)$. We slightly modify the prior discussion by (i) assuming we have fixed cyclotomic determinants, reducing all geometric dimensions by one, and (ii) treating the $a_p$-map as a rigid analytic function $a_p : \cX_{\rbar,\crys}^{k,\rig} \rightarrow \cD$, where $\cD$ is the $p$-adic unit disc. It is an open immersion onto its image, and Rozensztajn (\cite{Rozensztajn-2dlocus}) developed a computer algorithm to calculate the image of $a_p$ inside $\cD$.  

We now further fix $k = 28$. In Section 6.2(b) of {\em op.\ cit.}, Rozensztajn explains that $X_{\rbar,\crys}^{k=28}$ has two irreducible components whose images are the annulus and twice-punctured disc shaded in the left part of  Figure \ref{fig:single_fig}. The explicit points of the annulus are $a_p(Z_1^{\rig}) = \{0 < v_p(a_p) < 1\}$, while the twice-punctured disc is
\begin{equation*}
a_p(Z_2^{\rig}) = \{x\in\cD \mid v_p(x)>2,\ v_p(x-a)<4,\ v_p(x+a)<4\}, \qquad a=4p^3+p^4.
\end{equation*}

We now seek to calculate $[\Zbar]$ for each $Z=Z_1$ and $Z_2$. The Serre weights of $\rbar$ are $\sigmabar = \Sym^2(\Fp^2)$ and $\sigmabar' = \sigmabar\otimes{\det}^2$, and $\cC(\sigmabar)$ and $\cC(\sigmabar')$ are one-dimensional prime cycles on $\Xbar_{\rbar,\crys}^{k=28}$. Using  \eqref{eqn:BM_expansion_total} we see that $[\overline X_{\rbar,\crys}^{k=28}] = 3\cC(\sigmabar) + 2\cC(\sigmabar')$; we illustrate this in the right-hand part of Figure \ref{fig:single_fig}. Since $a_p(Z_1^{\rig})$ is an annulus, a natural guess is $[\Zbar_1] = \cC(\sigmabar) + \cC(\sigmabar')$, which would mean $[\Zbar_2] = 2\cC(\sigmabar) + \cC(\sigmabar')$. This is what we confirm now. The following calculations were performed using the code posted at \cite{BergdallPollack-RhobarCode}.

\begin{figure}[htp] 
\centering
\includegraphics[scale=.18]{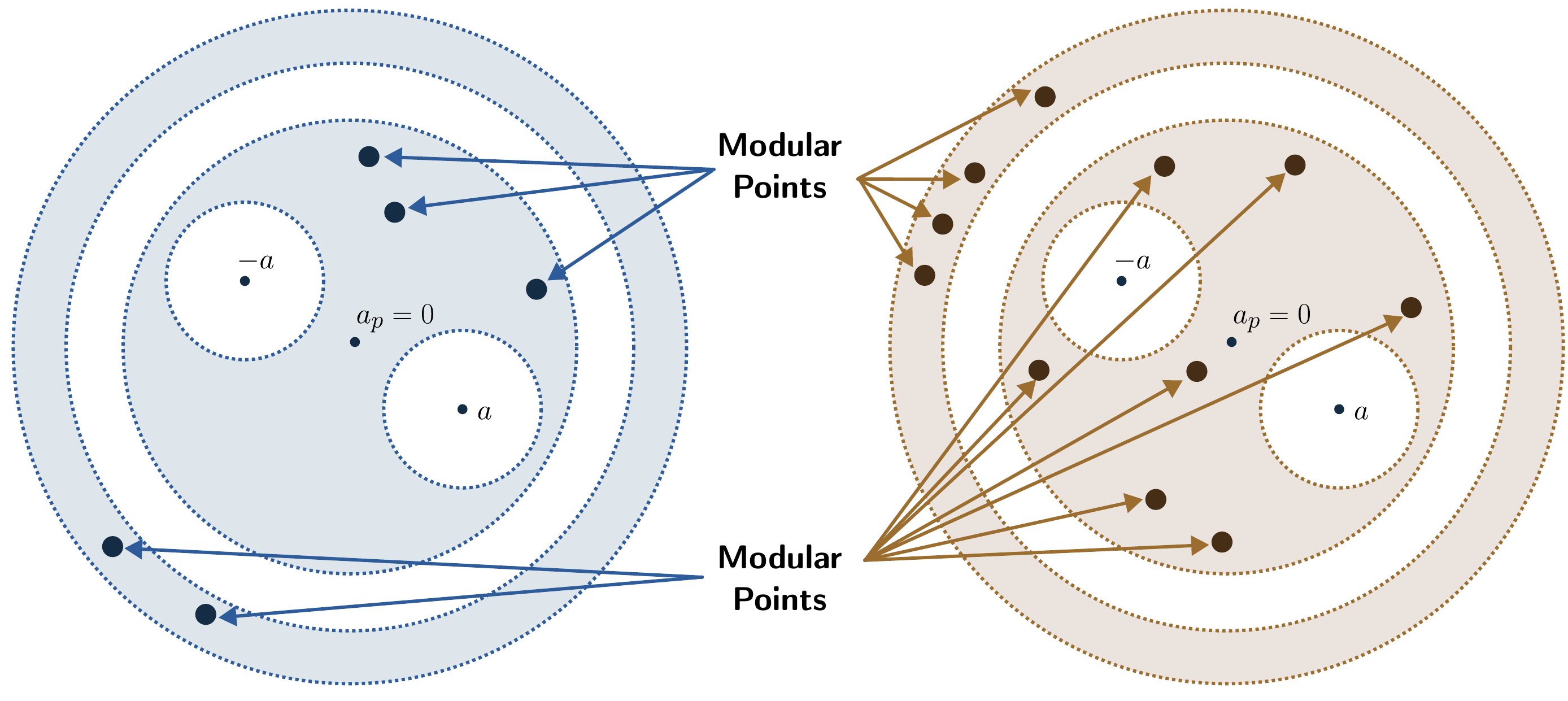}
\caption{Left: The modular points for $\rhobar_f$ of level $27$ and weight $k = 28$. Right: The modular points for $\rhobar_g$ of level $118$ and weight $k = 28$.}
\label{fig:points_fig_intro}
\end{figure}

We first choose a globalization $\rhobar_f$ of $\rbar$ that is attached to the modular form $f$ \cite[Newform 27.4.a.a]{lmfdb}. This representation $\rhobar_f$ satisfies the Taylor--Wiles condition and it has Artin conductor $N(\rhobar_f) = 27$. The computer calculations then show that
\begin{itemize}
\item  $N_{\seed,\rhobar_f}(\sigmabar) = N_{\seed,\rhobar_f}(\sigmabar')=1$, and
\item there are five modular lifts of $\rhobar_f$ to weight $k = 28$, whose slopes are $v_p(a_p) = \tfrac{1}{2}, \tfrac{1}{2}, 3, 3, 3$. 
\end{itemize}
Comparing with Figure \ref{fig:single_fig}, we see $N_{\aut,\rhobar_f}(Z_1) = 2$ and $N_{\aut,\rhobar_f}(Z_2) = 3$. See Figure \ref{fig:points_fig_intro} (left).

We can choose another globalization $\rhobar_g$ of $\rbar$ attached to the modular form $g$ \cite[Newform 118.4.a.a]{lmfdb}. This representation also satisfies the Taylor--Wiles condition and it has Artin conductor $N(\rhobar_g) = 118$. More briefly, we have:
\begin{itemize}
\item $N_{\seed,\rhobar_g}(\sigmabar) = 3$, while $ N_{\seed,\rhobar_g}(\sigmabar') = 1$.
\item There are eleven modular lifts of $\rhobar_g$ to weight $k=28$, and their slopes are $v_p(a_p) = \tfrac{1}{4}$ (four times), $v_p(a_p) = 3$ (six times), and $v_p(a_p) = 4$ (once). 
\end{itemize}
This time we find $N_{\aut,\rhobar_g}(Z_1) = 4$ and $N_{\aut,\rhobar_g}(Z_2) = 7$. See the right of Figure \ref{fig:points_fig_intro}. 

\begin{figure}[htp] 
\centering
\includegraphics[scale=.18]{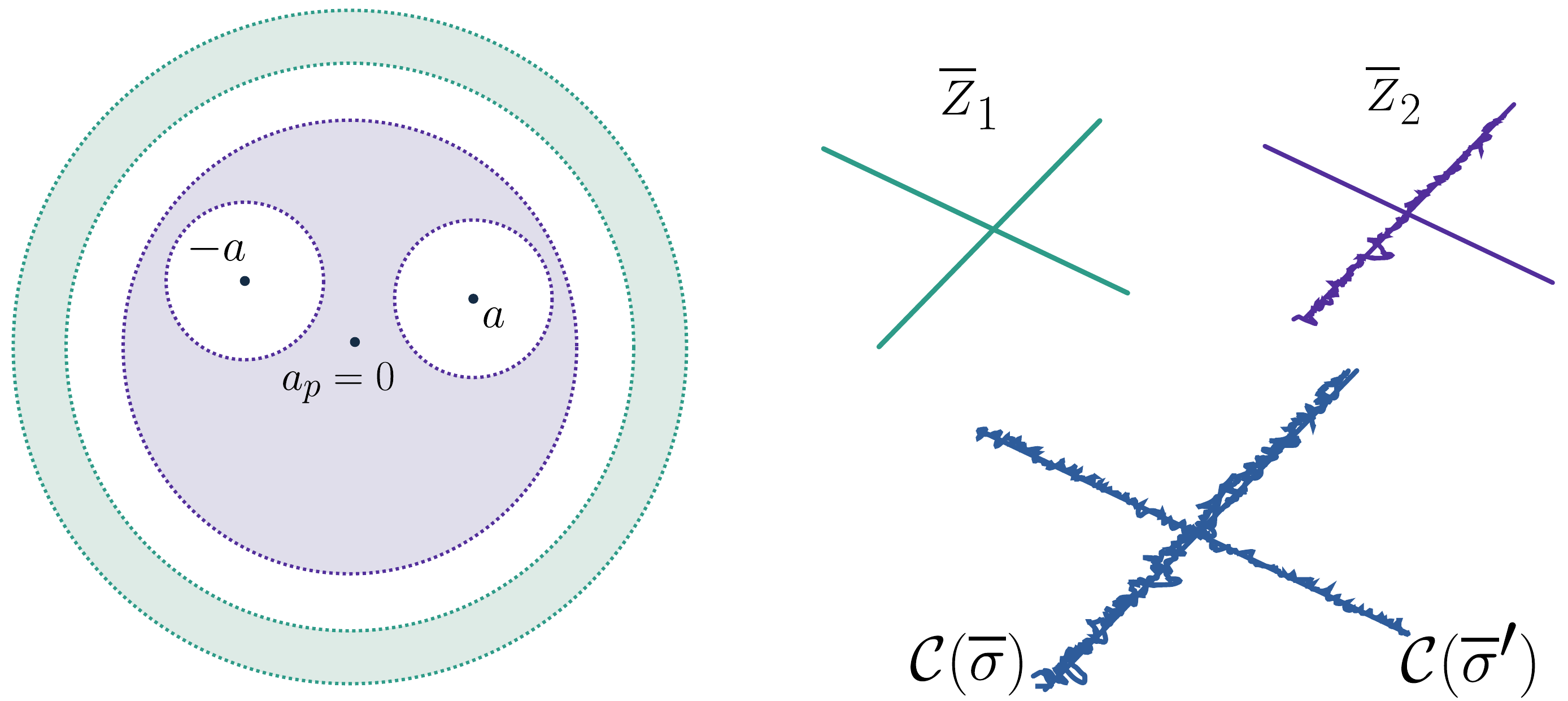}
\caption{Left: The components of $\cX_{\rbar,\crys}^{k=28,\rig}$ in $\cD$. Right: Special fibers of each component (above) and the total special fiber (below).}
\label{fig:comp_intro_2}
\end{figure}

Now write $Z = Z_1$ and $[\Zbar] = a\cC(\sigmabar) + b\cC(\sigmabar')$ with $a,b \in \Z$. Applying Theorem \ref{thm:intro_count_pts}, we have that $N_{\aut,\rhobar}(Z) = a N_{\seed,\rhobar}(\sigmabar) + bN_{\seed,\rhobar}(\sigmabar')$  for either $\rhobar_f$ or $\rhobar_g$. We thus find an overall implication
\begin{equation*}
[\Zbar_1] = a\cC(\sigmabar) + b\cC(\sigmabar') \implies 
\left\{\begin{aligned}
2 &= a + b;\\
4 &= 3a + b,
\end{aligned}\right.
\end{equation*}
which trivially implies that $a=b=1$. Thus $[\Zbar_1] = \cC(\sigmabar) + \cC(\sigmabar')$ (and $[\Zbar_2] = 2\cC(\sigmabar) + \cC(\sigmabar')$). We illustrated this in Figure \ref{fig:comp_intro_2}, in which the total special fiber is decomposed into the sub-cycles $[\Zbar_i]$.

\subsection{Sketch of proofs}\label{subsec:idea_of_proofs}
To sketch the proofs, we let $\cO$ be the ring of integers in a finite extension of $\Qp$, $\varpi$ be a uniformizer, and assume $\rhobar$ or $\rbar$ is defined over $\F = \cO/\varpi$. Let $R_{\rbar,\crys}^k$ be the crystalline deformation ring, so $X_{\rbar,\crys}^k = \Spec(R_{\rbar,\crys}^k)$ above. We use $X \mapsto \Xbar$ for reduction modulo $\varpi$.

\subsubsection*{Theorem \ref{thm:intro_count_pts}}
We use the Taylor--Wiles--Kisin patching method to count modular points as follows. For simplicity, suppose that patching gives 
\begin{equation*}
S_\infty:= \Oh\llbracket x_1, x_2 \rrbracket \to R_{\rbar,\crys}^{k}\curvearrowright M_\infty,
\end{equation*}
where the finite $R_{\rbar,\crys}^{k}$-module $M_\infty$ has generic rank one over $R_{\rbar,\crys}^{k}$ and is finite free over $S_\infty$. Killing the power series variables on $M_\infty$ recovers classical modular forms, and so the total number of modular points on $X_{\rbar,\crys}^k$ is equal to the $S_\infty$-rank of $M_\infty$. Since $S_\infty$ is regular, this rank equals the Hilbert--Samuel multiplicity $e_{S_\infty}(M_\infty)$. By the generic rank one property, and because $R_{\rbar,\crys}^k$ is $\cO$-flat, we conclude
\begin{equation}\label{eqn:total_point_count} 
    N_{\aut,\rhobar}(X_{\rbar,\crys}^k) = e_{\Sbar_\infty}(\Rbar_{\rbar,\crys}^k).
\end{equation} 

We show this point-counting formula extends to irreducible components $Z \subseteq X_{\rbar,\crys}^k:$
\begin{equation}\label{eqn:component_point_count}
    N_{\aut,\rhobar}(Z)=e_{\Sbar_\infty}(\Zbar).
\end{equation}
The argument for \eqref{eqn:total_point_count} does not apply directly to justify \eqref{eqn:component_point_count}, since the restriction of $M_\infty$ to $Z$ need not be free over $S_\infty$. However, both quantities in \eqref{eqn:component_point_count} are additive with respect to $Z$, and hence the total equality \eqref{eqn:total_point_count} means it suffices to prove $N_{\aut, \rhobar}(Z)\ge e_{\Sbar_\infty}(\Zbar)$ for each $Z$; we prove this essentially using upper semi-continuity of ranks. The formalism in commutative algebra (which is reused in proving Theorem \ref{thm:intro_count_comps}) is carried out in Section \ref{sec:hs_mults} (see especially Theorem \ref{thm:main_comm_alg}).

Once \eqref{eqn:component_point_count} is proven, we  expand $\Zbar$ in terms of Breuil--M\'ezard cycles $\cC(\sigmabar)$. By additivity, $e_{\Sbar_\infty}(\Zbar)$ becomes a linear combination of the multiplicities $e_{\Sbar_\infty}(\cC(\sigmabar))$, and then applying \eqref{eqn:total_point_count} in Serre weights identifies $e_{\Sbar_\infty}(\cC(\sigmabar))$ with $N_{\seed, \rhobar}(\sigmabar)$, proving Theorem \ref{thm:intro_count_pts}.

\begin{rmk}  \label{rmk:formal_branching}
The equality \eqref{eqn:component_point_count} generalizes to $n$-dimensional Galois representations, for components $Z$ containing at least one automorphic point, when the Taylor--Wiles--Kisin patching method is available. We explain this in Section \ref{sec:GLn}.  However, as mentioned earlier, to get the full generalization of Theorem \ref{thm:intro_count_pts}, even assuming automorphy lifting theorems and the Breuil--M\'ezard conjecture requires knowing more about formal branching behavior (see Remarks~\ref{rmk:cycles} and~\ref{rmk:BMgen}).
\end{rmk}

\subsubsection*{Theorem \ref{thm:intro_count_comps}}

The proof of our second theorem relies on the recent proof of the {\em ghost conjecture} (\cite{BergdallPollack-GhostPaperShort,BergdallPollack-GhostPaper-II}) by Liu, Truong, Xiao, and Zhao (\cite{LTXZ-LocalGhost, LTXZ-GhostProof}). This is where our assumptions on $\rbar$ arise. The original goal of the ghost conjecture is to predict the slopes of eigenforms, but the results we use from {\em op. cit.} are purely local. 

Namely, if $Z \subseteq X_{\rbar,\crys}^k$ is a component then $z\mapsto v_p(a_p(z))$ is constant on the generic fiber of $Z$; we write this constant value as $v(Z)$. Then, the local ghost theorem of {\em op.\ cit.}\ implies the set of values of $v(Z)$, as $Z$ ranges over the components in a fixed weight, is governed by the slopes of a truncated Newton polygon $\NP_{k}$ of the \emph{ghost series} $G(w_k, t)$ (see Section~5.2 for its definition), a relatively simple power series in $t$ constructed combinatorially from elementary formulas for counting modular lifts of $\rhobar$. One of our insights (Theorem \ref{thm:mult_count}) is an extension of the local ghost theorem that takes multiplicity into account. Specifically, for each weight $k$ and all rational numbers $v$, we show that
\begin{equation}\label{eqn:eZbar_mult}
\sum_{v(Z) = v} e(\Zbar) = \text{multiplicity of $v$ as a slope on $\NP_{k}$}.
\end{equation}
See Theorem \ref{thm:mult_count}. The equation \eqref{eqn:eZbar_mult} implies in particular that if $v$ is a multiplicity one slope on $\NP_{k}$, then there is a unique component $Z \subseteq X_{\rbar,\crys}^k$ with $v(Z) = v$ {\em and} that component is formally smooth. The proof of Theorem \ref{thm:intro_count_comps} thus reduces to estimating how many multiplicity one slopes there are on $\NP_{k}$. We leave the details of that calculation for Section \ref{subsec:ghost_proof}.

The proof of the purely local \eqref{eqn:eZbar_mult} goes as follows. What is shown in \cite{LTXZ-GhostProof} is that $\NP_k$ calculates the slopes of $a_p \in R_{\rbar,\crys}^k[1/\varpi]$ acting on a local analogue of the patched module, which was constructed by Pa\v{s}k\={u}nas (\cite{Paskunas2015BMConjecture}). The multiplicity of $v$ in \eqref{eqn:eZbar_mult} is thus the sum of the $N_{\aut}(Z)$, with $v(Z) = v$, for a suitable local version of $N_{\aut}(-)$. Our \eqref{eqn:eZbar_mult} is then justified using our commutative algebra formalism described above, which shows $e(\Zbar) = N_{\aut}(Z)$ in the local setting, in analogy with \eqref{eqn:component_point_count}.

\subsection{Related works}\label{subsec:thmB_comp}
Buzzard and Gee (\cite{BuzzardGee-Slopes}) previously promoted statistical problems on $p$-adic automorphic forms and Galois representations. Both of our theorems offer positive results in this direction.  But, Theorem \ref{thm:intro_count_pts} in particular seems to have not been previously anticipated. Our more general result that incorporates primes $\ell \neq p$, Theorem \ref{thm:fixed_type}, also complements recent work of Lang, Pollack, and Wake (\cite{LangPollackWake_LevelRaising}) on counting eigenforms that arise through level-raising congruences away from $p$. Their methods are not Galois-theoretic. See Remark \ref{rmk:langpollackwake} for further discussion.

In terms of Theorem \ref{thm:intro_count_comps}, the local ghost theorem in \cite{LTXZ-GhostProof} and our analysis in Section \ref{subsec:ghost_proof} are enough to establish that the number of components on $X_{\rbar,\crys}^k$ grows linearly with respect to $k$.
Therefore, Theorem \ref{thm:intro_count_comps}'s novelty is that the linear-in-$k$ growth is due to {\em formally smooth} components. Keep in mind this is only for $\rbar$ that are reducible and non-split. When $\rbar$ is split, Theorem \ref{thm:split_rbar} shows the majority of the components are formal annuli. Empirical evidence gathered by Rozensztajn (personal communication) points to a similar reality for irreducible $\rbar$.

In a recent paper, An (\cite{An_crystabelline}) establishes an analogue of Theorem \ref{thm:intro_count_comps} for crystabelline deformation spaces of principal series inertial type for which the ratio of the two characters is wildly ramified. In fact, he proves {\em every} component is formally smooth under exactly the assumptions of Theorem \ref{thm:intro_count_comps}. An's strategy overlaps with ours in that both apply the ghost conjecture. Deformation rings in this setting are generally better behaved than their crystalline counterparts. For instance, in An's setting, the rings are Cohen--Macaulay (\cite{HuPaskunas-DeformationRings}), but that is not true for crystalline ones (\cite{Sander2014HSMult}). We do not expect every component to be smooth in crystalline cases. An's work is compared to ours in Remark \ref{rmk:an_compare}.

\subsection{Organization}
Our paper is organized as follows. In Section \ref{sec:hs_mults},
we review Hilbert--Samuel multiplicities and cycles and prove
the main commutative algebra theorem
(Theorem~\ref{thm:main_comm_alg}). In Section \ref{sec:def_rings}, after reviewing local deformation rings in Section \ref{subsec:deformation_rings}, we prove the cycle expansion theorem (Theorem~\ref{thm:main_cycle_exp}).
We also establish a comparison of irreducible components needed for the split reducible case treated in Section 5.
In Section \ref{sec:count_modular}, we prove the modular point-counting
formula (Theorem~\ref{thm:fixed_type}) via Taylor--Wiles--Kisin
patching of the \'etale cohomology of modular curves.
The minimal-level formula (Theorem~\ref{thm:intext_minimal_level}) follows as a corollary.
In Section 5, we use the local ghost conjecture
(Section \ref{subsec:ghost_review}) and Pa\v{s}k\={u}nas modules
(Section \ref{subsec:paskunas}) to prove
Theorem~\ref{thm:count_body} and deduce the split reducible
case (Theorem~\ref{thm:split_rbar}).
Finally, Section \ref{sec:GLn} extends the multiplicity comparison
to the abstract framework of patching functors
(Theorem~\ref{thm:wpf_dist_text}).

\subsection{Notation and conventions}
We fix a finite extension $E/\Qp$ with ring of integers $\cO$,
a uniformizer $\varpi$, and residue field
$\F = \cO/\varpi\cO$. We allow $E$ to be enlarged when necessary. For any
$\cO$-module $M$, we write $\overline M = M/\varpi M$;
the same convention applies to $\cO$-algebras.

Let $\chi_{\cycl}:G_{\Q}\to\Zp^\times$ denote the $p$-adic
cyclotomic character, and let
$\omega:G_{\Q}\to\Fp^\times\subseteq\F^\times$
be its reduction modulo $p$. We use same notation for restrictions to local Galois group.

For $m\in\Z$ and $n\geq 0$, we write 
\[
\sigmabar_{m,n}
=
{\det}^m\otimes\Sym^n(\F^2)
\]
as an $\F$-linear representation of $\GL_2(\Fp)$. It depends on $m$ only modulo $p-1$. We call $\sigmabar_{m,n}$ a Serre weight if $0\le n\le p-1$. 
We also regard these as representations of $\GL_2(\Zp)$ by inflation. For a finite-dimensional $\F$-representation $V$ and a Serre weight $\sigmabar$, we write $(V:\sigmabar)$ for its Jordan--H\"older multiplicity in $V$. Representations defined over $\Fp$ are also regarded as $\F$-linear representations by extension of scalars, without changing the notation.

\subsection{Acknowledgements}

We thank Patrick Allen, Jiawei An, Andrea Dotto, Kalyani Kansal, Chandrashekhar Khare, Jaclyn Lang, Preston Wake, Liang Xiao, and Bin Zhao for helpful discussions and conversations related to this project. C.B.\ is especially grateful to her advisor, Frank Calegari, for his encouragement and guidance from the earliest stages of this project. She also thanks her mentor, Toby Gee, for many helpful discussions about this project (particularly those on Section~\ref{subsec:irred_components_of_pseudo_def_rings}). J.B.\  also thanks Robert Pollack for many discussions surrounding the distribution result in Theorem \ref{thm:intro_count_pts} and for collaborating on the kinds of calculations illustrated in Section \ref{subsec:illustrative_example}. Those calculations were carried out at the Max Planck Institute for Mathematics (Bonn) in 2021-22; we thank the Institute for its hospitality and computing resources.

C.B.\ was supported in part by Simons Collaboration on Perfection in Algebra, Geometry and Topology and National Science Foundation (NSF) grant DMS-2001097. J.B.\ was supported by NSF grant DMS-2302284 and a gift from the Simons Foundation (MPS-TSM-00713782). B.L.\ was supported by NSF grant DMS-2237237.

\subsection{AI Statement}
The main results and initial drafts of this work were completed in late 2025, without any use of LLMs. Later, LLMs were used for finding references, proofreading, and polishing the paper. C.B. was provided access to OpenAI models through the ChatGPT for Academic Researchers program.

\section{Commutative algebra}\label{sec:hs_mults}

This section is pure commutative algebra. Section \ref{subsec:cycles} reviews cycles and Hilbert--Samuel multiplicities. In Section \ref{subsec:mult_regular}, we prove Theorem \ref{thm:main_comm_alg}, which in practice relates Hilbert--Samuel multiplicities of special fibers of deformation rings to dimensions of spaces of modular forms.

\subsection{Cycles and multiplicities}\label{subsec:cycles}
Let $(A,\fm_A)$ be a local Noetherian ring with residue field $\F_A$. A morphism between such objects means a local morphism. Recall that a $d$-dimensional cycle on $\Spec(A)$ is a formal  $\Z$-linear combination
\begin{equation*}
Z = \sum_{\dim(A/\mathfrak{p}) = d}a_\mathfrak{p} [\mathfrak{p}] \;\;\;\;\;\;\; (a_{\fp} \in \Z)
\end{equation*}
where $\mathfrak{p}$ ranges over prime ideals of $A$ (of dimension $d$), and $a_{\fp} = 0$ for all but a finite number of $\fp$. Given $Z$, its support is the set of $\fp$ for which $a_{\fp} \neq 0$. We denote by $\mathcal{Z}_d(A)$ the abelian group of $d$-dimensional cycles on $\Spec(A)$ and $\cZ(A) = \bigoplus_d \cZ_d(A)$. If $M$ is a finitely generated $A$-module whose support has dimension $\leq d$, we define $Z_d(M) \in \cZ_d(A)$ to be
\begin{equation*}
    Z_d(M) :=  \sum_{\dim (A/\mathfrak{p}) = d} \len_{A_{\mathfrak{p}}}(M_{\mathfrak{p}}) [\mathfrak{p}].
\end{equation*}
We write $Z(M) = Z_d(M)$, with $d$ taken to be the dimension of the support of $M$.  Note that if $A \twoheadrightarrow R$ is a quotient,  there is a natural inclusion $\mathcal{Z}_d(R)\hookrightarrow \mathcal{Z}_d(A)$, and we consistently identify $\mathcal{Z}_d(R)$ with its image in $\mathcal{Z}_d(A)$. (For instance, in Section \ref{sec:def_rings}, $A$ could be a fixed universal deformation ring and $R$ could range over various quotients cut out by deformation conditions.)

A finitely generated $A$-module also has Hilbert--Samuel multiplicities (\cite[Section 14]{Matsumura-CommutativeRingTheory}). Namely, suppose $\fq\subseteq A$ is an $\fm_A$-primary ideal.  Writing $n=\dim(A)$, the Hilbert--Samuel multiplicity of $M$ with respect to $\mathfrak{q}$ is defined as 
\begin{equation*}
e_A(\mathfrak{q},M) := \lim_{t\to \infty} \frac{n!}{t^n}\len_A (M/\mathfrak{q}^{t+1}M).
\end{equation*}
The multiplicity is indeed a non-negative integer, positive if and only if the support of $M$ is (maximal) $n$-dimensional. If $A \rightarrow R$ is a finite morphism of local Noetherian rings of the same  dimension, then $\mathfrak{q}R$ is a $\mathfrak{m}_{R}$-primary ideal, and if $M$ is a finite $R$-module, we have
\begin{equation} \label{eqn:HS_mult_change_of_ring_of_same_dim}
  e_A(\mathfrak{q},M) = (\F_{R}:\F_A)e_{R}(\mathfrak{q}R,M).
\end{equation}
(Because the same relation holds at the level of lengths.)

Hilbert--Samuel multiplicities of finite modules can be calculated along top-dimensional cycle expansions (\cite[Theorem 14.7]{Matsumura-CommutativeRingTheory}). For later applications (see Section \ref{sec:count_modular}), we state this in a relative setting. Thus we make the following formal definition.

\begin{defn}\label{defn:S_mult_of_R_cycle}
Let $S \rightarrow A$ be a morphism of local Noetherian rings. Let $d = \dim(S)$ and $\fq \subseteq S$ be an $\fm_S$-primary ideal. Assume $Z = \sum a_\mathfrak{p} [\mathfrak{p}]\in \cZ_d(A)$ such that $A/\mathfrak{p}$ is a finite $S$-module for all $\mathfrak{p}$ in the support of $Z$.  Then, we define
\begin{equation*}
e_S(\mathfrak{q},Z) := \sum_{\dim (A/\mathfrak{p}) = d}a_\mathfrak{p} e_{S}(\mathfrak{q},A/\mathfrak{p}).
\end{equation*}
\end{defn}

It follows directly that if $Z_1$ and $Z_2$ both satisfy the condition in Definition \ref{defn:S_mult_of_R_cycle}, then 
\begin{equation*}
e_S(\mathfrak{q},Z_1 + Z_2) = e_S(\mathfrak{q},Z_1) + e_S(\mathfrak{q},Z_2).
\end{equation*}
\begin{prop}\label{prop:S_mult_R_module_and_R_cycle_are_equal}    Let $S \rightarrow A$ be a morphism of local Noetherian rings. Let $d = \dim(S)$ and $\fq$ be an $\fm_S$-primary ideal. Assume $M$ is a finitely generated $A$-module such that $R =  A / \Ann_A(M)$  is a finite $S$-module. Then
\begin{equation*}
e_S(\mathfrak{q},M) = e_S(\mathfrak{q},Z_d(M)).
\end{equation*}
\end{prop}

\begin{proof}
If $\dim R < d$, then both sides are zero. If $\dim R = d$, then under the identification of $\cZ_d(R)$ as a subgroup of  $\cZ_d(A)$, 
\begin{equation*}
Z_d(M) =\sum_{\dim (A/\mathfrak{p}) = d} \len_{A_\mathfrak{p}}(M_\mathfrak{p})[\mathfrak{p}]=\sum_{\dim (R/\mathfrak{p}) = d} \len_{R_\mathfrak{p}}(M_\mathfrak{p})[\mathfrak{p}].
\end{equation*}
Thus 
\begin{align*}
e_S(\mathfrak{q},Z_d(M)) &= \sum_{\dim (R/\mathfrak{p}) = d} \len_{R_\mathfrak{p}}(M_\mathfrak{p})e_S(\mathfrak{q},R/\mathfrak{p})\\
&= (\F_{R}:\F_S)\sum_{\dim (R/\mathfrak{p}) = d} \len_{R_\mathfrak{p}}(M_\mathfrak{p})e_{R}(\mathfrak{q}R,R/\mathfrak{p}) & \text{(by \eqref{eqn:HS_mult_change_of_ring_of_same_dim}).}\\
&= (\F_{R}:\F_S)e_{R}(\fq R, M) & \text{(by \cite[Theorem 14.7]{Matsumura-CommutativeRingTheory})}.
\end{align*}
Using \eqref{eqn:HS_mult_change_of_ring_of_same_dim} once more, $e_S(\fq, M)=(\F_R:\F_S)e_R(\fq R, M)$ which completes the proof.
\end{proof}

\subsection{Multiplicities over regular bases}\label{subsec:mult_regular}

In this section, we connect Hilbert--Samuel multiplicities to ranks in a mixed characteristic setup. Let $\cO \supseteq \Zp$ be the ring of integers in a finite extension of $\Qp$ with a fixed uniformizer $\varpi$. Let $R \supseteq S$ be a finite extension of Noetherian $\cO$-algebras. We assume throughout this section that:
\begin{itemize}
\item $S$ is local, regular, and $\cO$-flat.
\item $\varpi$ belongs to a regular system of parameters for $S$. (Equivalently, $\varpi \in \fm_S\backslash \fm_S^2$, or $\Sbar = S/\varpi S$ is a {\em regular} local ring.)
\item $R$ is reduced, equidimensional, and $\cO$-flat.
\end{itemize}
In practice, $R$ will also be local but there is added flexibility in the arguments to not impose that.

Let $\Min(R)$ be the set of minimal primes of $R$. Since $R$ is equidimensional and $R \supseteq S$ is a finite ring extension, $\Min(R)$ is the set of primes lying over the unique minimal prime $(0)$ in $S$ (\cite[Theorem 9.3]{Matsumura-CommutativeRingTheory}). Moreover, if $\fP \in \Min(R)$ then
\begin{equation}\label{eqn:min_prime_iso}
R/\fP \otimes_S \Frac(S) \simeq \Frac(R/\fP).
\end{equation}

If $M$ is a finite $S$-module and $\fp$ is a prime ideal in $S$, we write 
\begin{equation*}
\rank_{S,\fp}(M) = \dim_{S_{\fp}/\fp S_{\fp}}(M \otimes_{S} S_{\fp}/\fp S_{\fp}) = \dim_{S_{\fp}/\fp S_{\fp}}(M_{\fp}\otimes_{S_{\fp}} S_{\fp}/\fp S_{\fp}).
\end{equation*}
If $M$ is actually free over $S$, we simply write $\rank_S(M)$ for the common value. (Similar notation and comments apply with $R$ replacing $S$.) 

We start with two lemmas on ranks before connecting with Hilbert--Samuel multiplicities.

\begin{lemma}\label{lem:fiber}
Assume $\fp$ is a prime ideal of $S$ such that every prime of $R$ lying over $\fp$  belongs to a unique irreducible component of $\Spec(R)$.
\begin{enumerate}[label=(\roman*)]
\item \label{lem_part:fiber:iso}
The natural map $R\otimes_S S_{\fp} \rightarrow \prod_{\fP \in \Min(R)} R/\fP \otimes_S S_{\fp}$ is an isomorphism.
\item \label{lem_part:fiber:rank}
For all finite $R$-modules $M$, we have
\begin{equation*}
\rank_{S,\fp}(M) = \sum_{\fP \in \Min(R)} \rank_{S,\fp}(M/\fP M).
\end{equation*}
\end{enumerate}
\end{lemma}
\begin{proof}
For part \ref{lem_part:fiber:iso}, after localizing at $\fp$ we may assume $\fp = \fm_S$ and that the maximal ideals of $R$ belong to unique irreducible components of $\Spec(R)$. Of course, then the irreducible components of $\Spec(R)$ are disjoint and since $R$ is reduced, the natural map $R \rightarrow \prod_{\fP} R/\fP$ is an isomorphism, as claimed. Part \ref{lem_part:fiber:rank} follows from applying $M\otimes_R - \otimes_{S_{\fp}} S_{\fp}/\fp S_{\fp}$ to the isomorphism in part \ref{lem_part:fiber:iso} and counting dimensions.
\end{proof}

For the next lemma, if $r \geq 1$, we say a finite $R$-module $M$ has generic rank $r$ over $R$ if $\rank_{R,\fP}(M) = r$ for all $\fP \in \Min(R)$. (In particular, $M$ has full support.)

\begin{lemma}\label{lem:transitive}
Let $M$ be a finite $R$-module.
\begin{enumerate}[label=(\roman*)]
\item \label{lem_part:transitive:prime}
For all $\fP \in \Min(R)$ we have $\rank_{S,(0)}(M/\fP M) = \rank_{R,\fP}(M)\rank_{S,(0)}(R/\fP) $.
\item \label{lem_part:transitive:total}
If $M$ has generic rank $r$ over $R$, then $\rank_{S,(0)}(M) = r\cdot \rank_{S,(0)}(R)$.
\end{enumerate}
\end{lemma}
\begin{proof}
Note that by \eqref{eqn:min_prime_iso} $\dim_{\Frac(S)}(\Frac(R/\fP)) = \rank_{S,(0)}(R/\fP)$. Thus part \ref{lem_part:transitive:prime} follows from applying $M\otimes_R -$ to \eqref{eqn:min_prime_iso} and calculating dimensions over $\Frac(S)$. 

Next, by part \ref{lem_part:transitive:prime}, $\rank_{S,(0)}(M/\fP M) = r\cdot \rank_{S,(0)}(R/\fP)$ for any $\fP \in \Min(R)$ because $M$ is generic rank $r$ over $R$. The primes of $R$ lying over $\fp = (0)$ are the minimal primes of $R$, so the assumption of Lemma \ref{lem:fiber} is valid for $\fp = (0)$.  Part \ref{lem_part:transitive:total} follows from Lemma \ref{lem:fiber}\ref{lem_part:fiber:rank} applied to both $M=M$ and $M=R$.
\end{proof}

Starting in the next proposition, for any $\cO$-module $N$ we write $\ovl N = N/\varpi N$.

\begin{prop}\label{prop:mult_rank}
Let $M$ be a finite $R$-module.
\begin{enumerate}[label=(\roman*)]
\item \label{prop_part:mult_rank:Smult_Oflat} If $M$ is $\cO$-flat, then $\rank_{S,(0)}(M) = e_{S}(\fm_{S},M) = e_{\Sbar}(\fm_{\Sbar},\Mbar)$.
\item \label{prop_part:mult_rank:prime}
If $\fP \in \Min(R)$ and $\rank_{R,\fP}(M) = r$, then
\begin{equation*}
r\cdot e_{\Sbar}(\fm_{\Sbar},\Rbar/\fP\Rbar) = \rank_{S,(0)}(M/\fP M).
\end{equation*}
\item \label{prop_part:mult_rank:total}
If $M$ has generic rank $r$ over $R$, then $r\cdot e_{\Sbar}(\fm_{\Sbar},\Rbar) = \rank_{S,(0)}(M)$.
\end{enumerate}
\end{prop}
\begin{proof}
For \ref{prop_part:mult_rank:Smult_Oflat}, the first equality follows from \cite[Theorem 14.4, Theorem 14.8]{Matsumura-CommutativeRingTheory}, just from $S$ being regular. The second equality follows from \cite[Theorem 14.11]{Matsumura-CommutativeRingTheory}, since $M$ is $\cO$-flat and $\varpi$ belongs to a regular system of parameters for $S$.

Now let $\fP \in \Min(R)$. Since $R$ is $\cO$-flat and $\varpi \in S$, we have $\varpi \not\in \fP$ and hence $R/\fP$ is flat over $\cO$. Thus, by part \ref{prop_part:mult_rank:Smult_Oflat} applied to $M = R/\fP$, and Lemma  \ref{lem:transitive}\ref{lem_part:transitive:prime}, we have
\begin{equation*}
r\cdot e_{\Sbar}(\fm_{\Sbar},\Rbar/\fP\Rbar) = r\cdot \rank_{S,(0)}(R/\fP R) = \rank_{S,(0)}(M/\fP M).
\end{equation*}
We have proven \ref{prop_part:mult_rank:prime}. Part \ref{prop_part:mult_rank:total} follows by a similar argument. Namely, since $R$ is $\cO$-flat, we have that $r\cdot e_{\Sbar}(\fm_{\Sbar},\Rbar) = r\cdot \rank_{S,(0)}(R)$ by part \ref{prop_part:mult_rank:Smult_Oflat}, and this equals $\rank_{S,(0)}(M)$ by Lemma  \ref{lem:transitive}\ref{lem_part:transitive:total}.
\end{proof}

The following is our main commutative algebra theorem, with the running assumptions restated for convenience.

\begin{thm}\label{thm:main_comm_alg}
Let $S$ be a regular local $\cO$-flat Noetherian ring such that $\varpi$ belongs to a regular system of parameters. Assume $R \supseteq S$ is a finite extension of $\cO$-algebras with $R$ reduced, equidimensional, and $\cO$-flat.

Let $M$ be a finite $R$-module and $\fp$ a prime ideal of $S$. Assume the following conditions hold:
\begin{enumerate}[label=(\alph*)]
\item \label{thm_ass:main_comm_alg:prime} 
Every prime of $R$ lying over $\fp$ belongs to a unique irreducible component of $\Spec(R)$.
\item \label{thm_ass:main_comm_alg:rankone} 
$M$ has generic rank $r$ over $R$.
\item \label{thm_ass:main_comm_alg:free} 
$M$ is free over $S$.
\end{enumerate}
Then, for all $\fP \in \Min(R)$ we have
\begin{equation*}
r\cdot e_{\Sbar}(\fm_{\Sbar},\Rbar/\fP\Rbar) = \rank_{S,\fp}(M/\fP M).
\end{equation*}
\end{thm}
\begin{proof}
By assumption \ref{thm_ass:main_comm_alg:rankone} and  Proposition \ref{prop:mult_rank}\ref{prop_part:mult_rank:prime},
\begin{equation*}
r\cdot e_{\Sbar}(\fm_{\Sbar},\Rbar/\fP\Rbar) = \rank_{S,(0)}(M/\fP M) \leq \rank_{S,\fp}(M/\fP M)
\end{equation*}
for all $\fP \in \Min(R)$, by the upper semicontinuity of ranks on $\Spec(S)$. It therefore suffices to show
\begin{equation}\label{eqn:total_sum}
\sum_{\fP \in \Min(R)} r\cdot e_{\Sbar}(\fm_{\Sbar},\Rbar/\fP\Rbar) = \sum_{\fP \in \Min(R)} \rank_{S,\fp}(M/\fP M).
\end{equation}
On the one hand, by Lemma \ref{lem:fiber}\ref{lem_part:fiber:rank} and assumption \ref{thm_ass:main_comm_alg:prime} we have
\begin{equation*}
\sum_{\fP \in \Min(R)} \rank_{S,\fp}(M/\fP M) = \rank_{S,\fp}(M).
\end{equation*}
On the other hand, by Proposition \ref{prop:mult_rank}\ref{prop_part:mult_rank:prime} applied to $M = R$, and Lemma \ref{lem:fiber}\ref{lem_part:fiber:rank} for $\fp = (0)$, we have
\begin{equation*}
\sum_{\fP \in \Min(R)} e_{\Sbar}(\fm_{\Sbar},\Rbar/\fP\Rbar) = \sum_{\fP \in \Min(R)} \rank_{S,(0)}(R/\fP R) = \rank_{S,(0)}(R).
\end{equation*}
Finally, by assumption \ref{thm_ass:main_comm_alg:rankone} and Lemma \ref{lem:transitive}\ref{lem_part:transitive:total} we have $r\cdot \rank_{S,(0)}(R) = \rank_{S,(0)}(M)$, and since $M$ is free over $S$ by \ref{thm_ass:main_comm_alg:free}, we find
\begin{equation*}
r\cdot \rank_{S,(0)}(R) = \rank_{S,\fp}(M),
\end{equation*}
which confirms \eqref{eqn:total_sum}.
\end{proof}

\begin{rmk} The proof of Theorem \ref{thm:main_comm_alg}  simplifies if either $R$ was Cohen-Macaulay (and hence free over $S$) or if $M/\fP M$ was free over $S$ for each $\fP$.  However, neither property holds in general in the context of patched modules and local deformation rings. 
\end{rmk}

\section{Local deformation rings}\label{sec:def_rings}

In this section, we use the notations $\cO$, $\F$, etc. as above. Our initial goal is to review the deformation theory of local $p$-adic Galois representations. In Section \ref{subsec:sp_fibers_cycles} we also prove an important result (Theorem \ref{thm:main_cycle_exp}) about cycles on special fibers of deformation rings versus specializations of cycles in characteristic zero. Section \ref{subsec:irred_components_of_pseudo_def_rings} is a collection of results we will use in analyzing deformation rings for split representations, especially in Theorem \ref{thm:split_rbar}.

\subsection{Deformation rings} \label{subsec:deformation_rings}
Let $\ell$ be a prime. Let $K/\Q_\ell$ be a finite extension and let $\rbar:G_K\to \GL_n(\F)$ be a Galois representation. 
Let $R^\Box_\rbar$ denote the universal framed deformation ring of $\rbar$. It is a complete local Noetherian $\cO$-algebra with residue field $\F$ with universal representation $r^\Box:G_K\to\GL_n(R^\Box_\rbar)$. Recall an inertial type $\tau:I_K \rightarrow \GL_n(E)$ is a representation with open kernel that extends to a representation of the Weil group of $K$. If $\ell = p$, a $p$-adic Hodge type $\lambda$ is a collection of dominant cocharacters $\lambda_{\theta} \in \mathbb{Z}^n$ indexed by embeddings $\theta:K \rightarrow \Qpbar$. 

For a $p$-adic representation $V$ of $G_K$, assuming $V$ is potentially semistable if $\ell = p$, let $\mathrm{WD}^*(V)$ denote the associated (contravariant) Weil-Deligne representation.  We say $V$ has inertial type $\tau$ if $\mathrm{WD}^*(V)|_{I_K} \cong \tau$.  When $\ell = p$, we say $V$ has Hodge type $\lambda$ if the jumps in the filtration of the $\theta$-component of $D_{\mathrm{dR}}^{\ast} (V)$ are given by $\lambda_{\theta}$ (with multiplicity).

\begin{defn}\label{defn:def_rings}
Let $\tau$ be an inertial type. 
 \begin{enumerate} 
\item Suppose that $\ell\neq p.$ The ring $R_\rbar^{\Box}(\tau)$ is defined to be the maximal reduced $\Oh$-flat quotient of $R_\rbar^{\Box}$ with the following property: for any finite extension $L/E$, a map of $E$-algebras
$
R^{\Box}_\rbar[1/\varpi]\to L
$
factors through $R^{\Box}_\rbar(\tau)[1/\varpi]$ if and only if the specialization
\[
G_K\xrightarrow{r^{\Box}}\GL_n(R^{\Box}_\rbar)\to\GL_n(R^{\Box}_\rbar[1/\varpi])\to \GL_n(L)
\]
has inertial type $\tau$.
\item Suppose $\ell = p$. For a $p$-adic Hodge type $\lambda,$ the ring $R_\rbar^{\Box}(\lambda,\tau)$  (resp. $R_{\rbar, \crys}^{\Box} (\lambda,\tau)$)  is defined to be the maximal reduced $\Oh$-flat quotient of $R_\rbar^{\Box}$ with the following property:  for any finite extension $L/E$, a map of $E$-algebras
$
R^{\Box}_\rbar[1/\varpi]\to L
$
factors through $R^{\Box}_\rbar(\lambda,\tau)[1/\varpi]$ if and only if the specialization
\[
G_K\xrightarrow{r^{\Box}}\GL_n(R^{\Box}_\rbar)\to\GL_n(R^{\Box}_\rbar[1/\varpi])\to \GL_n(L)
\]
is potentially semistable (resp. potentially crystalline) with $p$-adic Hodge type $\lambda$ and inertial type $\tau$.  When $\tau$ is trivial, we use  $R_\rbar^{\Box}(\lambda)$ (resp. $R_{\rbar, \crys}^{\Box} (\lambda)$) to denote the semistable (resp. crystalline) deformation rings. 
\end{enumerate}
\end{defn}

We recall a few key properties of these rings which we will use throughout.  When $\ell \neq p$, the ring $R_\rbar^{\Box}$ is reduced, $\Oh$-flat, and equidimensional of dimension $n^2+1$ (\cite[Theorem 2.5]{shotton_2018_bm_gln}). The scheme $\Spec(R^{\Box}_\rbar(\tau))$ is a union of irreducible components of $\Spec(R_\rbar^{\Box})$ (\cite[Proposition 3.6]{shotton_2018_bm_gln}) and thus is equidimensional of relative dimension $n^2$ over $\cO$ as well.
When $\ell = p$, Kisin showed (\cite[Theorem 3.3.4, Theorem 3.3.8]{kisin2008potentially}) that $R^{\Box}_\rbar(\lambda,\tau)$ and $R^{\Box}_{\rbar,\rm crys}(\lambda,\tau)$ are equidimensional. The dimension depends on $\lambda$, but, when $\lambda$ is regular, both rings have relative dimension $n^2 + (K:\Qp)\frac{n(n-1)}{2}$ over $\cO$. Kisin also showed that $R^{\Box}_{\rbar,\rm crys}(\lambda,\tau)[1/\varpi]$ is formally smooth. For the remaining deformation rings, the following result of Allen (see also \cite[Lemma 1.3.2]{PotAutoAndCoW} when $\ell \neq p$) characterizes their formally smooth points. For notation, let $R$ be either $R^{\Box}_\rbar(\tau)$ (for $\ell \neq p$) or $R^{\Box}_\rbar(\lambda,\tau)$. If $x \in \Spec(R[1/\varpi])$ is a closed point, its residue field $L_x$ is a finite extension of $E$ and we write $r_x : G_K \rightarrow \GL_n(L_x)$ for the corresponding representation.
\begin{thm}[{\cite[Proposition 1.2.2, Theorem~1.2.7]{Allen_2014_Deformations}}] \label{thm:smooth_generic}
A closed point $x$ of $\Spec(R[1/\varpi])$ is formally smooth if and only if its associated Weil--Deligne representation of $r_x$ is generic.
\end{thm}

\begin{rmk} \label{rmk:GL_n_genericity}
Let $\Pi$ be a cuspidal automorphic representation of $\GL_n(\mathbb{A}_F)$ (for $F$ a number field). For each finite place $v$ of $F,$ the local component $\Pi_v$ is generic by \cite[Corollary to Theorem 5.9]{Shalika_1974_multiplicity_one}. Assuming the corresponding Galois representation $\rho: G_F \to \GL_n(\overline{\Q}_p)$ satisfies local-global compatibility at $v$, we find the Weil--Deligne representation associated with $\rho|_{G_{F_v}}$ is generic (\cite[Lemma 1.1.3]{Allen_2014_Deformations}).  In particular, global automorphic points on generic fibers of local deformation rings do not lie at the intersection of components (in situations where local-global compatibility is established).
\end{rmk}

\subsection{Inertial local Langlands}  \label{subsec:ILL} 
Let $\ell$ be a prime and $\tau$ an inertial type for $I_{\Q_\ell}$ that is defined over $E$.  Let $r_\ell(-)$ denote the local Langlands correspondence from smooth and irreducible representations of $\GL_2(\Q_\ell)$ to Weil--Deligne representations.
The inertial local Langlands for $\GL_2$ (due to Henniart \cite[Appendix~A]{BreuilMezard-Multiplicities}) attaches to $\tau$ a finite-dimensional (smooth) and irreducible $\GL_2(\Z_\ell)$-representation $\sigma(\tau)$ such that for every infinite-dimensional smooth absolutely irreducible representation $\pi$ of $\GL_2(\Q_\ell),$
\begin{equation}\label{eqn:inertial_langlands}
\Hom_{\GL_2(\Z_\ell)}(\sigma(\tau),\pi) \neq (0) \iff \tau \simeq r_\ell(\pi)|_{I_{\Q_\ell}}.
\end{equation}
In addition, there also exists $\sigma_0(\tau)$ such that replacing $\sigma(\tau)$ on the left-hand side of \eqref{eqn:inertial_langlands} induces the isomorphism on the right-hand side {\em and} that $N = 0$ on $r_\ell(\pi)$.

\subsection{Special fibers and cycles for $\GL_2$}\label{subsec:sp_fibers_cycles}

Assume now that $\rbar$ is two-dimensional and $K = \Qp$ if $\ell = p$. For $\ell = p$, we will only be concerned with regular $p$-adic Hodge-types, i.e.\ pairs $\lambda = (a,a+b+1)$ with $b \geq 0$. Let $d = 4$ if $\ell \neq p$ and $d = 5$ if $\ell = p$.  Thus, as discussed above, $d$ is the dimension of the equidimensional rings $\Rbar_{\rbar}^{\square}(\tau)$ when $\ell \neq p$ or $\Rbar_{\rbar}^{\square}(\lambda,\tau)$ and $\Rbar_{\rbar,\crys}^{\square}(\lambda,\tau)$ when $\ell = p$.

\begin{defn}\label{defn:basis_cycle_groups}
We define a subgroup $\mathcal{C}(\rbar)\subset \mathcal{Z}_d(\Rbar_\rbar^{\Box})$ as follows.
\begin{itemize}
    \item If $\ell\neq p$, then $\mathcal{C}(\rbar)$ is the subgroup generated by
    $$
    \spz(\mathfrak{P}) := \left[\Rbar_\rbar^{\Box}(\tau)/\mathfrak{P}\Rbar_\rbar^{\Box}(\tau)\right]
    $$
    where $\tau$ ranges over inertial types and $\mathfrak{P} \in \Min(R_\rbar^{\Box}(\tau))$.
    
    \item If $\ell=p$, then $\mathcal{C}(\rbar)$ is the subgroup generated by
    $$
    \spz(\mathfrak{P}) := \left[ \Rbar_{\rbar,\crys}^{\Box}(\lambda)/\mathfrak{P}\Rbar_{\rbar,\crys}^{\Box}(\lambda) \right],
    $$
    where $\lambda=(m,m+n+1)$ with $0\leq m \leq p-2$ and $0\le n\le p-1$, and $\mathfrak{P} \in \Min(R_{\rbar,\crys}^{\Box}(\lambda))$.
\end{itemize}
\end{defn}

Note, in both cases, $\fP$ is ranging over minimal primes at the integral level. The notation $\spz(-)$ indicates the specialization of cycles. The proof of the following theorem shows that for each prime $\ell$, there is a finite set $\cS(\rbar)$ of prime ideals whose specializations form a $\Z$-basis of $\cC(\rbar)$.
The subgroup $\cC(\rbar) \subseteq \mathcal{Z}_d(\overline{R}_\rbar^{\Box})$ {\em a priori} encodes certain $d$-dimensional special fiber cycles that arise from irreducible components in characteristic zero. Our main result is the following.

\begin{thm}\label{thm:main_cycle_exp}
\begin{enumerate}[label=(\roman*)]
\item \label{thm_part:main_cycle_exp:ell_not_p}If $\ell \neq p$, then $\mathcal{Z}_d(\overline{R}_\rbar^{\Box}) = \cC(\rbar)$. 
\item \label{thm_part:main_cycle_exp:ell_is_p} If $\ell = p$, then for all regular $p$-adic Hodge types $\lambda$ and inertial types $\tau$, we have 
\begin{equation*}
\mathcal{Z}_d(\overline{R}_{\rbar,\crys}^{\Box}(\lambda, \tau)) \subseteq \mathcal{Z}_d(\overline{R}_\rbar^{\Box}(\lambda, \tau)) \subseteq \cC(\rbar).
\end{equation*}

\end{enumerate}
\end{thm}
\begin{rmk} \label{rmk:cycles}
We do not know if Theorem \ref{thm:main_cycle_exp} generalizes to $n > 2$ or $K \neq \Qp$ (when $\ell = p$). Part \ref{thm_part:main_cycle_exp:ell_is_p} is closely related to, but does not strictly follow from, the Breuil--M\'ezard conjecture. In general, the qualitative version of the Breuil--M\'ezard conjecture (as in \cite[Theorem 8.1.4]{EmertonGee2023Moduli}) implies that the support of the cycle associated to $\overline{R}_\rbar^{\Box}(\lambda, \tau)$ is contained in the support of the union of cycles of crystalline deformation rings in Serre weights, but this is weaker than our theorem, which relates formal branches in the special fiber to formal branches of the deformation rings. In particular, it would be interesting to understand analogues of Theorem \ref{thm:main_cycle_exp}\ref{thm_part:main_cycle_exp:ell_is_p} in situations where we know results toward the Breuil--M\'ezard conjecture (e.g.\ \cite{GeeKisin-PotBarsottiTate,LLLM-Models,BartlettLeHungLevin-Resolutions}). When $\ell \neq p$, we note as well that Shotton proved a version of Breuil--M\'ezard for $\GL_n$ (\cite{shotton_2018_bm_gln}) but, as the reader will see, what we use about $n = 2$ is the {\em explicit} calculations underlying his arguments in \cite{Shotton-BreuilMezard-ANT}.
\end{rmk}

\subsubsection{$\ell\neq p$} \label{subsubsec:Cdrbar_ell_not_p}
To prove Theorem \ref{thm:main_cycle_exp} for $\ell \neq p$, we use explicit calculations of Shotton (\cite{Shotton-BreuilMezard-ANT}). As in \cite[Definition 3.6]{Shotton-BreuilMezard-ANT}, we write $L(\rbar|_{I_K})$ for the finite set of Weil--Deligne inertial types $\tau$ such that there exists $r' : G_{K} \rightarrow \GL_2(\ovl \Z_p)$ with Weil--Deligne inertial type $\tau$ and $\ovl r'|_{I_K} \simeq \rbar|_{I_K}$.

\begin{lemma} \label{lem:unionoftau}
If $\fp$ is a minimal prime of $\Rbar_{\rbar}^{\Box}$, then there exists a $\tau \in L(\rbar|_{I_K})$ for which $\fp$ is a minimal prime of $\Rbar_{\rbar}^{\Box}(\tau)$.
\end{lemma}
\begin{proof}
This follows from the fact that $\Spec R_{\rbar}^{\Box} = \bigcup_{\tau} \Spec R_{\rbar}^{\Box}(\tau)$.  
\end{proof}
\begin{proof}[Proof of Theorem \ref{thm:main_cycle_exp}\ref{thm_part:main_cycle_exp:ell_not_p}.]

By Lemma \ref{lem:unionoftau}, $\mathcal{Z}_d(\Rbar_\rbar^{\Box})$ is generated by the prime cycles that lie in the support of  $\left[ \Rbar_\rbar^{\Box}(\tau) \right]$ for some $\tau$. The cycles $Z(\Rbar_\rbar^{\Box}(\tau))$ are calculated, in many cases depending on $\rbar$, in \cite[Section 5]{Shotton-BreuilMezard-ANT}.  In many instances, $R_\rbar^{\Box}$ is formally smooth, hence equal to some $R_\rbar^{\Box}(\tau)$, which lifts the unique prime cycle generating $\cZ_d(\Rbar_{\rbar}^{\square})$. We briefly discuss the remaining cases using the notation from \emph{op. cit.}\ Specifically, in {\em op.\ cit.}, the inertial types are additionally augmented by including the monodromy operator $N$.  For instance, $\tau_{1,s}$ is the trivial type with trivial $N$ and $\tau_{1, ns}$ is the trivial type with non-trivial $N$. 
\begin{enumerate}
\item In the case of \cite[Proposition 5.1]{Shotton-BreuilMezard-ANT}, any $R_{\rbar}^{\square}(\tau)$ is formally smooth (hence irreducible) and $\mathcal{Z}_d(\Rbar_\rbar^{\Box})$ is generated by $Z(\Rbar_{\rbar}^{\Box}(\tau))$ for any of them.

\item In the case of \cite[Proposition 5.3]{Shotton-BreuilMezard-ANT}, $R_\rbar^\Box(\tau_{1, s})$ is formally smooth and $\mathcal{Z}_d(\Rbar_\rbar^{\Box})$ is generated by the prime cycle $Z(\Rbar_\rbar^\Box(\tau_{1, s}))$.

    \item In the case of \cite[Proposition 5.5(2)]{Shotton-BreuilMezard-ANT}, with ``$\overline x = 0$'', both  $R_\rbar^{\Box}(\tau_{1,s})$ and $R_\rbar^{\Box}(\tau_{1,ns})$ are formally smooth and irreducible, and $\mathcal{Z}_d(\Rbar_\rbar^{\Box})$ is generated by the prime cycles $Z(\Rbar_\rbar^{\Box}(\tau_{1,s}))$ and $Z(\Rbar_\rbar^{\Box}(\tau_{1,ns}))$.
    \item In the case of \cite[Proposition 5.6(2)]{Shotton-BreuilMezard-ANT}, there are two subcases. In case (a), $R_\rbar^{\Box}(\tau_{1,ns})$ is formally smooth and $\mathcal{Z}_d(\Rbar_\rbar^{\Box})$ is generated by the prime cycle $Z(\Rbar_\rbar^{\Box}(\tau_{1,ns}))$. In case (b), $R_{\rbar}^{\Box}(\tau_{1,s})$ is formally smooth, whereas $R_{\rbar}^{\Box}(\tau_{1,ns})$ has two minimal primes $\fP$, and for either the quotient $R_{\rbar}^{\Box}(\tau_{1,ns})/\fP R_{\rbar}^{\Box}(\tau_{1,ns})$ is formally smooth. One sees from {\em loc.\ cit.}\ that $\mathcal{Z}_d(\Rbar_\rbar^{\Box})$ is generated by the prime cycles $Z(\Rbar_{\rbar}^{\Box}(\tau_{1,s}))$ and $\spz(\fP)$ for the pair $\fP \in \mathrm{Min}(R_{\rbar}^{\Box}(\tau_{1,ns}))$.
\item The case of \cite[Proposition 5.8]{Shotton-BreuilMezard-ANT} is handled similarly to the previous one. \qedhere
\end{enumerate}
\end{proof}

\begin{rmk}
The proof shows Theorem \ref{thm:main_cycle_exp}\ref{thm_part:main_cycle_exp:ell_not_p} can be strengthened:\ every prime cycle in $\cZ_d(\Rbar_{\rbar}^{\square})$ is of the form $\spz(\fP)$ for some $\fP \in \cS(\rbar)$.
\end{rmk}

\subsubsection{$\ell=p$}\label{subsubsec:Cdrbar_ell_is_p}
The proof of Theorem \ref{thm:main_cycle_exp}\ref{thm_part:main_cycle_exp:ell_is_p} is separated into the following base case statement, whose proof is explicit, and the geometric Breuil--M\'ezard conjecture, which reduces the general case to the base one.

\begin{prop}\label{prop:comp_serre_weights}
If $\lambda = (m,m+n+1)$ with $0\leq m \leq p-2$ and $0\le n\le p-1$, then every prime cycle appearing in  $\mathcal{C}_{m,n} := Z(\Rbar_{\rbar,\crys}^{\Box}(\lambda))$ belongs to $\cC(\rbar)$. 
\end{prop}
\begin{proof}
This follows from the cycle analysis in \cite{EmertonGee2014Geometric}. (Note, in {\em op.\ cit.}, determinants are sometimes fixed and sometimes not; since $p \geq 3$, the issue is irrelevant, as explained in Section 4.3 of {\em op.\ cit.})  More specifically, the cycles $\cC_{m,n}$ are calculated in \cite[Proposition 1.1.3]{EmertonGee2014Geometric}. In most instances, both $R_{\rbar,\crys}^{\Box}(\lambda)$ and $ \mathcal{C}_{m,n}$ are irreducible and so $ \mathcal{C}_{m,n} \in  \mathcal{C}(\rbar)$. The two exceptional cases are, respectively, part of case (3) and all of (4) in {\em loc.\ cit.}:
\begin{itemize}
\item $\rbar \simeq \begin{smallpmatrix}
    \omega & *\\
    0 & 1
\end{smallpmatrix} \otimes \chi$ where $\chi$ is a character, $\ast$ is peu ramifi\'ee, and $n = p-1$. (The $n=0$ case is not exceptional.) In this case 
$$
\mathcal{C}_{m,p-1} = Z(\Rbar_{\rbar,\crys}^{\Box}((m,m+p))) = [\mathfrak{p}] + [\mathfrak{p}'],
$$
for distinct $\mathfrak{p}, \mathfrak{p}' \in \Min(\Rbar_{\rbar,\crys}^{\Box}((m,m+p)))$. By \cite[Proposition 3.3.1]{EmertonGee2014Geometric}, we may suppose $[\mathfrak{p}] = \mathcal{C}_{m,0}$, which belongs to $\cC(\rbar)$ already. Since $R_{\rbar,\crys}^{\Box}((m,m+p))$ is irreducible (see the discussion in \cite[\S 1.7.16]{Kisin-FontaineMazur}) we also have $\cC_{m,p-1} \in \cC(\rbar)$, and thus $[\fp'] \in \cC(\rbar)$ as well.

\item $\rbar$ is split and $p$-distinguished, i.e. $\rbar\simeq \begin{smallpmatrix}
  \eta_\alpha & 0\\
  0 & \eta_\beta
\end{smallpmatrix} \otimes \omega^m$
where $\eta_\alpha$ and $\eta_\beta$ are unramified characters sending the arithmetic Frobenius to $\alpha\neq\beta \in \F^{\times}$, respectively, and $n = p-2$. In this case,
$$
\mathcal{C}_{m,p-2} = Z(\Rbar_{\rbar,\crys}^{\Box}((m,m+p-1))) = [\mathfrak{p}] + [\mathfrak{p}']
$$ 
for two distinct prime cycles. However, by \cite[Corollary 1.7.14]{Kisin-FontaineMazur}, $R_{\overline r,\crys}^{\Box}((m,m+p-1))$ has two irreducible components that specialize individually to $[\fp]$ and $[\fp']$. \qedhere
\end{itemize}
\end{proof}

\begin{rmk}\label{rmk:p_u}
In the split and $p$-distinguished case of the prior proof, the discussion in \cite[Lemma 1.7.4, Corollary 1.7.14]{Kisin-FontaineMazur} explains how to distinguish the two components. Namely, their generic fibers parametrize ordinary lifts of $\rbar$. On one component, the character lifting $\omega^{m}\eta_\alpha$ occurs as the lower-Hodge--Tate-weight quotient, while on the other component the character lifting $\omega^{m}\eta_\beta$ does. Thus we may, and do, refer to the prime cycles $[\mathfrak{p}]$ and $[\mathfrak{p}']$ as $[\mathfrak{p}_{\alpha}]$ and $[\mathfrak{p}_{\beta}]$.
\end{rmk}
We now apply the geometric Breuil--M\'ezard conjecture to conclude the proof of Theorem \ref{thm:main_cycle_exp}.
Given $\tau$ above, let $\sigmabar(\tau)$ and $\sigmabar_{0}(\tau)$ be the mod $\varpi$-reductions of any $\cO$-linear $\GL_2(\Zp)$-stable lattice in $\sigma(\tau)$ and $\sigma_0(\tau)$, respectively. The multiplicities in the next result are independent of the choice.

\begin{thm}[Geometric Breuil--M\'ezard Conjecture] \label{thm:geometric_BM}
Let $\lambda = (a, a + b +1)$ be a regular $p$-adic Hodge type and let $\tau$ be an inertial type. Then we have the following equality of cycles: 
\begin{align*}
Z(\Rbar_\rbar^{\Box}(\lambda,\tau)) &= \sum_{m,n} (\sigmabar(\tau)\otimes \sigmabar_{a,b} : \sigmabar_{m,n})\mathcal{C}_{m,n}\\
Z(\Rbar_{\rbar, \crys}^{\Box}(\lambda,\tau)) &= \sum_{m,n} (\sigmabar_0(\tau)\otimes \sigmabar_{a,b} : \sigmabar_{m,n})\mathcal{C}_{m,n}.
\end{align*}
$($The sum in either case is over Serre weights for $\rbar$.$)$
\end{thm}

\begin{rmk}
The geometric Breuil--M\'ezard conjecture was proposed for $\GL_n(K)$ in \cite{EmertonGee2014Geometric}. The $\GL_2(\Q_p)$-case was proved in most cases in \emph{op.\ cit.}\ as a consequence of the numerical Breuil--M\'ezard conjecture proved by Kisin \cite{Kisin-FontaineMazur}. Pa\v{s}k\"{u}nas gave a purely local proof in \cite{Paskunas2015BMConjecture} relaxing conditions on $\rbar$. Exceptional cases were treated in \cite{Hu_Tan_2015_BMConjecture,Sander2014HSMult,Tung2018Automorphy} and \cite{Tung2021Modularity}.
\end{rmk}

\begin{proof}[Proof of Theorem \ref{thm:main_cycle_exp}\ref{thm_part:main_cycle_exp:ell_is_p}]
Let $\Rbar$ be either $\Rbar_{\rbar}^{\Box}(\lambda,\tau)$ or $\Rbar_{\rbar,\crys}^{\Box}(\lambda,\tau)$. If $[\fp]$ is a prime cycle in the support of $Z(\Rbar)$, then $\fp$ lies in the support of $\cC_{m,n}$ for some $0 \leq m \leq p-2$ and $0 \leq n \leq p-1$ by Theorem \ref{thm:geometric_BM}. Thus $[\fp]$ lies in $\cC(\rbar)$ by Proposition \ref{prop:comp_serre_weights}, which completes the proof.\qedhere
\end{proof}

\begin{rmk} \label{rmk:basis_of_cycle_group_ell_is_p}
By the proof of Proposition \ref{prop:comp_serre_weights}, $\mathcal{C}(\rbar)$ is generated by the $\mathcal{C}_{m, n}$ indexed by Serre weights, except when $\rbar$ is split and $p$-distinguished, in which case $\cC(\rbar)$ is generated by $\mathcal{C}_{m,p-2}^{\alpha} = [\mathfrak{p}_{\alpha}]$ and $C_{m,p-2}^{\beta} = [\mathfrak{p}_{\beta}]$ as in Remark \ref{rmk:p_u}.
\end{rmk}

\subsection{Complements in split cases} \label{subsec:irred_components_of_pseudo_def_rings}
In this section, $\ell = p$. We fix $\chi_1,\chi_2 : G_{\Qp} \rightarrow \F^\times$ and assume that $\chi_1\chi_2^{-1} \notin \{ 1, \omega^{\pm1} \}$. We set $\rbarss = \chi_1 \oplus \chi_2$ and $\rbar$ to be the (unique) nontrivial extension of $\chi_2$ by $\chi_1$. The idea of comparing the deformation theories of $\rbar$ and $\rbarss$ goes back to Kisin \cite{Kisin-FontaineMazur}. Here we follow the more general treatment of Pa\v{s}k\=unas \cite{Paskunas2017_2adicdeformations}. We first extend the analysis of \cite{Paskunas2017_2adicdeformations} in order to compare the components of deformation rings for $\rbar$ and $\rbarss$ in Proposition \ref{prop:bijective_correspondence_irred_components}. Second, we analyze special fibers of components in the irreducible locus in Proposition \ref{prop:spz_split}. 

Let $R_{\rbar}$ be the universal deformation ring of $\rbar$ (without framing). Following \cite[Proposition 3.6]{Paskunas2017_2adicdeformations}, Pa\v{s}k\={u}nas shows in Section 5 of {\em op.\ cit.}\ that $R^{\ver}_{\rbarss} = R_{\rbar}\llbracket x,y\rrbracket/(xy-c)$ is a versal deformation ring for $\rbarss$, where $c \in R_{\rbar}$ is a principal generator for the reducibility ideal. The universal deformation of $\rbarss$ to $R_{\rbarss}^{\Box}$ defines a map $R^{\ver}_{\rbarss} \rightarrow R_{\rbarss}^{\Box}$, which is formally smooth (\cite[Proposition 2.1]{KhareWintenberger-Serre2}). In this way we have a natural $\cO$-algebra map $f : R_{\rbar}\rightarrow R_{\rbarss}^{\Box}$, making $R_{\rbarss}^{\Box}$ an $R_{\rbar}$-algebra.

Let $\lambda$ be a regular $p$-adic Hodge type and $\tau$ be an inertial type. Let $\ast$ denote either the (potentially) crystalline or (potentially) semistable condition. Throughout this subsection, the deformation condition
$\ast$ is fixed; we sometimes suppress it from the notation. We let $R_{\rbar,\ast}(\lambda,\tau)$ or $R_{\rbarss,\ast}(\lambda,\tau)$ be the deformation rings with condition given by $(\lambda,\tau)$, and we let $R_{\rbarss,*}^{\ver}(\lambda,\tau)$ be the analogous versal ring for $\rbarss$ constructed at the start of \cite[Section 6]{Paskunas2017_2adicdeformations}. We introduce a superscript ``$\irr$'' to denote the quotients whose spectra are the union of irreducible components whose generic points carry irreducible Galois representations. Combining Lemma 6.4 and the proof of Lemma 6.5 of {\em op.\ cit.}, we have
\begin{equation}\label{eqn:univ_vers_irred_comparison}
R_{\rbar,*}^{\irr}(\lambda,\tau)
\llbracket x,y\rrbracket/(xy-c)
\xrightarrow{\sim}
R_{\rbarss,*}^{\ver,\irr}(\lambda,\tau).
\end{equation}
In particular, $R^{\Box,\irr}_{\rbarss}(\lambda,\tau)$ is a formally smooth extension of $R_{\rbar,*}^{\irr}(\lambda,\tau)
\llbracket x,y\rrbracket/(xy-c)$. We note that:
\begin{itemize}
\item The image of $c$ in $R_{\rbar,*}^{\irr}(\lambda,\tau)/(\varpi)$ is nilpotent, by Theorem~\ref{thm:geometric_BM} and \cite[Theorem 7.1, Theorem 7.3]{Paskunas2017_2adicdeformations}.

\item The image of $c$ in $R_{\rbar,*}^{\irr}(\lambda,\tau)[1/\varpi]$ is a unit. In particular, $c$ is not in the union of the minimal primes of $R_{\rbar,*}^{\irr}(\lambda,\tau)$.

\end{itemize}

\begin{prop} \label{prop:bijective_correspondence_irred_components}
Let $\lambda$ be a regular $p$-adic Hodge type and $\tau$ be an inertial type. The natural map $f^{\ast} : \Spec(R_{\rbarss}^{\Box,\irr}(\lambda,\tau)) \rightarrow \Spec(R_{\rbar}^{\irr}(\lambda,\tau))$ induces a bijection 
\begin{equation*}
\Min(R_{\rbarss}^{\Box,\irr}(\lambda,\tau)) \longleftrightarrow \Min(R_{\rbar}^{\irr}(\lambda,\tau)).
\end{equation*}
Moreover, if $\fQ \in \Min(R_{\rbarss}^{\Box,\irr}(\lambda,\tau))$ then
\begin{equation*}
(R_{\rbar}^{\irr}(\lambda,\tau)/f^{\ast}\fQ)\llbracket x,y\rrbracket/(xy-c) \rightarrow R_{\rbarss}^{\Box,\irr}(\lambda,\tau)/\fQ
\end{equation*}
is formally smooth.
\end{prop}
\begin{proof}
Since $R_{\rbarss}^{\ver}(\lambda,\tau) \rightarrow R_{\rbarss}^{\Box}(\lambda,\tau)$ is formally smooth, it suffices to show the analogous result for the map $f^{\ast} : \Spec(R_{\rbarss}^{\ver,\irr}(\lambda,\tau))\rightarrow \Spec(R_{\rbar}^{\irr}(\lambda,\tau))$. This follows from the isomorphism \eqref{eqn:univ_vers_irred_comparison} and Lemma \ref{lem:min_primes_xy_minus_c}, which we prove next and which is valid by the above recollection.
\end{proof}

To prove Lemma \ref{lem:min_primes_xy_minus_c}, we first prove the following, which complements \cite[Lemmas 6.2-6.3]{Paskunas2017_2adicdeformations}.

\begin{lemma} \label{prop_xy_minus_c_integral_domain}
Let $A$ be a complete local Noetherian integral domain. Let $c\neq0$ be in $\fm_A$. Then $A\llbracket z\rrbracket[x]/(x^2-zx+c)$ is an integral domain.
\end{lemma}

\begin{proof}
Let $\widetilde A$ be the integral closure of $A$ in $\Frac(A)$. Since $A$ is a complete local Noetherian ring, it is Nagata by \cite[Tag 032W]{stacksproject}, and since $A$ is a domain, it is N-2. Thus $A \subseteq \widetilde A$ is a finite ring extension by \cite[Tag~03GH]{stacksproject}. Thus $\widetilde A$ is a Noetherian normal domain, and so is $\widetilde A\llbracket z\rrbracket$ by \cite[Tag~0BI0]{stacksproject}. Every maximal ideal of $\widetilde A$ lies over $\fm_A$, so $c$ belongs to the Jacobson radical $J(\widetilde A)$.

Put $f(x)=x^2-zx+c$. It suffices to show that $f$ is irreducible over $\Frac(A\llbracket z\rrbracket)$.   If $f$ had a root $b \in \Frac(A\llbracket z\rrbracket)$ then by normality of $\widetilde A\llbracket z\rrbracket$,  $b \in \widetilde A\llbracket z\rrbracket$. So it is enough to see $f$ has no root in $\widetilde A\llbracket z\rrbracket$. Suppose otherwise that
\[
b(z)=\sum_{n\geq0}b_nz^n\in\widetilde A\llbracket z\rrbracket
\]
satisfies $b(z)^2-zb(z)+c=0$. Comparing the coefficients of $1$, $z$, and $z^2$ gives
\begin{align*}
b_0^2+c&=0,\\
2b_0b_1-b_0&=0,\\
2b_0b_2+b_1^2-b_1&=0.
\end{align*}
The first equation implies that $b_0\neq0$ and $b_0\in J(\widetilde A)$. Since $\widetilde A$ is an integral domain, the second equation gives $2b_1=1$. So $2$ is a unit and $b_1=1/2$. The third equation gives
\[
8b_0b_2=1,
\]
which is now a contradiction because $b_0\in J(\widetilde A)$. This proves the claim.
\end{proof}

\begin{rmk} \label{rmk:formal_annulus}
    Let $A=\Oh\llbracket t\rrbracket$, and suppose that $c\in\mathfrak m_A$ becomes a unit in $A[1/\varpi]$. Then using the Weierstrass preparation theorem, one can make a change of variables to get  $$A\llbracket z\rrbracket[x]/(x^2-zx+c) \xrightarrow{\sim} \Oh\llbracket t,x,y\rrbracket/(xy-\varpi^n) $$ for some integer $n \ge 1$. 
\end{rmk}

\begin{lemma}\label{lem:min_primes_xy_minus_c}
Let $A$ be an $\Oh$-flat complete local Noetherian ring, and let $c \in \fm_A$ { such that $c \notin  \bigcup _{\mathfrak P \in \Min(A)} \mathfrak P$.} Put $B:=A\llbracket x,y\rrbracket/(xy-c)$ and let $A \xrightarrow{f} B$ be the natural map. Then the induced map $f^{\ast}:\Spec(B)\rightarrow \Spec(A)$ induces a bijection
\begin{equation*}
\Min(B) \longleftrightarrow \Min(A).
\end{equation*}
Moreover, if $\fQ \in \Min(B)$ then $B/\fQ \simeq (A/f^{\ast}\fQ)\llbracket x,y \rrbracket/(xy-c)$.
\end{lemma}

\begin{proof}
Making the change of variables $z=x+y$ (as in \cite[Lemma 6.2]{Paskunas2017_2adicdeformations}) gives an isomorphism
\[
B\xrightarrow{\simeq}A\llbracket z\rrbracket[x]/(x^2-zx+c).
\]
In particular, $B$ is finite free over $A\llbracket z\rrbracket$ and hence flat over $A$.

Let $\mathfrak Q$ be a minimal prime of $B$. By going down, $f^{\ast}\fQ = \mathfrak Q\cap A$ is a minimal prime of $A$. Thus $f^{\ast}:\Min(B)\rightarrow \Min(A)$ is well-defined. Now let $\mathfrak P$ be a minimal prime of $A$. Then $A/\mathfrak P$ is an $\Oh$-flat complete local Noetherian integral domain and the image of $c$ in $A/\mathfrak P$ is nonzero. Lemma \ref{prop_xy_minus_c_integral_domain} therefore shows that
\[
B/\mathfrak P B
\cong
(A/\mathfrak P)\llbracket z\rrbracket[x]/(x^2-zx+c)
\]
is an integral domain, hence $\mathfrak P B$ is prime. If $\mathfrak Q\subseteq\mathfrak P B$ is a minimal prime of $B$, then $\mathfrak Q\cap A=\mathfrak P$ by the first part of the proof. Consequently, $\mathfrak P B\subseteq\mathfrak Q\subseteq\mathfrak P B$, and so $\mathfrak Q=\mathfrak P B$. Thus $\mathfrak P B$ is a minimal prime of $B$, and extension and contraction give the asserted bijection. The final assertion is clear.
\end{proof}

As at the start of Section \ref{subsec:sp_fibers_cycles}, for  $\fQ \in \Min(R_{\rbarss}^{\Box}(\lambda,\tau))$ we let $\spz(\fQ) \in \cZ(\Rbar_{\rbarss}^{\Box}(\lambda,\tau)) \subseteq \cZ(\Rbar_{\rbarss}^{\Box})$ be $Z(\Rbar_{\rbarss}^{\Box}(\lambda,\tau)/\fQ \Rbar_{\rbarss}^{\Box}(\lambda,\tau))$, which is a top-dimensional cycle in $\cZ(\Rbar_{\rbarss}^{\Box}(\lambda,\tau))$. The following is a complement to Proposition \ref{prop:bijective_correspondence_irred_components}.

\begin{prop}\label{prop:spz_split}
Let $\lambda$ be a $p$-adic Hodge type and let $\tau$ be an inertial type.
\begin{enumerate}[label=(\roman*)]
\item \label{prop_part:spz_split:bm} The group $\cC(\rbarss)$ has a $\Z$-basis consisting
of two distinct prime cycles $\cC_1$ and $\cC_2$.
\item \label{prop_part:spz_split:spz} If $\fP \in \Min(R_{\rbarss,\ast}^{\Box,\irr}(\lambda,\tau))$, then there exists an integer $a(\fP) \geq 1$ such that
\begin{equation*}
\spz(\fP) = a(\fP)(\cC_1 + \cC_2) \in \cZ(\Rbar_{\rbarss,\ast}^{\Box}(\lambda,\tau)).
\end{equation*}
\end{enumerate}
\end{prop}
\begin{proof}
Since $\chi_1\chi_2^{-1} \not\in \{1,\omega^{\pm 1}\}$, one uses the classical recipe for Serre weights (see the proof of \cite[Theorem 3.17]{BuzzardDiamondJarvis-SerresConjecture}, for instance) and \cite[Proposition 1.1.3]{EmertonGee2014Geometric} to see that almost always there are exactly two distinct non-zero Breuil--M\'ezard cycles (defined in Proposition \ref{prop:comp_serre_weights}) for $\rbarss$ and both are prime cycles. The exceptional case occurs when $\rbarss$ is (split and) $p$-distinguished, in which case there is a unique Breuil--M\'ezard cycle that splits into two prime cycles (Remark \ref{rmk:basis_of_cycle_group_ell_is_p}). The result \ref{prop_part:spz_split:bm} thus follows from Theorem \ref{thm:geometric_BM}.

For part \ref{prop_part:spz_split:spz}, by Proposition \ref{prop:bijective_correspondence_irred_components} and the fact that the image of $c$ modulo $\varpi$ is nilpotent, the argument at the end of the proof of \cite[Theorem~7.1]{Paskunas2017_2adicdeformations} applies verbatim to the individual component under consideration.
\end{proof}

\section{Counting modular points}\label{sec:count_modular}

The goal of this section is to prove Theorem \ref{thm:intro_count_pts}. After setting up patching following \cite{CDT1999BarsottiTate, Kisin-FontaineMazur}, we prove a more general form which counts modular points on components of deformation rings specified by types (Theorem \ref{thm:fixed_type}). The case of minimal level is then derived as a consequence in Theorem \ref{thm:intext_minimal_level}. As explained in the introduction, we use the patching process and Theorem \ref{thm:main_comm_alg} to relate point counts on components to special fiber multiplicities, and we use Theorem \ref{thm:main_cycle_exp} to reduce those multiplicities to those in an explicit finite set of deformation rings with low weight. Throughout, we assume $p$ is odd. 

\subsection{Setup}\label{subsec:modular_setup}
Let $\rhobar : G_{\Q} \rightarrow \GL_2(\F)$ be an odd Galois representation that satisfies the Taylor--Wiles condition. For $\ell$ a prime we write $\rhobar_\ell = \rhobar|_{G_{\Q_\ell}}$.  Let $N(\rhobar)$ be the prime-to-$p$ Artin conductor of $\rhobar$. We will let $S$ be a set of primes such that $p \in S$.

Suppose $(\tau_\ell)_{\ell \in S}$ is a collection of inertial types and, for each $\ell \in S$, we also choose $\sigma_\ell$ to be {\em either} $\sigma(\tau_\ell)$ or $\sigma_0(\tau_\ell)$. Write $\Sigma = \{\sigma_\ell\}_{\ell \in S}$. We also consider a $p$-adic Hodge type $\lambda$, and we now write
\begin{equation*}
R_p:= R_{\rhobar_p}(\lambda,\sigma_p) = \begin{cases}
 R_{\rhobar_p}^{\square}(\lambda,\tau_p) & \text{if $\sigma_p = \sigma(\tau_p)$}\\
 R_{\rhobar_p,\mathrm{crys}}^{\square}(\lambda,\tau_p) & \text{if $\sigma_p = \sigma_{0}(\tau_p)$}.
 \end{cases}
\end{equation*}
For $\ell \in S \setminus\{p\}$, we set
\begin{equation*}
R_\ell := R_{\rhobar_\ell}(\sigma_\ell) = \begin{cases}
 R_{\rhobar_\ell}^{\square}(\tau_\ell) & \text{if $\sigma_\ell = \sigma(\tau_\ell)$}\\
 R_{\rhobar_\ell}^{\square}(\tau_\ell)^{N=0} & \text{if $\sigma_\ell = \sigma_0(\tau_\ell)$}.
 \end{cases}
 \end{equation*}
(The superscript ``$N=0$'' means the maximal reduced quotient where the underlying Weil--Deligne representations have trivial monodromy.) We generally refer to $\lambda$ and $\Sigma$ as a type specification at $S$. Finally, we define
\begin{equation*}
R(\lambda,\Sigma) = R_p \widehat{\otimes}_{\cO} R^p \;\;\;\; \text{ where } \;\;\;\; R^p = \widehat{\bigotimes}_{\ell \in S\setminus\{p\}} R_\ell.
\end{equation*}

Let $N'_0$ be the part of $N(\rhobar)$ supported away from $S$. For convenience, we introduce auxiliary level at $\ell_0$ following \cite[Section 5.3]{CDT1999BarsottiTate}. Namely, let $\ell_0\geq5$ be a prime outside $S$ and prime to $N(\rhobar)$ such that all lifts of $\rhobar_{\ell_0}$ are unramified and set $N_0=N_0'\ell_0$. The existence of such a prime is guaranteed by \cite[Lemma~2]{diamond_taylor_1994_lifting}, under the Taylor--Wiles condition. Working at neat level $N_0 \geq 5$ is standard in the patching constructions of \cite{CDT1999BarsottiTate,Kisin-FontaineMazur}, used below. Remark \ref{rmk:auxiliary_prime_no_newforms} below clarifies that including $\ell_0$ is irrelevant for our ultimate purpose of counting modular points on components.

With $\lambda = (a, a + b +1)$, let
\begin{equation*}
\sigma(\lambda, \Sigma) = \left({\det}^{a}\otimes\Sym^{b} (E^2) \otimes \sigma_p \right) \otimes \left( \bigotimes_{\ell \in S \setminus\{p\}} \sigma_{\ell}\right).
\end{equation*}
This is a finite-dimensional $E$-linear representation of $\prod_{\ell \in S} \GL_2(\mathbb{Z}_\ell)$ (the first factor is the one upon which $\GL_2(\mathbb{Z}_p)$ acts).   Let $\Theta(\lambda, \Sigma)$ denote a stable $\cO$-lattice in $\sigma(\lambda, \Sigma)$ and let $\Theta(\lambda, \Sigma)^{d} = \Hom_{\cO}(\Theta(\lambda, \Sigma), \cO)$. We use the same symbol to denote the corresponding local system on $X_1(N_0)_{\Qbar}$. The \'etale cohomology $H^{1}_{\et}(X_1(N_0)_{\Qbar},\Theta(\lambda, \Sigma)^d)$ has a natural action of the Hecke algebra 
\begin{equation*}
\T = \cO[T_\ell,S_\ell \mid \ell \not\in S \text{~and~} \ell \nmid N_0]. 
\end{equation*}
Denote by $\fm(\rhobar) \subseteq \T$ the maximal ideal corresponding to $\rhobar.$
Finally, we set
\begin{equation*}
H(\lambda, \Sigma) : = H_{\et}^1(X_1(N_0)_{\Qbar},\Theta(\lambda, \Sigma)^d)_{\fm(\rhobar)}\otimes_{\cO} E.
\end{equation*}
The global deformation ring of $\rhobar$ acts on $H(\lambda,\Sigma)$ because the \'etale cohomology carries a Galois action. By local-global compatibility, the action factors through the action of $\T$ and $R(\lambda,\Sigma)$.  Note that $H(\lambda,\Sigma)$ has finite support in $\Spec(R(\lambda,\Sigma)[1/\varpi])$, and the points in the support are the {\em modular points} on $\Spec(R(\lambda,\Sigma))$.

\begin{defn}\label{defn:Naut}
For each Hodge type $\lambda$, inertial type $\Sigma$, and minimal prime $\mathfrak{P}\in\Min(R(\lambda,\Sigma))$, set $$ N_{\aut,\rhobar}(\mathfrak{P}) :=\dim_E \left(H(\lambda,\Sigma)/\mathfrak{P}H(\lambda,\Sigma)\right).$$ These values extend uniquely by $\Z$-linearity to a homomorphism from the free abelian group on the disjoint union of the sets $\Min(R(\lambda,\Sigma))$ over all such pairs $(\lambda,\Sigma)$ to $\Z$.
\end{defn}

\begin{rmk}
The notation $ N_{\aut,\rhobar}(\mathfrak{P})$ differs from the notation in the introduction by a factor of four due to our use of \'etale cohomology and the introduction of the auxiliary prime $\ell_0$. 
\end{rmk}

When $E$ is sufficiently large (see Section \ref{subsec:count_type} below), the choice of $\mathfrak P$ corresponds to the choice of $(\mathfrak P_\ell)_{\ell \in S}$ with $\mathfrak P_\ell \in \Min(R_\ell)$. Then, informally, $N_{\aut,\rhobar}(\mathfrak P)$ is the number of Hecke eigenvectors whose associated Galois representations $\rho$ have the property that for every $\ell\in S$, the restriction $\rho|_{G_{\Q_\ell}}$ defines a point on $\Spec(R_\ell/\mathfrak P_\ell[1/\varpi]) \subseteq \Spec(R_\ell[1/\varpi])$.

\subsection{Summary of patching}\label{subsec:patching}
We analyze modular points using the Taylor--Wiles--Kisin patching construction (\cite{wiles1995modular,Taylor_Wiles_1995ring,kisin2009moduli}) together with the type theory developed in \cite{CDT1999BarsottiTate}. We fix a set $S$ of primes as above, and we also assume:
\begin{itemize} 
\item $S$ contains all vexing primes for $\rhobar$. (Recall that a prime $\ell\neq p$ is \emph{vexing} for $\rhobar$ if $\ell\equiv -1\pmod p$ and $\rhobar_\ell$ is absolutely irreducible, but its restriction to $I_{\Q_\ell}$ is reducible over $\Fpbar$.)
\end{itemize}
Let
\begin{equation*}
R_S = \widehat{\bigotimes_{\ell \in S}} R_{\rhobar_\ell}^{\square}.
\end{equation*}
The patching construction (imposing minimal level lifting away from $S$) then produces integers $g,h\geq 0$, a regular local ring $S_{\infty} = \cO[\![y_1, \ldots, y_g]\!]$, and an $\cO$-algebra map
\begin{equation*}
S_\infty \rightarrow R_{\infty} := R_S\llbracket x_1,\ldots,x_h\rrbracket.
\end{equation*}
We emphasize that this map is independent of the type specification $(\lambda,\Sigma)$ at $S$. For each such specification, the patching construction also produces an $R_\infty$-module $M_\infty(\Theta(\lambda,\Sigma))$. Local-global compatibility implies the $R_\infty$-module action on $M_\infty(\Theta(\lambda,\Sigma))$ factors through
\begin{equation*}
R_\infty(\lambda,\Sigma) := R_\infty\widehat{\otimes}_{R_S} R(\lambda,\Sigma) \simeq R(\lambda,\Sigma)\llbracket x_1,\dotsc,x_h\rrbracket.
\end{equation*}
The remaining important properties are summarized in the next result. Let $\fa = (y_1,\dotsc,y_g) \subseteq S_\infty$.
\begin{prop}\label{prop:patching_outcome}
Let $\lambda$ and $\Sigma$ be a type specification at $S$.  Assume that $R(\lambda,\Sigma)\neq 0.$
    \begin{enumerate}[label=(\roman*)]
        \item \label{enum_item:max_CM} The patched module $M_\infty(\Theta(\lambda, \Sigma))$ is a maximal Cohen--Macaulay module over $R_\infty(\lambda,\Sigma)$, and it is finite free over $S_\infty$.\label{enum_item:finite_free_patch}
\item \label{enum_item:quotient_patch}The patched module satisfies 
\begin{equation*}
M_\infty(\Theta(\lambda, \Sigma))\otimes_{S_\infty}S_\infty/\mathfrak{a} \xrightarrow{\sim} H_{\et}^1(X_1(N_0)_{\Qbar},\Theta(\lambda, \Sigma)^d)_{\fm(\rhobar)}.
\end{equation*}
        \item  The support of $M_\infty(\Theta(\lambda, \Sigma))$ in $\Spec(R_\infty)$ is $\Spec(R_\infty(\lambda, \Sigma))$ and $S_\infty \rightarrow R_\infty(\lambda,\Sigma)$ is finite.\label{enum_item:support_patch}
        \item The patched-module $M_\infty(\Theta(\lambda, \Sigma))$ has generic rank four over $R_\infty(\lambda, \Sigma)$.\label{enum_item:rank_one_patch}
    \end{enumerate}
\end{prop}

\begin{proof}
Parts \ref{enum_item:finite_free_patch}, \ref{enum_item:quotient_patch}, and the finiteness
assertion in \ref{enum_item:support_patch} are standard outcomes of the patching construction. 

The full support assertion in \ref{enum_item:support_patch} is also well known and can be established by the methods of Kisin using the Breuil--M\'ezard conjecture. For completeness, we give
a short proof using the recent work of Emerton--Gee--Pan--Zhu on prescribed lifts. By \ref{enum_item:max_CM}, the support of $M_\infty(\Theta(\lambda,\Sigma))$ is a union of irreducible components of $\Spec(R_\infty(\lambda,\Sigma))$. It therefore suffices to show that every irreducible component contains a regular point in the support of the patched module. Fix an irreducible component $C$ of $\Spec(R_\infty(\lambda,\Sigma))$, which corresponds to a choice of an irreducible component of $\Spec(R_\ell)$ for each $\ell\in S$, as explained in Section~\ref{subsec:count_type}. 
By the Kronecker--Weber theorem, we may fix a global lift of $\det\rhobar$ compatible with the prescribed local types and minimal ramification away from $S$. Since $p>2$, twisting by unramified characters identifies the irreducible components of each $R_\ell$ with those of its fixed-determinant quotient (cf.~\cite[Lemma~4.3.1]{EmertonGee2014Geometric}). By \cite[Theorem~1.1.1 and Remark~1.1.2]{EGPZ}, there exists a global lift $\rho:G_{\Q}\to\GL_2(\Qpbar)$ of $\rhobar$ whose restrictions at the primes in $S$ lie on the prescribed components and which is minimally ramified away from $S$. Note that when $p=5$, the non-exceptionality hypothesis is automatic over $\Q$, since $\PGL_2(\F_5)\xrightarrow{\sim} S_5$ has no quotient isomorphic to $\Gal(\Q(\zeta_5)/\Q)\xrightarrow{\sim}\Z/4\Z$. By the Fontaine--Mazur conjecture established in \cite[Corollary~2.2.17]{Kisin-FontaineMazur}, together with the subsequent removal of certain local restrictions (\cite{Paskunas2015BMConjecture, Hu_Tan_2015_BMConjecture, Tung2018Automorphy,Tung2021Modularity}), the representation $\rho$ is modular. By local-global compatibility and newform theory, it lies in the support of $H(\lambda,\Sigma).$ Thus, by \ref{enum_item:quotient_patch}, $C$ contains a point in the support of $M_\infty(\Theta(\lambda,\Sigma))$, which is regular by Remark~\ref{rmk:GL_n_genericity}. This proves the full support assertion. 

To prove part~\ref{enum_item:rank_one_patch}, we adapt the arguments of \cite[Lemma~4.18]{six_author_patch_p_adic_llc} and \cite[Lemma~5.3.1]{CDT1999BarsottiTate}. By \ref{enum_item:max_CM}, the module $M = M_\infty(\Theta(\lambda, \Sigma))[1/\varpi]$ is maximal Cohen--Macaulay over the generic fiber $X = \Spec(R_{\infty}(\lambda, \Sigma)[1/\varpi])$ and hence locally free on the regular locus of $X$. 
By \ref{enum_item:quotient_patch} and \ref{enum_item:support_patch}, each component of $X$ contains a modular point in the support of $H(\lambda,\Sigma)$. Such points lie in the regular locus by Remark~\ref{rmk:GL_n_genericity}. It therefore suffices to show $M$ has rank four at every modular point.

Fix a modular point $x$. It corresponds to a modular Galois representation $\rho_x:G_{\Q}\to \GL_2(E)$ and a cuspidal automorphic representation $\pi={\bigotimes'_\ell} \pi_\ell$.  For each $\ell$, put $n_\ell = v_{\ell}(N_0)$ and $K_\ell = U_1(\ell^{n_\ell})$ following the notation in \cite[Section 4.2]{CDT1999BarsottiTate}. Set $K^S = \prod_{\ell\notin S}K_\ell$ and write $\pi^S = \bigotimes_{\ell\notin S}'\pi_\ell$ for the restricted tensor product away from $S$.
Then, by local-global compatibility (see \cite[Theorem 2.5.1]{Emerton-LocalGlobalConjecture} for instance) we have
$$
H(\lambda, \Sigma)[\pi] \simeq 
\rho_x
\otimes_E
(\pi^S)^{K^S}
\otimes_E
\bigotimes_{\ell\in S}
\Hom_{\GL_2(\Z_\ell)}(\sigma_\ell,\pi_\ell).
$$
We now compute the dimensions of these factors. By Henniart's multiplicity-one result for inertial types \cite[Section A.1.5]{BreuilMezard-Multiplicities}, we have
$$
\dim_E \Hom_{\GL_2(\mathbb{Z}_{\ell})}(\sigma_{\ell}, \pi_{\ell}) = 1,
$$
for all $\ell \in S$. 

For $\ell \notin S$, the formula in \cite[Lemma 4.2.1]{CDT1999BarsottiTate} gives $$\dim_E \pi_\ell^{K_\ell} = \dim_E \pi_{\ell}^{U_1(\ell^{n_\ell})} = \max\{0, n_\ell-c_\ell+1\}$$ where $c_\ell$ is the conductor exponent of $\pi_\ell.$
When $\ell \notin S\sqcup \{\ell_0\},$ we have $c_\ell = n_\ell$ so $\pi_\ell^{K_\ell}$ is one dimensional. When $\ell = \ell_0$, we have $c_{\ell_0}=0$ because $\pi_{\ell_0}$ is unramified and $n_{\ell_0}=1$ by the definition of $N_0$. Thus $\pi_{\ell_0}^{K_{\ell_0}}$ is two dimensional. So $(\pi^S)^{K^S}$ has dimension two. Since $\rho_{x}$ is two dimensional, $H(\lambda,\Sigma)[\pi]$ has dimension four. This proves that $M$ has rank four at the point $x$.
\end{proof} 

\begin{rmk} \label{rmk:auxiliary_prime_no_newforms}
At the rational level, where $p$ is inverted, one could also directly define $H(\lambda,\Sigma)$ at level $N_0'$, and then the value of $N_{\aut,\rhobar}(-)$ at level $N_0$ is equal to twice that at level $N_0'$, by choice of $\ell_0$ (as the proof above essentially shows).
\end{rmk}

The link between patching and counting modular points is the proposition below, which technically requires the following (well-known) lemma.

\begin{lemma}\label{lemma:completed_tensor_product}
Let $A_1, A_2$ be two complete local Noetherian $\cO$-algebras with residue field $\F$ that are $\cO$-flat, reduced, and equidimensional. Then $A_1\widehat{\otimes}_{\cO} A_2$ is a complete local Noetherian $\cO$-algebra with residue field $\F$ that is $\cO$-flat, reduced, and equidimensional.
\end{lemma}
\begin{proof}
Let $A = A_1\widehat{\otimes}_{\cO} A_2$. Part (2) of \cite[Lemma 1.3]{Thorne-ReducibleAutomorphy} implies $A$ is a complete local Noetherian $\cO$-algebra with residue field $\F$, and part (1) of {\em loc.\ cit.}\ implies $A$ is $A_1$-flat and hence $\cO$-flat. Since each $A_i$ is reduced, so is $A_i[1/\varpi]$. Then, \cite[Corollary A.2]{six_author_patch_p_adic_llc} implies $A[1/\varpi]$ is reduced, and hence so is $A$ since $A$ is $\cO$-flat and hence $A \subseteq A[1/\varpi]$. Finally, equidimensionality persists by \cite[Lemma A.1]{HuPaskunas-DeformationRings}.
\end{proof}

\begin{prop}\label{prop:patching_multiplicity}
Let $\lambda$ and $\Sigma$ be a specification of types at $S$, and let $\mathfrak P \in \Min(R(\lambda,\Sigma))$. Write $\mathfrak P_\infty = \mathfrak P R_\infty(\lambda,\Sigma)$. Then,
\begin{equation*}
 N_{\aut,\rhobar}(\mathfrak P) = 4 \cdot e_{\Sbar_\infty}\left(
        \mathfrak m_{\Sbar_\infty},
        \Rbar_\infty(\lambda,\Sigma)/
        \mathfrak P_\infty\Rbar_\infty(\lambda,\Sigma)
    \right).
\end{equation*}
\end{prop}

\begin{proof}
Our goal is to apply Theorem \ref{thm:main_comm_alg}. Let $S = S_\infty$ and $R = R_\infty(\lambda,\Sigma)$. By Lemma \ref{lemma:completed_tensor_product} and part \ref{enum_item:support_patch} of Proposition \ref{prop:patching_outcome}, the ring-theoretic setup of Theorem \ref{thm:main_comm_alg} holds. Let $M = M_\infty(\Theta(\lambda,\Sigma))$, so $M$ is a finite $R$-module (since it is finite even over $R_\infty$). Now let $\mathfrak p = \mathfrak a$. The assumptions in Theorem \ref{thm:main_comm_alg} are valid: assumption \ref{thm_ass:main_comm_alg:prime} holds by Remark \ref{rmk:GL_n_genericity} and Proposition \ref{prop:patching_outcome}\ref{enum_item:quotient_patch}, assumption \ref{thm_ass:main_comm_alg:free} holds by Proposition \ref{prop:patching_outcome}\ref{enum_item:finite_free_patch}, and assumption \ref{thm_ass:main_comm_alg:rankone} holds by Proposition \ref{prop:patching_outcome}\ref{enum_item:rank_one_patch}. For $\mathfrak P_\infty \in \Min(R)$, we conclude that
\begin{align*}
N_{\aut,\rhobar}(\mathfrak P) &= \rank_{S_\infty,\mathfrak a}
\left(
    M_\infty(\Theta(\lambda,\Sigma))/
    \mathfrak P_\infty M_\infty(\Theta(\lambda,\Sigma))
\right) & \text{(Proposition \ref{prop:patching_outcome}\ref{enum_item:quotient_patch})}\\
&= 4 \cdot e_{\Sbar_\infty}
\left(
    \mathfrak m_{\Sbar_\infty},
    \Rbar_\infty(\lambda,\Sigma)/
    \mathfrak P_\infty\Rbar_\infty(\lambda,\Sigma)
\right) & \text{(Theorem \ref{thm:main_comm_alg})}.&\qedhere
\end{align*}
\end{proof}

\subsection{Counting with fixed type}\label{subsec:count_type} 
We maintain our choice of $\rhobar$ and $S$ as in Section \ref{subsec:patching}. We also fix any $\Sigma = \{\sigma_{\ell}\}_{\ell \in S}$, and our definition $R(\lambda,\Sigma)$ as in the prior section.

For each $\ell \in S$, let $\mathcal S(\rhobar_\ell)$ be as just after Definition \ref{defn:basis_cycle_groups}. We write $\mathcal S(\rhobar) = \prod_{\ell\in S} \mathcal S(\rhobar_\ell)$. Given $\mathfrak Q = (\mathfrak Q_\ell)_{\ell \in S} \in \mathcal S(\rhobar)$ and $\ell \in S \setminus\{p\}$ we choose $\sigma(\mathfrak Q_\ell)$ such that $\mathfrak Q_\ell$ is a minimal prime of $R_{\fQ,\ell} := R_{\rhobar_\ell}(\sigma(\mathfrak Q_\ell))$, and we choose a $p$-adic Hodge-type $\lambda_{\mathfrak Q}$ such that $\mathfrak Q_p$ is a minimal prime of $R_{\fQ,p} := R_{\rhobar_p}(\lambda_{\mathfrak Q},\sigma(\mathfrak Q_p))$ where $\sigma(\mathfrak Q_p) = \sigma_{\crys}(1)$. (Of course $\lambda_{\mathfrak Q}$ depends only on $\mathfrak Q_p$.) Define $\Sigma_{\mathfrak Q} = (\sigma(\mathfrak Q_\ell))_{\ell \in S}$ and hence we get $R_{\fQ} := R(\lambda_{\mathfrak Q},\Sigma_{\mathfrak Q})$. After replacing $E$ by a sufficiently large finite extension, we assume:
\begin{itemize}
\item For $R = R_{\rhobar_\ell}^{\square}$ with $\ell \in S\setminus\{p\}$ or $R=R_{\fQ,p}$ with $\mathfrak Q \in \cS(\rhobar)$ or $R = R_{\rhobar_p}(\lambda,\sigma_p)$ and each $\mathfrak p \in \Min(R)$, the quotient $R/\mathfrak p$ is geometrically integral.
\end{itemize}
(Since $\lambda,\Sigma$ are fixed and $\mathcal S(\rhobar)$ is finite, there are a finite number of $R$, hence a single $E$ suffices.) 

By \cite[Lemma 3.3(5)]{BLGHT2011family}, for each $\mathfrak Q=(\mathfrak Q_\ell)_{\ell \in S} \in \cS(\rhobar)$, there exists a unique minimal prime of $R_{\fQ}$, which we denote by $\mathfrak Q$ still, such that
\begin{equation*}
R_{\fQ}/\mathfrak Q R_{\fQ} \simeq \widehat{\bigotimes}_{\ell \in S} R_{\fQ,\ell}/\mathfrak Q_{\ell}R_{\fQ,\ell}.
\end{equation*} 
Analogously, if $\mathfrak P \in \Min(R(\lambda,\Sigma))$ is a minimal prime there is a unique collection $(\mathfrak P_{\ell})_{\ell \in S}$ with $\mathfrak P_\ell \in \Min(R_\ell)$ such that
\begin{equation*}
R(\lambda,\Sigma)/\mathfrak P R(\lambda,\Sigma) \simeq \widehat{\bigotimes}_{\ell \in S} R_\ell/\mathfrak P_\ell R_\ell.
\end{equation*}
We write $\mathfrak P = (\mathfrak P_\ell)_{\ell \in S}$ in this case.

By Theorem \ref{thm:main_cycle_exp},
for each $\ell \in S$ there exists $a_{\fQ_\ell}(\fP_\ell) \in \Z$ such that
\begin{equation} \label{eqn:local_cycle_decomposition}
Z(\Rbar_{\ell}/ \mathfrak{P}_{\ell} \Rbar_{\ell}) = \sum_{\mathfrak{Q}_{\ell} \in \cS(\rhobar_{\ell})}  a_{\mathfrak{Q}_{\ell}}(\mathfrak{P}_{\ell}) \spz(\mathfrak{Q}_{\ell}) \in \mathcal Z(\Rbar_{\rhobar_\ell}^{\square}) \;\;\;\;\;\; \left(\spz(\mathfrak Q_\ell) = Z(\Rbar_{\mathfrak Q,\ell}/\mathfrak Q_\ell \Rbar_{\mathfrak Q,\ell})\right).
\end{equation} 
By \cite[Lemma~2.2.14]{EmertonGee2014Geometric} (a product rule for cycle expansions), we get a total cycle expansion
\begin{equation}\label{eqn:S_cycle_decomposition}
Z(\Rbar(\lambda,\Sigma)/\mathfrak P \Rbar(\lambda,\Sigma)) = \sum_{\mathfrak Q \in \mathcal S(\rhobar)} a_{\mathfrak Q}(\fP) \spz(\fQ) \in \mathcal Z(\Rbar_{S}),
\end{equation}
where $a_{\mathfrak Q}(\mathfrak P) = \prod_{\ell\in S} a_{\mathfrak Q_\ell}(\mathfrak P_\ell)$ and $\spz(\mathfrak Q) = Z(\Rbar_{\mathfrak Q}/\mathfrak Q \Rbar_{\mathfrak Q})$.

We now state the following theorem, with the hypotheses reviewed.

\begin{thm} \label{thm:fixed_type}
Assume that $\rhobar|_{G_{\Q(\zeta_p)}}$ is absolutely irreducible and $S$ contains $p$ and all the vexing primes. Let $\lambda$ and $\Sigma$ be a specification of types at $S$. Then, for each $\mathfrak P \in \Min(R(\lambda,\Sigma))$, and given \eqref{eqn:S_cycle_decomposition}, we have
\begin{equation*}\label{eqn:fixed_type_modular_point_count}    
        N_{\aut,\rhobar}(\mathfrak{P})
        = \sum_{\mathfrak{Q} \in \cS(\rhobar) } a_{\mathfrak Q}(\mathfrak P) N_{\aut,\rhobar}(\mathfrak{Q}). 
\end{equation*}
\end{thm}
\begin{proof}
We may (and do) apply the patching setup as in Section \ref{subsec:patching}, with the notations as in {\em loc.\ cit.} In particular, let $\mathfrak P_\infty = \mathfrak P R_\infty(\lambda,\Sigma)$, $R_{\fQ,\infty} = R_\infty(\lambda_{\fQ},\Sigma_{\fQ})$, and $\fQ_\infty =\fQ R_{\fQ,\infty}$. Since $R_\infty = R_S\llbracket x_1,\dotsc,x_h\rrbracket$, from \eqref{eqn:S_cycle_decomposition} we get a cycle expansion
\begin{equation}\label{eqn:infinity_cycle_exp}
Z(\Rbar_\infty(\lambda,\Sigma)/\mathfrak P_\infty\Rbar_\infty(\lambda,\Sigma)) = \sum_{\mathfrak Q \in \mathcal S(\rhobar)} a_{\mathfrak Q}(\mathfrak P)\cdot Z(\Rbar_{\fQ,\infty}/\mathfrak Q_\infty \Rbar_{\fQ,\infty})
\end{equation}
in $\mathcal Z(\Rbar_\infty)$. Applying $e_{\Sbar_\infty}(\mathfrak m_{\Sbar_\infty},-)$ to both sides of \eqref{eqn:infinity_cycle_exp} we deduce
\begin{equation}\label{eqn:eSinf_expansion}
e_{\Sbar_\infty}(\mathfrak m_{\Sbar_\infty},Z(\Rbar_\infty(\lambda,\Sigma)/\mathfrak P_\infty\Rbar_\infty(\lambda,\Sigma))\\ = \sum_{\mathfrak Q \in \cS(\rhobar)} a_{\mathfrak Q}(\mathfrak P) \cdot e_{\Sbar_\infty}(\mathfrak m_{\Sbar_\infty},Z(\Rbar_{\fQ,\infty}/\mathfrak Q_\infty \Rbar_{\fQ,\infty})).
\end{equation}
Note $\Rbar_\infty(\lambda,\Sigma)/\mathfrak P_\infty \Rbar_\infty(\lambda,\Sigma)$, and each $\Rbar_{\fQ,\infty}/\mathfrak Q_\infty \Rbar_{\fQ,\infty}$, is finite over $\Sbar_\infty$ by Proposition \ref{prop:patching_outcome}\ref{enum_item:support_patch}, and each has dimension $d = \dim(\Sbar_\infty)$. Thus the theorem now follows from Proposition \ref{prop:S_mult_R_module_and_R_cycle_are_equal}  (with $S = \Sbar_\infty$, $A = \Rbar_\infty$, and the obvious $M$) and Proposition \ref{prop:patching_multiplicity} applied successively to \eqref{eqn:eSinf_expansion}.
\end{proof}

\begin{rmk}\label{rmk:same_cycle_same_seed}
More generally, the proof of Theorem~\ref{thm:fixed_type} shows that any $\Z$-linear relation among the specializations $\mathrm{sp}(\mathfrak P)$ induces the same relation among the corresponding values $N_{\aut,\rhobar}(\mathfrak P)$. In particular, if $\mathrm{sp}(\mathfrak P_1)=\mathrm{sp}(\mathfrak P_2)$, then $$N_{\aut,\rhobar}(\mathfrak{P}_1) = N_{\aut,\rhobar}(\mathfrak{P}_2).$$ 
\end{rmk}
\subsection{Counting at minimal level}\label{subsec:count_minimal_level}
In this section, we prove Theorem \ref{thm:intro_count_pts} from the introduction as a nearly direct application of Theorem \ref{thm:fixed_type}. We begin by stating the theorem in its full generality.

In the setting of Section \ref{subsec:modular_setup} we let $S = \{p\}$. We specify the type at $p$ by a regular $p$-adic Hodge-type $\lambda = (a,a+b+1)$ and $\sigma_p = \sigma_{\crys}(1) = 1$. Thus $R_p = R_{\rhobar_p,\crys}^{\Box}(\lambda)$. 
The space $S_{b+2}(\Gamma_1(N(\rhobar)),\cO)$ carries a natural action of $\T$. After localizing at $\fm(\rhobar\otimes\omega^{-a})$, we obtain an action of $R_p$ by restricting the associated Hecke-algebra-valued Galois representation to $G_{\Qp}$, twisting by $\chi_{\cycl}^a$, and choosing a framing.

For a minimal prime $\fP \in \Min(R_p)$, the Eichler--Shimura isomorphism (and that $\rhobar$ and its cyclotomic twists are irreducible) implies
\begin{equation} \label{eqn:scaling_Naut_Nrhobar}
N_{\aut,\rhobar}(\fP) = 4\cdot \dim_E S_{b+2}(\Gamma_1(N(\rhobar)),\mathcal O)_{\mathfrak m(\rhobar\otimes \omega^{-a})} \otimes_{R_p} (R_p/\fP R_p) [1/\varpi].
\end{equation}

In the case $\rhobar_p$ is not both split and $p$-distinguished, by Remark \ref{rmk:basis_of_cycle_group_ell_is_p} and Theorem \ref{thm:main_cycle_exp}, there exists $a_{m,n}(\fP) \in \Z$ such that
\begin{equation}\label{eqn:nonsplit_cycle_exp}
Z(\Rbar_p/\fP \Rbar_p) = \sum_{m,n} a_{m,n}(\fP) \cC_{m,n},
\end{equation}
with $\cC_{m,n}$ the Breuil--M\'ezard cycle as in Theorem \ref{thm:geometric_BM}. If $\rhobar_p$ {\em is} split and $p$-distinguished, choose $m$ such that $\rhobar'=\rhobar\otimes \omega^{-m}$ is unramified at $p$, and let $u=\alpha,\beta$ be the eigenvalues of $\rhobar'(\Frob_p)$.  For each $u$, we set $\cC_{m,p-2}^{u}$ as in Remark \ref{rmk:basis_of_cycle_group_ell_is_p}, so that, by Theorem \ref{thm:main_cycle_exp}, 
there exists $a_u(\fP)$ such that
\begin{equation}\label{eqn:split_cycle_exp}
Z(\Rbar_p/\fP \Rbar_p) = a_\alpha(\fP) \cC_{m,p-2}^{\alpha} + a_\beta(\fP)\cC_{m,p-2}^{\beta}.
\end{equation}
\begin{thm}[{Theorem \ref{thm:intro_count_pts}}]\label{thm:intext_minimal_level}
Suppose that $\rhobar|_{G_{\Q(\zeta_p)}}$ is absolutely irreducible. Let $\lambda$ be a regular $p$-adic Hodge type, and assume that $E$ is large enough such that $R_{\rhobar_p,\crys}^{\Box}(\lambda)/\fP$ is geometrically integral for each $\fP \in \Min(R_{\rhobar_p,\crys}^{\Box}(\lambda))$.

Then, for each $\fP \in \Min(R_{\rhobar_p,\crys}^{\Box}(\lambda))$ we have the following.
\begin{enumerate}[label=(\roman*)]
\item \label{thm_part:intext_minimal_level:nonsplit} If $\rhobar_p$ is not both split and $p$-distinguished, then given \eqref{eqn:nonsplit_cycle_exp}, we have
\begin{multline*}\label{eqn:minimal_level_modular_point_count_etale}
\dim_E S_{b+2}(\Gamma_1(N(\rhobar)),\mathcal O)_{\mathfrak m(\rhobar\otimes \omega^{-a})} \otimes_{R_p} (R_p/\fP R_p) [1/\varpi] \\= \sum_{m,n} a_{m,n}(\fP) \dim_E S_{n+2}(\Gamma_1(N(\rhobar)),\cO)_{\mathfrak{m}(\rhobar\otimes \omega^{-m})}[1/\varpi]
\end{multline*}
\item \label{thm_part:intext_minimal_level:split} If $\rhobar_p$ is split and $p$-distinguished, then given \eqref{eqn:split_cycle_exp}, we have
\begin{multline*}
\dim_E S_{b+2}(\Gamma_1(N(\rhobar)),\mathcal O)_{\mathfrak m(\rhobar\otimes \omega^{-a})} \otimes_{R_p} (R_p/\fP R_p) [1/\varpi] \\
= \sum_{u=\alpha,\beta} a_u(\fP)\dim_E S_p(\Gamma_1(N(\rhobar)), \cO)_{\fm(\rhobar\otimes \omega^{-m}),T_p-u}[1/\varpi].
\end{multline*}
\end{enumerate}
\end{thm}

\begin{proof}
Let $\fP \in \Min(R_{\rhobar_p,\crys}^{\Box}(\lambda))$ be arbitrary.
By Theorem \ref{thm:main_cycle_exp}, we may expand the specialization of $\mathfrak P$ in the chosen basis of $\mathcal C(\bar\rho_p)$ as follows.
\begin{equation}\label{eqn:min_level_p_cycle}
Z(\Rbar_p/\fP \Rbar_p) = \sum_{\fQ \in \cS(\rhobar_p)} a_{\fQ}(\fP) \spz(\fQ).
\end{equation}
By \eqref{eqn:scaling_Naut_Nrhobar}, our goal in either part of the theorem is thus to show
\begin{equation}\label{eqn:min_level_goal_eqn}
N_{\aut,\rhobar}(\fP) \overset{?}{=} \sum_{\fQ \in \cS(\rhobar_p)} a_{\fQ}(\fP) N_{\aut,\rhobar}(\fQ).
\end{equation}

Naturally, the proof follows from Theorem \ref{thm:fixed_type}, except {\em loc.\ cit.} was proven under the assumption that types were specified at all vexing primes for $\rhobar$. That technical point can be dealt with as follows.

Let $V$ be the set of vexing primes $\ell$ for $\rhobar$. For such $\ell$, the deformation ring for $\rhobar_\ell$ is described in \cite[Proposition 5.1]{Shotton-BreuilMezard-ANT}. Recall that every characteristic-zero lift of $\rhobar_\ell$
has the same Artin conductor as $\rhobar_\ell$. Set $\cT_\ell = L(\rhobar_\ell|_{I_{\Q_\ell}})$. We may extend scalars on $E$ so that it contains a primitive $p^{v_p(\ell+1)}$-th root of unity, and hence each $\tau_\ell$ is defined over $E$. Moreover, as explained in case (1) in the proof of Theorem \ref{thm:main_cycle_exp}\ref{thm_part:main_cycle_exp:ell_not_p} (and \cite[Proposition 5.1]{Shotton-BreuilMezard-ANT}), the components of $R_{\rhobar_\ell}^{\Box}$ are in bijection with $\cT_\ell$; the bijection is given by $\tau_\ell \leftrightarrow R_{\rhobar_\ell}^{\Box}(\tau_\ell)$. Moreover,  $R_{\rhobar_\ell}^{\Box}(\tau_\ell)$ is formally smooth (hence also geometrically integral). 

Now set $S' = \{p\} \cup V$ and $\cT = \prod_{\ell \in V} \cT_\ell$. Given $\tau \in \cT$, we specify a type at $S'$ by $\lambda$ as fixed and $\Sigma_{\tau}'=(\sigma_\ell)_{\ell \in S'}$ where $\sigma_p = \sigma_0(1)=1$ and $\sigma_\ell=\sigma_0(\tau_\ell)$. Then, 
\begin{equation*}
R(\lambda,\Sigma_\tau') = R_{\rhobar_p,\crys}^{\Box}(\lambda) \widehat{\otimes} \left(\widehat{\bigotimes}_{\ell \in V} R_{\rhobar_{\ell}}^{\Box}(\tau_\ell)\right).
\end{equation*}
Since the factors at primes in  $V$ are formally smooth, $\fP$ generates a canonical prime $\fP_\tau' \in \Min(R(\lambda,\Sigma_{\tau}'))$. Similarly for each $\fQ \in \cS(\rhobar_p)$, we get a canonical prime $\fQ_{\tau}'$ in some other deformation ring with specified types (whose notation we omit). The modular point counts are related simply by
\begin{equation*}
N_{\aut,\rhobar}(\fP) = \sum_{\tau \in \cT} N_{\aut,\rhobar}(\fP_{\tau}') \;\;\;\;\;\;\text{~and~}\;\;\;\;\;\;
N_{\aut,\rhobar}(\fQ) = \sum_{\tau \in \cT} N_{\aut,\rhobar}(\fQ_{\tau}'),
\end{equation*}
the latter for any $\fQ \in \cS(\rhobar_p)$. Thus it suffices to prove \eqref{eqn:min_level_goal_eqn} with $\fP$ and $\fQ$ replaced by $\fP_\tau'$ and $\fQ_\tau'$ for any $\tau \in \cT$. The cycle expansion \eqref{eqn:min_level_p_cycle} implies that we equally have a cycle expansion
\begin{equation*}
Z(\Rbar(\lambda,\Sigma_\tau')/\fP_{\tau}'\Rbar(\lambda,\Sigma_\tau')) = \sum_{\fQ \in \cS(\rhobar_p)} a_{\fQ}(\fP)\spz(\fQ_\tau') \in \cZ(\Rbar_{S'})
\end{equation*}
with coefficients and indexing set independent of $\tau$. In particular, Theorem \ref{thm:fixed_type} now implies \eqref{eqn:min_level_goal_eqn} is valid for $\fP$ replaced by $\fP_\tau'$ and $\fQ$ replaced by $\fQ_\tau'$. Summing over $\tau$ proves \eqref{eqn:min_level_goal_eqn}. Since \eqref{eqn:min_level_goal_eqn} holds for every $\mathfrak P$, the same observation as in Remark \ref{rmk:same_cycle_same_seed} applies at minimal level. Thus \eqref{eqn:scaling_Naut_Nrhobar} yields the desired formula for any choice of expansion in \eqref{eqn:nonsplit_cycle_exp} or \eqref{eqn:split_cycle_exp}. This completes the proof. 
\end{proof}

\begin{rmk}\label{rmk:global_seed_data}
The dimensions of the spaces of cusp forms above are considered seed data for calculating the number of modular points on an arbitrary component in arbitrary weight. When $\rhobar$ has multiple Serre weights, or in case \ref{thm_part:intext_minimal_level:split}, there are multiple seeds and we emphasize that the seed values associated with distinct basis elements need not coincide. 

To illustrate, let $f$ be the weight one eigenform \cite[Newform 31.1.b.a]{lmfdb}, which has complex multiplication (CM) by $F=\Q(\sqrt{-31})$. The prime $p = 7$ splits in $F$ and the $p$-th Hecke polynomial is $t^2 + t + 1$, which has distinct roots modulo $p$. Thus the corresponding local mod $7$ Galois representation $\rhobar_p$ is split and $p$-distinguished. (One can also check $\rhobar$ itself satisfies the Taylor--Wiles assumption.) However, in weight $k = p = 7$, there are four eigenforms $g$ lifting $\rhobar$ and they divide themselves three to one in terms of contributing to the seed data, showing an imbalance. We also found similar examples with $\rhobar_p$ irreducible (\cite[Newform 118.4.a.a]{lmfdb} with $p=5$; see Section \ref{subsec:illustrative_example}) or split but not a twist of unramified (\cite[Newform 52.2.f.a]{lmfdb} with $p = 17$).
\end{rmk}

\begin{rmk}\label{rmk:mult_redundancy}
Despite the possible imbalance of the seed data in Remark \ref{rmk:global_seed_data}, there {\em is} redundancy worth noting. Namely, suppose that $\rhobar_p \simeq \chi_1 \oplus \chi_2$ but $\chi_1\chi_2^{-1} \not\in \{1, \omega^{\pm 1}\}$. As in Proposition \ref{prop:spz_split} the set $\cS(\rhobar_p)=\{\fQ,\fQ'\}$ has size two and if $\fP \in \Min(R_{\rhobar_p,\crys}^{\Box}(\lambda))$ defines a component contributing to the irreducible locus, then $a_{\fQ}(\fP)=a_{\fQ'}(\fP)=:a(\fP)$. Thus in that case the formulas become $$\dim_E S_{b+2}(\Gamma_1(N(\rhobar)),\mathcal O)_{\mathfrak m(\rhobar\otimes \omega^{-a})} \otimes_{R_p} (R_p/\fP R_p) [1/\varpi] = a(\fP)\cdot N$$ where $N$ is the sum of the two seed data. For instance, in Theorem \ref{thm:intext_minimal_level}\ref{thm_part:intext_minimal_level:split}, when $\fP \in \Min(R_{\rhobar_p,\crys}^{\Box}(\lambda))$ defines a component contributing to the irreducible locus, then
\begin{multline*}
\dim_E S_{b+2}(\Gamma_1(N(\rhobar)),\mathcal O)_{\mathfrak m(\rhobar\otimes \omega^{-a})} \otimes_{R_p} (R_p/\fP R_p) [1/\varpi] \\
= a(\fP) \dim_E S_p(\Gamma_1(N(\rhobar)),\cO)_{\fm(\rhobar\otimes\omega^{-m})}[1/\varpi],
\end{multline*}
with no need to further separate out the Frobenius eigenvalues.  (The type of redundancy here is limited to reducible $\rhobar_p$. For instance, the lack of redundancy was noted for the component $Z_2$ in the example of Section \ref{subsec:illustrative_example}.)
\end{rmk}

\begin{rmk}\label{rmk:langpollackwake}
Suppose $\ell$ is a vexing prime for $\rhobar$. A recent result of Lang, Pollack, and Wake (\cite[Theorem 1.1]{LangPollackWake_LevelRaising}) implies the number of modular lifts to level $\Gamma_1(N(\rhobar)) \cap \Gamma_0(\ell^2)$ with prescribed cuspidal type is independent of the cuspidal type. Our method gives a second proof of that result. Indeed, above  we used that each $R_{\rhobar_\ell}^{\square}(\tau_\ell)$ was formally smooth, but a precise examination of \cite[Proposition 5.1]{Shotton-BreuilMezard-ANT} shows the specialization $\spz(R_{\rhobar_\ell}^{\square}(\tau_\ell))$ is independent of $\tau_\ell$. In terms of our argument, $N_{\aut,\rhobar}(\fP_{\tau}') = N_{\seed,\rhobar}({\rm sp}(\mathfrak{P}_\tau'))$ is independent of $\tau$, which is the independence seen by Lang, Pollack, and Wake's theorem. Similarly, the portion of \cite[Theorem 1.2]{LangPollackWake_LevelRaising} that pertains just to counting eigenforms satisfying level-raising congruences  can be obtained by our method and precise examination of \cite[Propositions 5.6 and 5.8]{Shotton-BreuilMezard-ANT}. (This is assuming we impose our running assumptions on $\rhobar$; the paper \cite{LangPollackWake_LevelRaising} proves more general results, including counting Eisenstein congruences.)
\end{rmk}

\section{Counting components on local deformation spaces}\label{sec:count_comps}

In this section, we prove Theorem \ref{thm:intro_count_comps}. In Section \ref{subsec:ghost_review}, we review the ghost conjecture on slopes of Hecke operators for certain $\GL_2(\Qp)$-representations $\Htilde$. In Section \ref{subsec:paskunas}, we review how constructions of Pa\v{s}k\={u}nas (\cite{Paskunas-IHESPaper,Paskunas2015BMConjecture, SixAuthors-GL2Qp}) connect to the ghost conjecture theory. The main outcome of those first two sections is a criterion (Theorem \ref{thm:mult_count}, Corollary \ref{cor:mult_one}) that shows the number of formally smooth components is bounded below by the number of multiplicity one slopes in the ghost conjecture theory. A lower bound for the number of such slopes is established in Section \ref{subsec:ghost_proof}; we refer the reader there for comments on the strategy.

\subsection{Setup}\label{subsec:comp_context}
We assume $p > 3$. We fix $\rbar : G_{\Qp} \rightarrow \GL_2(\F)$ a non-split extension
\begin{equation}\label{eqn:rbar_ext}
0 \rightarrow \chi_1 \rightarrow \rbar \rightarrow \chi_2 \rightarrow 0,
\end{equation}
with $\chi_i : G_{\Qp} \rightarrow \F^\times$ characters such that $\chi_1|_I = \omega^{m + n + 1}$ and $\chi_2|_I = \omega^{m}$ and $1 \leq n \leq p-4$. Such an $\rbar$ has a unique Serre weight $\sigmabar = \Sym^n(\Fp^2)\otimes{\det}^m$. The constraint on $n$ is imposed in order to apply \cite{LTXZ-LocalGhost,LTXZ-GhostProof}.

By a classical weight, we mean an integer $k \geq 2$ such that $k-2 \equiv n + 2m \bmod p-1$. For such $k$, let $\lambda_k = (0,k-1)$, $\Theta_k = \Sym^{k-2}(\cO^2) \subseteq \Sym^{k-2}(E^2)$, and 
\begin{equation*}
\Theta_k^d = \Hom_{\cO}(\Theta_k,\cO).
\end{equation*}
So, $\Theta_k$ is a left $\cO$-linear module over the monoid $M := \GQp \cap M_2(\Zp)$, and $\Theta_k^d$ is a left $\cO$-linear module over the inverse monoid $M^{-1}$.

Let $R_{\rbar}$ be the universal deformation ring (without framings) and $R_{\rbar}^k = R_{\rbar,\crys}(\lambda_k)$. Set $\cX_{\rbar}^k = \mSpec(R_{\rbar}^k[1/\varpi])$. For $\fn \in \cX_{\rbar}^k$, its residue field $L_{\fn}$ is a finite extension of $E$. Given $T \in R_{\rbar}^k[1/\varpi]$ we let $T(\fn)$ be its image in $L_{\fn}$. We also let $r_{\fn} : G_{\Qp} \rightarrow \GL_2(L_{\fn})$ be the corresponding crystalline representation. Let $\pi_\fn$ be the unramified principal series representation of $\GQp$ over $\ovl{L}_{\fn}$ associated with $\WD^{\ast}(r_{\fn})$ by the local Langlands correspondence ($r_p(-)$, as normalized in \cite{SixAuthors-GL2Qp}). Let $\cH = E[T_p, S_p^{\pm 1}]$. As in \cite[Section 2.3]{SixAuthors-GL2Qp} there is a unique $E$-algebra morphism $\eta_k : \cH \rightarrow R_{\rbar}^k[1/\varpi]$ such that for all $\fn \in \cX_{\rbar}^k$, the eigenvalues of $T_p=[\GZp\begin{smallpmatrix} p & \\ & 1 \end{smallpmatrix}\GZp]$ and $S_p=[\GZp\begin{smallpmatrix} p & \\ & p \end{smallpmatrix}\GZp]$ acting on $\pi_{\fn}^{\GZp}$ are $\eta_k(T_p)(\fn)$ and $\eta_k(S_p)(\fn)$ (respectively). Equivalently, the characteristic polynomial of the crystalline Frobenius acting on $D_{\crys}^\ast(r_{\fn})$ is $t^2 - \eta_k(T_p)(\fn)t + p\eta_k(S_p)(\fn)$.

\subsection{The ghost conjecture}\label{subsec:ghost_review}
Let $\Htilde$ be a finitely generated left $\cO\llbracket \GZp\rrbracket$-module such that the $\cO[\GZp]$-module structure extends to an $\cO[\GQp]$-module structure. For a classical weight $k$, define
\begin{equation*}
S_{\Htilde,k}^{\ur} := \Hom_{\cO\llbracket \GZp\rrbracket}^{\cts}(\Htilde, \Theta_k^d).
\end{equation*}
This is a finite free $\cO$-module, equipped with a natural action of $T_p$, and $S_p^{\pm 1}$ acts on $S_{\Htilde,k}^{\ur}[1/\varpi]$. Precisely, for $T_p$, we write $\GZp \begin{smallpmatrix} p & 0 \\ 0 & 1 \end{smallpmatrix} \GZp = \bigsqcup_j \GZp w_j$, and then for $\phi \in S_{\Htilde,k}^{\ur}$ we have
\begin{equation*}
(T_p\phi)(v) = \sum_{j} w_j^{-1}\phi(w_jv),
\end{equation*}
with the action of $w_j^{-1}$ on $\Theta_k^d$ being via the action of the monoid $M^{-1}$ above.

The following is from \cite[Definition 8.2]{LTXZ-GhostProof}. Recall, $\rbar$ is fixed and its Serre weight is $\sigmabar$. We define $\sigmabar^{\vee} = \Hom_{\F}(\sigmabar,\F)$ as a left $\GFp$-representation (which is the Pontryagin dual with its contragredient action).

\begin{defn}\label{defn:aug_proj}
An augmented projective $\OGZp$-module is a finitely generated left projective $\OGZp$-module $\Htilde$ such that the $\cO[\GZp]$-module structure extends to an $\cO[\GQp]$-module structure. In addition, we say:
\begin{enumerate}[label=(AP\textsubscript{\roman*})]
\item \label{defn_part:aug_proj:prim}
$\Htilde$ is primitive if it is the projective envelope of $\sigmabar^{\vee}$ as a left $\cO\llbracket \GZp\rrbracket$-module.
\item \label{defn_part:aug_proj:arith}
$\Htilde$ is arithmetic if it is equipped with a continuous $R_{\rbar}$-action that commutes with the $\GQp$-action and such that, for all classical weights $k$, the induced action on $S_{\Htilde,k}^{\ur}$ factors through $R_{\rbar}^k$, and $\cH$ acts on $S_{\Htilde,k}^{\ur}[1/\varpi]$ via $\cH\xrightarrow{\eta_k} R_{\rbar}^k[1/\varpi]$.
\end{enumerate}
\end{defn}

\begin{rmk}\label{rmk:ghost_normalization}
The definitions and notation come from \cite{LTXZ-LocalGhost,LTXZ-GhostProof}, with two main differences. First, in {\em op.\ cit.}, the authors use right actions. To compare, it is useful to note that $\Theta_k^d$ with its natural right action is isomorphic to $\Sym^{k-2}(\cO^2)$ with the action defined in \cite[Section 2.5(4)]{LTXZ-GhostProof} (the transpose of the natural left action). The same applies for comparing $\sigmabar^{\vee}$ here to $\sigmabar$ in {\em op.\ cit.} Second, in defining $S_{\Htilde,k}^{\ur}$, we have also chosen $a = n$ and $b = m$, and $s_{\varepsilon} = m$, so that $\varepsilon = 1 \times \omega^{k-2}$, in {\em op.\ cit.}
\end{rmk}

We now aim to state the local ghost theorem for a fixed $\Htilde$. Let $\Iw_p \subseteq \GZp$ be the subgroup of matrices that are upper triangular modulo $p$. The finite free $\cO$-module $S_{\Htilde,k}^{\Iw} = \Hom_{\cO\llbracket \Iw_p \rrbracket}^{\cts}(\Htilde,\Theta_k^d)$ is equipped with an action of $U_p=[\Iw_p\begin{smallpmatrix} p & 0\\0 & 1 \end{smallpmatrix}\Iw_p]$. As with classical $p$-stabilization, the eigenvalues of $U_p$ on $S_{\Htilde,k}^{\Iw}$ are either $\pm p^{\frac{k-2}{2}}$ or roots of $x^2 - a_px + p^{k-1}$ where $a_p$ is an eigenvalue of $T_p$ acting on $S_{\Htilde,k}^{\ur}$ (\cite[Remark 3.4, Remark 3.8]{LTXZ-GhostProof}). Let $\dur_k$ and $\diw_k$ be the $\cO$-ranks of $S_{\Htilde,k}^{\ur}$ and $S_{\Htilde,k}^{\Iw}$, respectively. By \cite[Proposition 2.7]{BergdallPollack-Snake} (see also \cite[Section 4.6]{LTXZ-LocalGhost}), assuming we take $0\leq m \leq p-2$, we have
\begin{equation}\label{eqn:d_formulas}
\dur_k = (\Sym^{k-2}(\Fp^2):\sigmabar); \quad\quad\quad\quad  \diw_k = 2\bigg\lfloor\frac{k-2-m}{p-1}\bigg\rfloor + 2.
\end{equation}
Both formulas depend just on $\sigmabar$, rather than  $\Htilde$ (essentially by \ref{defn_part:aug_proj:prim} in Definition \ref{defn:aug_proj}).

Let $\cW$ be the connected component of the $p$-adic weight space consisting of  $\kappa : \Zp^\times \rightarrow \Gm$ such that $\kappa|_{(\Zp^\times)_{\mathrm{tor}}}(z)= z^{n + 2m}$. Note $\cW$ is an open disc, and $w_\kappa = \kappa(1+p)-1$ defines a coordinate on $\cW$. We view a classical weight $k$ as the $p$-adic weight $z \mapsto z^{k-2}$.  Given such a $k$, define
\begin{equation*}
(m_i(k))_{i\geq 0} = (0,\dotsc,0,1,2,3,\dotsc,\mu-1,\mu,\mu-1,\dotsc,3,2,1,0,\dotsc,0)
\end{equation*}
where the $0$-entries occur at indexes $i \leq \dur_k$ and $i \geq \diw_k - \dur_k$. The middle $\mu$ occurs at index $i=\frac{1}{2}\diw_k$. The ghost series (for $\sigmabar$) is
\begin{equation*}
G(w,t) = \sum_{n\geq 0} g_{n}(w)t^n \quad\quad\quad g_{n}(w) = \prod_{k~\text{classical}} (w-w_k)^{m_n(k)}.
\end{equation*}

We refer to \cite{BergdallPollack-GhostPaperShort} for motivation and to \cite{BergdallPollack-GhostPaper-II,LTXZ-LocalGhost,LTXZ-GhostProof} for further discussion. The following is a pair of consequences of the breakthrough work of Liu, Truong, Xiao, and Zhao (\cite{LTXZ-GhostProof}). Given $f(t) \in \cO\llbracket t\rrbracket$ we write $\NP(f(t))$ for its Newton polygon. If $d \geq 0$, write $\NP(f(t))^{\leq d}$ for the restriction of the Newton polygon to indexes $i \leq d$.

\begin{thm}\label{thm:local_ghost}
Suppose $p > 7$ and $2 \leq n \leq p-5$ and $\Htilde$ is a primitive and arithmetic augmented projective $\OGZp$-module. Let $k$ be a classical weight.
\begin{enumerate}[label=(\roman*)]
\item \label{thm_part:local_ghost:slope}
We have $\NP(G(w_k,t))^{\leq \dur_{k}} = \NP(\det(1 - tT_p|S_{\Htilde,k}^{\ur}))$.
\item \label{thm_part:local_ghost:const}
If $Z \subseteq \Spec(R_{\rbar}^k)$ is an irreducible component, then $\fn \mapsto v_p(\eta_k(T_p)(\fn))$ is constant on $Z \cap \cX_{\rbar}^k$.
\end{enumerate}
\end{thm}

\begin{proof} Part \ref{thm_part:local_ghost:slope} follows from \cite[Theorem 8.7]{LTXZ-GhostProof}. Namely, {\em loc.\ cit.}\ proves {\em the} ghost conjecture:
\begin{equation}\label{eqn:true_ghost_equal}
\NP(G(w_k,t)) = \NP(\det(1 - tU_p|S_{\Htilde,k}^{\dagger})),
\end{equation}
where $S_{\Htilde,k}^{\dagger}$ is a certain space of $p$-adic automorphic forms of weight $k$ attached to $\Htilde$. This space is equipped with a $U_p$-action and there is a $U_p$-equivariant inclusion $S_{\Htilde,k}^{\Iw} \subseteq S_{\Htilde,k}^{\dagger}$. The classicality principle (\cite[Proposition 3.10]{LTXZ-LocalGhost}) implies that $\NP(\det(1-tU_p|S_{\Htilde,k}^{\Iw})) = \NP(\det(1 - tU_p|S_{\Htilde,k}^{\dagger}))^{\leq \diw_k}$, and hence from \eqref{eqn:true_ghost_equal} we deduce
\begin{equation}\label{eqn:iw_ghost_equal}
\NP(G(w_k,t))^{\leq \diw_k} = \NP(\det(1 - tU_p|S_{\Htilde,k}^{\Iw})).
\end{equation}
To finish, \cite[Proposition 4.18]{LTXZ-LocalGhost} implies the multiplicity of $\frac{k-2}{2}$ as a slope in \eqref{eqn:iw_ghost_equal} is at least $\diw_k - 2\dur_k$, while \cite[Proposition 4.28]{LTXZ-LocalGhost} implies the slopes on  $\NP(G(w_k,t))^{\leq \dur_k}$ are at most $\lfloor \frac{k-1}{p+1}\rfloor$. If $k \neq 2$, then $\lfloor \frac{k-1}{p+1}\rfloor < \frac{k-2}{2}$, and we find \eqref{eqn:iw_ghost_equal} induces the equality in \ref{thm_part:local_ghost:slope}, by the $p$-stabilization theory. And if $k = 2$, then $\dur_k = (\Sym^0(\Fp^2):\sigmabar) = 0$, since $n\neq 0$, and so \ref{thm_part:local_ghost:slope} is trivial.

For \ref{thm_part:local_ghost:const}, suppose first $Z$ contains $\fn \in \cX_{\rbar}^k$ such that $r_{\fn}$ is reducible. In this case, $Z$ is ordinary and $v_p(\eta_k(T_p)(\fn)) = 0$ for all $\fn \in Z \cap \cX_{\rbar}^k$. So we may suppose $r_{\fn}$ is irreducible for $\fn \in Z\cap \cX_{\rbar}^k$. In this case, it follows from \cite[Corollary 7.8(3), Corollary 7.10(1)]{LTXZ-GhostProof},\footnote{To reference \cite{LTXZ-GhostProof}, let $\underline k = (1-k,0)$ and let $\underline \psi : (\Zp^\times)^{\oplus 2} \rightarrow E^{\times}$ be the trivial character. Then the dual $r_{\fn}^\ast$ representation lies in what is called $\cX_{\rbar}^{\underline k, \underline \psi}$ in \cite[Section 7.7]{LTXZ-GhostProof}. Note that $D_{\crys}^{\ast}(r_\fn) \simeq D_{\crys}(r_\fn^\ast)$ as filtered $\varphi$-modules.} that $\fn \mapsto v_p(\eta_k(T_p)(\fn))$ takes values in $\frac{1}{2}\N$ and hence must be constant on $Z$, since the generic fiber of $Z$ is connected. (This observation goes back at least to \cite[Section 5]{BuzzardGee-Slopes}.)
\end{proof}

\subsection{Pa\v{s}k\={u}nas modules}\label{subsec:paskunas}
Let $\Mod^{\pro}_{\GQp}(\cO)$ be the category of profinite $\cO[\GQp]$-modules for which the $\GZp$-action extends to an $\cO\llbracket \GZp\rrbracket$-module structure. If $\Pi$ is in $\Mod^{\pro}_{\GQp}(\cO)$, its Pontryagin dual $\Pi^\vee = \Hom_{\cO}^{\cts}(\Pi,E/\cO)$ is a smooth and $\cO$-torsion representation of $\GQp$. We let $\fC \subseteq \Mod_{\GQp}^{\pro}(\cO)$ be the full subcategory of objects whose Pontryagin dual is locally admissible. (See \cite[Section 2]{Emerton-OrdinaryParts1} for unfamiliar terminology.)

Recall, the characters $\chi_i$ appear in \eqref{eqn:rbar_ext}. Following \cite[Section 8]{Paskunas-ANTpaper} or \cite[Section 3.3]{HuPaskunas-DeformationRings},\footnote{Note:\ there is a typo in \cite[Section 6.1]{Paskunas2015BMConjecture}, in which the $\chi_i$ are swapped.} we define $\pi_1 := \Ind_{B(\Qp)}^{\GQp}(\chi_2 \otimes \chi_1\omega^{-1})$. The representation $\pi_1$ is irreducible and smooth; it is the cosocle of the admissible smooth $\GQp$-representation $\pi(\rbar)$ attached to $\rbar$ via the mod-$p$ local Langlands correspondence (normalized as in \cite{Paskunas-IHESPaper}). We note that $\soc_{\GZp}(\pi_1) = \sigmabar$ (see \cite[Remark 6.2]{Paskunas2015BMConjecture}).

Let $\Ptilde \twoheadrightarrow \pi_1^{\vee}$ be the projective envelope in $\fC$. Then by \cite[Corollary 6.23]{SixAuthors-GL2Qp} there is a natural isomorphism $R_{\rbar}\simeq \End_{\fC}(\Ptilde)$. If $k$ is a classical weight, we define
\begin{equation*}
M_k = \Hom_{\cO}(\Hom_{\cO\llbracket \GZp\rrbracket}^{\cts}(\Ptilde,\Theta_k^d),\cO).
\end{equation*} 
This is a local analogue of the patched modules as in Section \ref{sec:count_modular}. The next two propositions largely assemble results from \cite{Paskunas2015BMConjecture, SixAuthors-GL2Qp,LTXZ-GhostProof}.

\begin{prop}\label{prop:local_patching}
Let $k$ be a classical weight. Then, $M_k$ is a finitely generated $R_{\rbar}$-module, and the action factors through a faithful action of $R_{\rbar}^k$ under which $M_k[1/\varpi]$ is locally free of rank one over $R_{\rbar}^k[1/\varpi]$. Moreover, the natural action of $\cH$ on $M_k[1/\varpi]$ is via the composition $\cH\xrightarrow{\eta_k} R_{\rbar}^k[1/\varpi]$.
\end{prop}
\begin{proof}
See \cite[Proposition 6.14, Theorem 6.18]{SixAuthors-GL2Qp}.
\end{proof}

Local analogues of patching variables are constructed as follows. Fix a continuous character $\psi: \Qp^\times \rightarrow \cO^\times$ such that $\psi \equiv \chi_1\chi_2\omega^{-1}\bmod \varpi$, i.e.\ $\psi$ lifts the central character of $\pi_1$. Let $R_{\rbar}\twoheadrightarrow R_{\rbar}^{\psi}$ be the quotient with fixed determinant $\psi\chi_{\cycl}$ (and similar for $R_{\rbar}^{k,\psi}$). Set $\Gamma = 1 + p\Zp$ and $\Lambda = \cO\llbracket \Zp\times \Gamma\rrbracket$. Then, we have the universal deformation $\mathbf 1^{\univ} : G_{\Qp} \rightarrow \Lambda^\times$ of the trivial character, and $\Lambda \simeq \cO\llbracket u \rrbracket\llbracket \Gamma \rrbracket$. The quotient $\Lambda\twoheadrightarrow \cO\llbracket u \rrbracket =: \Lambda^{\ur}$ realizes $\mathbf 1^{\univ} : G_{\Qp} \rightarrow (\Lambda^{\ur})^\times$ as the universal unramified deformation of the trivial character.  Since $p > 2$, we have an isomorphism $\iota_{\psi} : R_{\rbar} \xrightarrow{\simeq} R_{\rbar}^{\psi}\widehat{\otimes}_{\cO} \Lambda$. Choose $x_{\psi} \in R_{\rbar}^{\psi}$ as in \cite[Theorem 5.2]{Paskunas2015BMConjecture} (and \cite[Theorem 3.3]{HuPaskunas-DeformationRings}) and $u_{\psi} \in \Lambda^{\ur}$ a coordinate. We then define $x,u \in R_{\rbar}$ to be lifts of $x_{\psi}$ and $u_{\psi}$ along $\iota_{\psi}$. If $\psi'$ is any other choice of character, we let $x_{\psi'} \in R_{\rbar}^{\psi'}$ be its image and similarly for $u_{\psi'}$. Then, by \cite[(6.4), Lemma 6.7]{SixAuthors-GL2Qp} $x_{\psi'} \in R_{\rbar}^{\psi'}$ satisfies the outcome of \cite[Theorem 5.2]{Paskunas2015BMConjecture} (and hence any results derived from {\em loc.\ cit.}) while $u_{\psi'}$ is still a coordinate on $\Lambda^{\ur}$. 

Define $S = \cO\llbracket u,x\rrbracket \subseteq R_{\rbar}$. Thus $S$ acts on any $R_{\rbar}$-module. To simplify notation, we write $\fm_{\rbar}$ for the maximal ideal of $R_{\rbar}$ (and hence the maximal ideal of any one of its quotients).

\begin{prop}\label{prop:construct_ux}
Let $\Htilde = \Ptilde/(u,x)\Ptilde$.
\begin{enumerate}[label=(\roman*)]
\item \label{prop_part:construct_ux:envelope} $\Ptilde$ is a projective envelope of $\sigmabar^{\vee}$ as a left $S\llbracket \GZp \rrbracket$-module and $\Htilde$ is a primitive and arithmetic augmented projective module.
\end{enumerate}
Now let $k$ be a classical weight such that $R_{\rbar}^k$ is nontrivial.
\begin{enumerate}[label=(\roman*)]
\setcounter{enumi}{1}
\item \label{prop_part:construct_ux:regular} $\{u,x\}$ is a regular sequence in $R_{\rbar}^k$ and $S \subseteq R_{\rbar}^k$ is finite.
\item \label{prop_part:construct_ux:free} As $R_{\rbar}^k$-modules, we have $M_k/(u,x) M_k \simeq \Hom_{\cO}(S_{\Htilde,k}^{\ur},\cO)$, and $M_k$ is a free $S$-module that has rank $e_{\Rbar_{\rbar}^k}(\fm_{\rbar},\Rbar_{\rbar}^k)$.
\end{enumerate}
\end{prop}

\begin{proof} 
For \ref{prop_part:construct_ux:envelope}, $\Ptilde$ is a projective envelope of $\sigmabar^{\vee}$ as an $S\llbracket \GZp\rrbracket$-module by \cite[Theorem 7.15(3)]{LTXZ-GhostProof} (note Remark \ref{rmk:ghost_normalization}). Thus, $\Htilde$ is a projective envelope of $\sigmabar^{\vee}$ as an $\cO\llbracket \GZp\rrbracket$-module, establishing \ref{defn_part:aug_proj:prim} for $\Htilde$. We establish \ref{defn_part:aug_proj:arith} while proving the remaining parts.

Let $k$ be a classical weight. We may assume that $\psi|_{\Zp^\times} = \chi_{\cycl}^{k-2}$ and hence we have an induced isomorphism $\iota_{\psi}: R_{\rbar}^k \xrightarrow{\simeq} R_{\rbar}^{k,\psi}\widehat{\otimes}_{\cO} \Lambda^{\ur}$. Then $M_k^{\psi} := M_k\otimes_{R_\rbar^k} R_\rbar^{k,\psi} \simeq M_k/uM_k$ is $M(\Theta_k)$ from \cite[Section 3.1]{HuPaskunas-DeformationRings}, by \cite[Proposition 6.12]{SixAuthors-GL2Qp}. Thus, $R_{\rbar}^{k,\psi}$ acts faithfully on $M_k^{\psi}$ by \cite[Theorem 3.2]{HuPaskunas-DeformationRings} and $x$ is a regular element for $M_k^{\psi}$. It follows that $\{u,x\}$ generate a regular sequence in $R_{\rbar}^k$. This proves the first half of  \ref{prop_part:construct_ux:regular}. In addition, by dualizing the natural injection from \cite[Theorem 3.3(i)]{HuPaskunas-DeformationRings}, multiplication by $x$ in fact induces an exact sequence
\begin{equation*}
0 \rightarrow M_k^{\psi} \xrightarrow{x} M_k^{\psi} \rightarrow \Hom_{\cO}(S_{\Htilde,k}^{\ur},\cO)\rightarrow 0,
\end{equation*}
which gives the first half of \ref{prop_part:construct_ux:free}. For the second half, we have just shown $M_k/(u,x) M_k$ is finite free over $\cO$ of rank $\dur_k$. Since $M_k$ is already finite over $R_{\rbar}$, it is separated for the $\fm_{S}$-adic topology, and hence $M_k$ is finite over $S$ by \cite[Theorem 8.4]{Matsumura-CommutativeRingTheory}. It is then free since $\{u,x\}$ is a ($M_k$-)regular sequence (\cite[Tag 00NS]{stacksproject}). The rank of $M_k$ as an $S$-module is $\dur_k = (\Sym^{k-2}(\Fp^2):\sigmabar)$, which equals $e_{\Rbar_{\rbar}^k}(\fm_{\rbar},\Rbar_{\rbar}^k)$ by Theorem \ref{thm:geometric_BM} (Note the unique cycle $\cC_{m,n}$ in {\em loc.\ cit.}\ has Hilbert--Samuel multiplicity one by \cite[Proposition 1.1.3]{EmertonGee2014Geometric}.) This completes the proof of \ref{prop_part:construct_ux:free}, and \ref{defn_part:aug_proj:arith} now follows from Proposition \ref{prop:local_patching}. And finally, the injectivity and finiteness in \ref{prop_part:construct_ux:regular} now follow because $R_{\rbar}^k$ acts faithfully on the finite free $S$-module $M_k$.
\end{proof}

For a classical weight $k$ and  $\fP \in \Min(R_{\rbar}^k)$ we now define
\begin{equation*}
N_{\aut}(\fP) = \dim_E M_k/(u,x,\fP)M_k[1/\varpi].
\end{equation*}
In addition, when $p > 7$ and $2 \leq n \leq p-5$, we let $v(\fP)$ be the constant value of $\fn \mapsto v_p(\eta_k(T_p)(\fn))$ on $\Spec(R_{\rbar}^k/\fP R_{\rbar}^k) \cap \cX_{\rbar}^k$ provided by Theorem \ref{thm:local_ghost}\ref{thm_part:local_ghost:const}. Finally, for any rational number $v$, let $\Maut(k,v)$ be the multiplicity of $v$ appearing as a slope in $\NP(G(w_k,t))^{\leq \dur_k}$.

\begin{thm}\label{thm:mult_count}
Let $k$ be a classical weight such that $R_\rbar^k$ is nontrivial.
\begin{enumerate}[label=(\roman*)]
\item \label{thm_part:mult_count:equal}
For all $\fP \in \Min(R_{\rbar}^k)$, we have $N_{\aut}(\fP) = e_{\Rbar_{\rbar}^{k}}(\fm_{\rbar}, \Rbar_{\rbar}^{k}/\fP \Rbar_{\rbar}^{k})$.
\item \label{thm_part:mult_count:Maut}
If $p > 7$ and $2 \leq n \leq p-5$, then for all $v \in \Q$,
\begin{equation*}
\Maut(k,v) = \sum_{v(\fP) = v} N_{\aut}(\fP) = \sum_{v(\fP) = v} e_{\Rbar_{\rbar}^k}(\fm_{\rbar},\Rbar_{\rbar}^k/\fP\Rbar_{\rbar}^k).
\end{equation*}
\end{enumerate}
\end{thm}
\begin{proof}
Let $S$ be as above, $R = R_{\rbar}^k$, and $M = M_k$. 

From Section \ref{sec:def_rings} and Proposition \ref{prop:construct_ux}\ref{prop_part:construct_ux:regular}, both $S$ and $R$ are local Noetherian $\cO$-algebras that are reduced, equidimensional and $\cO$-flat, $S$ is regular, and $S \subseteq R$ is a finite ring extension. From Proposition \ref{prop:local_patching} and Proposition \ref{prop:construct_ux}\ref{prop_part:construct_ux:free}, $M$ is finite over $R$, finite free over $S$ of rank $e_{\Rbar}(\fm_{\Rbar},\Rbar)$, and $M[1/\varpi]$ is locally free of rank one over $R[1/\varpi]$. In particular, $M$ has generic rank one over $R$. Moreover, $R[1/\varpi]$ is regular (by the recollection after Definition \ref{defn:def_rings}) and so certainly every prime of $R$ lying over $\fp=(u,x)S$ belongs to a unique irreducible component of $\Spec(R)$.

 Therefore, by Theorem \ref{thm:main_comm_alg}, we have for any $\fP \in \Min(R)$ that $N_{\aut}(\fP) = e_{\Sbar}(\fm_{\Sbar},\Rbar/\fP\Rbar)$. Of course, then we also have
\begin{equation*}
N_{\aut}(\fP) = e_{\Rbar}(\fm_{\Sbar}\Rbar,\Rbar/\fP\Rbar) \geq e_{\Rbar}(\fm_{\Rbar},\Rbar/\fP\Rbar).
\end{equation*}
We want the inequality to be an equality. It suffices to add up over all $\fP$. To that end, by \cite[Lemme 5.1.6]{BreuilMezard-Multiplicities}, since $M_k$ is free of rank $e_{\Rbar}(\fm_{\Rbar},\Rbar)$ over $S$, and since $R[1/\varpi]$ is regular, we have
\begin{equation*}
\sum_{\fP} e_{\Rbar}(\fm_{\rbar},\Rbar/\fP\Rbar) = e_{\Rbar}(\fm_{\rbar},\Rbar) = \dim_E M/(u,x)M[1/\varpi] = \sum_{\fP} N_{\aut}(\fP).
\end{equation*}

For \ref{thm_part:mult_count:Maut}, since $R[1/\varpi]$ is regular, we have from Proposition \ref{prop:construct_ux}\ref{prop_part:construct_ux:free} a Hecke-equivariant decomposition
\begin{equation*}
\Hom_E(S_{\Htilde,k}^{\ur}[1/\varpi],E) \simeq \bigoplus_{\fP \in \Min(R)} M/(x,u,\fP)M[1/\varpi].
\end{equation*}
We deduce from Theorem \ref{thm:local_ghost} that the eigenvalues of $T_p$ on each $\fP$-summand have constant $p$-adic valuation $v(\fP)$, and $M_{\aut}(k,v) = \sum_{v(\fP) = v} N_{\aut}(\fP)$ for any rational number $v$. This proves the first equality, and the second follows from \ref{thm_part:mult_count:equal}.
\end{proof}

\begin{cor}\label{cor:mult_one}
Assume $p > 7$ and $2 \leq n \leq p-5$. Let $k$ be a classical weight such that $R_{\rbar}^k$ is nontrivial, and let $v$ be a rational number. The following are equivalent.
\begin{enumerate}[label=(\alph*)]
\item $\Maut(k,v) = 1$.
\item There exists a unique $\fP \in \Min(R_{\rbar}^k)$ such that $v(\fP) = v$, and, for this $\fP$, the $\cO$-algebra $R_{\rbar}^k/\fP R_{\rbar}^k$ is formally smooth.
\end{enumerate}
\end{cor}
\begin{proof}
From Theorem \ref{thm:mult_count}\ref{thm_part:mult_count:Maut}, we have $\Maut(k,v) = 1$ if and only if there is a unique $\fP$ such that $v(\fP) = v$ and $e_{\Rbar_{\rbar}^k}(\fm_{\rbar},\Rbar_{\rbar}^k/\fP \Rbar_{\rbar}^k) = 1$. Hence it suffices to show that if $e_{\Rbar_{\rbar}^k}(\fm_{\rbar},\Rbar_{\rbar}^k/\fP \Rbar_{\rbar}^k) = 1$, then $R_{\rbar}^k/\fP R_{\rbar}^k$ is formally smooth over $\cO$. This follows from \cite[Lemma A.3]{An_crystabelline} (generalizing \cite[Lemme 5.1.8]{BreuilMezard-Multiplicities}).
\end{proof}

\subsection{Proof of Theorem \ref{thm:intro_count_comps}}\label{subsec:ghost_proof}

Corollary \ref{cor:mult_one} reduces Theorem \ref{thm:intro_count_comps} to showing that for a classical weight $k$, there are many $v$ for which $M_{\aut}(k,v) = 1$. Our approach is based on the ``near Steinberg theory'' of \cite{LTXZ-LocalGhost,LTXZ-GhostProof}. Namely, Proposition \ref{prop:near_steinberg_union} provides an estimate of the number of multiplicity one slopes in terms of the lengths of certain intervals, and we then explicitly analyze those lengths using the ghost series.

Write the ghost series as $G(w,t) = 1 + \sum g_n(w)t^n$. Given a classical weight $k$, let
\begin{equation*}
g_{n,\widehat k}(w) = (w-w_k)^{-m_n(k)}g_{n}(w) = \prod_{k'\neq k} (w-w_{k'})^{m_n(k')}.
\end{equation*}
Let $\dnew_k = \diw_k - 2\dur_k$. Following \cite[Section 5]{LTXZ-LocalGhost}, for $-\frac{1}{2}\dnew_k \leq \ell \leq \frac{1}{2}\dnew_k$, we define
\begin{equation*}
\Delta_{k,\ell}' = v_p(g_{\frac{1}{2}\diw_k+\ell,\widehat k}(w_k)) - \frac{\ell(k-2)}{2} \in \Q.
\end{equation*}
We then set $\underline \Delta_k = \NP\left(\{(\ell, \Delta_{k,\ell}') \mid -\tfrac{1}{2}\dnew_k \leq \ell \leq \tfrac{1}{2}\dnew_k\}\right)$. This is called the $k$-derivative Newton polygon (following \cite{An-LinvsDistribution}). It is a bounded convex polygon centered at $\ell = 0$. We refer to \cite[Section 5]{BergdallPollack-Snake} and \cite[Section 3]{An-LinvsDistribution} for motivation, including connections with $p$-adic $\cL$-invariants. For us, it is only vital to understand the next definition and proposition. Let $(\ell,\Delta_{k,\ell})$ be the point over index $\ell$ on $\underline \Delta_k$. For $1 \leq \ell \leq \frac{1}{2}\dnew_k$, we define the $\ell$-th slope of $\underline \Delta_k$ to be $\delta_{k,\ell} = \Delta_{k,\ell} - \Delta_{k,\ell-1}$. The following is a special case of \cite[Definition 5.11]{LTXZ-LocalGhost}.

\begin{defn}\label{defn:nSt}
Suppose $k$ and $k'$ are classical weights.
\begin{enumerate}[label=(\alph*)]
\item We say $k$ is near $k'$-Steinberg if $v_p(w_k-w_{k'}) \geq \delta_{k',1}$.
\item \label{defn_part:nSt:threshold} If $k$ is near $k'$-Steinberg, let $L_{k,k'}$ be the largest $1 \leq \ell \leq \frac{1}{2}\dnew_{k'}$ such that 
\begin{equation*}
v_p(w_k-w_{k'}) \geq \delta_{k',\ell}.
\end{equation*}
The near Steinberg range is the open interval $\nSt_{k,k'} = (\tfrac{1}{2}\diw_{k'} - L_{k,k'},\tfrac{1}{2}\diw_{k'} + L_{k,k'})$.
\item If $k$ is not near $k'$-Steinberg, we set $L_{k,k'} = 0$ and $\nSt_{k,k'} = \emptyset$.
\end{enumerate}
\end{defn} 

From now on, we {\em fix} a classical weight $k$. Given $v \in \Q$, we write $\supp(v)$ for the open support of $v$ on $\NP(G(w_k,t))^{\leq \dur_k}$, i.e.\ the unique open interval in $(0,\dur_k)$ such that the slope of $\NP(G(w_k,t))^{\leq \dur_k}$ over $\supp(v)$ is equal to $v$. This is an open interval, with integer endpoints, of length equal to $M_{\aut}(k,v)$. Given an open interval $I$, we let $\len(I)$ be its length. The following is a consequence of main theorem on near Steinberg ranges from \cite{LTXZ-LocalGhost}. 

\begin{prop}\label{prop:near_steinberg_union}
Let $k$ be a classical weight. Then,
\begin{equation*}
\bigcup_{\nSt_{k,k'} \subseteq (0,\dur_k)} \nSt_{k,k'} = \bigcup_{M_{\aut}(k,v) > 1} \supp(v),
\end{equation*}
and if $\nSt_{k,k'} \subseteq (0,\dur_k)$, then $k' < k$. In particular,
\begin{equation*}
\#\{v \in \Q \mid M_{\aut}(k,v) = 1\} \geq \dur_k - \sum_{\nSt_{k,k'} \subseteq (0,\dur_k)} \len(\nSt_{k,k'}).
\end{equation*}
\end{prop}
\begin{proof}
This follows from \cite[Theorem 5.19(2)]{LTXZ-LocalGhost}. More specifically, by \cite[Proposition 5.3]{BergdallPollack-Snake} (or Theorem \ref{thm:local_ghost} under those given assumptions) the index $\dur_k$ is always a vertex index on $\NP(G(w_k,t))$. Thus the first equality indeed follows from \cite[Theorem 5.19(2)]{LTXZ-LocalGhost}. One further has to check that if $\nSt_{k,k'}$ is non-empty, then $\nSt_{k,k'} \subseteq (0,\dur_k)$ implies $k' < k$. To see this, if $\nSt_{k,k'} \subseteq (0,\dur_k)$ then $\diw_{k'} < \diw_{k}$ and hence $k'\leq k$ by \eqref{eqn:d_formulas}, and obviously $k \neq k'$ because $\nSt_{k,k} = (\dur_k, \diw_k-\dur_k)$.
\end{proof}

We now proceed, in three lemmas, to estimate the sum of lengths that showed up in Proposition \ref{prop:near_steinberg_union}. First, recall, $\sigmabar = \Sym^n(\Fp^2)\otimes{\det}^m$ is fixed.

\begin{lemma}\label{lemma:delta_estimate}
Assume $p \geq 7$. Then, for each $1 \leq \ell \leq \frac{1}{2}\dnew_k$, we have 
\begin{equation*}
\delta_{k,\ell} \geq \frac{\min(n+2,p-1-n)}{2} + \frac{p-3}{2}(\ell-1).
\end{equation*}
\end{lemma}
\begin{proof}
Let $\delta_{k,\ell}' = \Delta_{k,\ell}' - \Delta_{k,\ell-1}'$, and let $\gamma_n = \frac{\min(n+2,p-1-n)}{2}$. By \cite[Lemma 5.2]{LTXZ-LocalGhost} we have $\delta_{k,\ell}' \geq \gamma_n + \frac{p-1}{2}(\ell-1)$. If $\ell < p$ then $\delta_{k,\ell} = \delta_{k,\ell}'$ by \cite[Lemma 5.8]{LTXZ-LocalGhost}. Otherwise, {\em loc.\ cit.}\ implies (here $p \geq 7$) that
\begin{equation*}
\Delta_{k,\ell}' - \Delta_{k,\ell} \leq 3\log_p(\ell)^2.
\end{equation*}
Thus for $\ell \geq p$ we have
\begin{align*}
\delta_{k,\ell} &= \delta_{k,\ell}' + (\Delta_{k,\ell}-\Delta_{k,\ell}') - (\Delta_{k,\ell-1}-\Delta_{k,\ell-1}')\\
&\geq \gamma_n + \frac{p-1}{2}(\ell-1) - 3\log_p(\ell)^2\\
&\geq  \gamma_n + \frac{p-3}{2}(\ell-1).\qedhere
\end{align*}
\end{proof}

From now on, let $c_n = \lceil \frac{\min(n+2,p-1-n)}{2}\rceil$. For $\ell \geq 1$ we denote by $k_\ell'$ the smallest classical weight such that
\begin{equation*}
k \equiv k_\ell' \bmod p^{c_n-1 + \frac{p-3}{2}(\ell-1)}(p-1).
\end{equation*}

\begin{lemma}\label{lem:val_est}
Assume $p \geq 7$. Suppose $k$ is near $k'$-Steinberg and $\ell = L_{k,k'}$. Then,
\begin{equation*}
k' \in k_\ell' + p^{c_n-1+\frac{p-3}{2}(\ell-1)}(p-1) \cdot \Z_{\geq 0}.
\end{equation*}
\end{lemma}
\begin{proof}
We may assume that $k\neq k'$, since the assertion is immediate otherwise. By definition of $k$ being near $k'$-Steinberg, we have
\begin{equation*}
v_p(k-k') = v_p(w_{k}-w_{k'}) - 1 \geq \delta_{k',\ell} - 1.
\end{equation*}
Since $v_p(k-k')$ is an integer, it follows that $v_p(k-k') \geq c_n - 1 + \frac{p-3}{2}(\ell-1)$ by Lemma  \ref{lemma:delta_estimate}. The lemma now follows from the minimal choice of $k_\ell'$.
\end{proof}

Given $\ell \geq 1$ and $t \geq 0$ we now set
\begin{equation*}
k_{\ell,t}' = k_\ell' + tp^{c_n-1+\frac{p-3}{2}(\ell-1)}(p-1).
\end{equation*}
Thus $\{k_{\ell,t}'\}_t$ are the valid classical weights coming out of Lemma \ref{lem:val_est}. We define
\begin{equation*}
C_\ell = \#\left\{0 \leq t \mid \frac{1}{2}\diw_{k_{\ell,t}'} + \ell \leq \dur_k\right\}.
\end{equation*}

\begin{lemma}\label{lem:witness_count}
Assume $p\geq 7$. For each $\ell \geq 1$,
\begin{equation*}
C_\ell \leq 1 + \frac{\dur_k}{p^{c_n-1 + \frac{p-3}{2}(\ell-1)}}.
\end{equation*}
Moreover, if $\frac{2}{p-3}\cdot \log_p\left(\frac{k}{p^{c_n-1}(p-1)}\right) + 1 \leq \ell$, then $C_\ell = 0$.
\end{lemma}
\begin{proof}
Note that for any classical weight $k'$ we have $\frac{1}{2}\diw_{k'} + 1 \geq \frac{k'-1}{p-1}$ by \eqref{eqn:d_formulas}. Thus, for $\ell \geq 1$,
\begin{align*}
C_\ell \leq \#\{0 \leq t \mid \frac{1}{2}\diw_{k_{\ell,t}'} + 1 \leq \dur_k\}
&\leq \#\left\{0 \leq t \mid \frac{k_{\ell,t}'-1}{p-1} \leq \dur_k\right\}\\
&\leq \#\left\{0 \leq t \mid tp^{c_n-1 + \frac{p-3}{2}(\ell-1)} \leq \dur_k\right\}.
\end{align*}
For the second point, if $C_\ell \neq 0$ then $\frac{1}{2}\diw_{k_{\ell}'} < \dur_k \leq \frac{1}{2}\diw_k$ and so $k_{\ell}' < k$. Thus if $C_\ell \neq 0$ then $k > p^{c_n-1 + \frac{p-3}{2}(\ell-1)}(p-1)$.
\end{proof}
Now let
\begin{equation}\label{eqn:R_k}
D = \bigg\lfloor\frac{2}{p-3}\cdot \log_p\left(\frac{k}{p^{c_n-1}(p-1)}\right) + 1\bigg\rfloor
\end{equation}
\begin{prop}\label{prop:main_nSt_estimate}
Assume $p \geq 7$. Then, 
\begin{equation*}
\sum_{\nSt_{k,k'} \subseteq (0,\dur_k)} \len(\nSt_{k,k'}) \leq \sum_{\ell=1}^{D} 2\ell \cdot \left(1 + \frac{\dur_k}{p^{c_n-1 + \frac{p-3}{2}(\ell-1)}}\right).
\end{equation*}
In particular,
\begin{equation*}
\sum_{\nSt_{k,k'} \subseteq (0,\dur_k)} \len(\nSt_{k,k'}) \leq \frac{2\dur_k}{p^{c_n-1}} \cdot \frac{1}{(1-p^{-(\frac{p-3}{2})})^2} + D^2 + D.
\end{equation*}
\end{prop}
\begin{proof}
Suppose $\nSt_{k,k'} \subseteq (0,\dur_k)$ is non-empty. Then, for $\ell = L_{k,k'}$ we have $k' = k_{\ell,t}'$ for some $t \geq 0$ by Lemma \ref{lem:val_est}, and $t$ contributes to the count $C_\ell$ because $\nSt_{k,k'}=(\frac{1}{2}\diw_{k'_{\ell,t}}-\ell,\frac{1}{2}\diw_{k'_{\ell,t}}+\ell) \subseteq (0,\dur_k)$. Thus,
\begin{equation*}
\sum_{\nSt_{k,k'} \subseteq (0,\dur_k)} \len(\nSt_{k,k'}) \le \sum_{\ell=1}^D 2\ell \cdot C_\ell.
\end{equation*}
The first estimate now follows from
Lemma~\ref{lem:witness_count}. The second estimate follows from the elementary formulas
\begin{equation*}
\sum_{\ell=1}^D \ell  = {D(D+1) \over 2}; \;\;\;\;\; \sum_{\ell=1}^{\infty} \ell r^{\ell-1} = \frac{1}{(1-r)^2} \;\;\; \text{(on $|r|<1$)}.\qedhere
\end{equation*}
\end{proof}

Our main result, which is a more precise version of Theorem \ref{thm:intro_count_comps}, now follows. For a fixed $k$, we assume $\cO$ is large enough such that every component of $\Spec(R_{\rbar}^k)$ is geometrically integral. We then define $c^{\sm}_{\rbar}(k)$ to be the number of formally smooth components on $\Spec(R_{\rbar}^k)$. 

\begin{thm}\label{thm:count_body}
Assume $p > 7$ and $2 \leq n \leq p-5$. Let $k$ be a classical weight. Then,
\begin{equation*}
c_{\rbar}^{\sm}(k) \geq \dur_k - \frac{2\dur_k}{p^{c_n-1}} \cdot \frac{1}{(1-p^{-(\frac{p-3}{2})})^2} - D^2 - D.
\end{equation*}
In particular,
\begin{align*}
\frac{c_{\rbar}^{\sm}(k)}{\dur_k} \geq 1 - \frac{2}{p^{c_n-1}}\frac{1}{(1-p^{-(\frac{p-3}{2})})^2} + \epsilon(k)
\end{align*}
where $\epsilon(k) = O(\frac{\log(k)^2}{k})$ as $k\rightarrow \infty$.
\end{thm}
\begin{proof}
Let $\mu(k)$ be the number of multiplicity one slopes on $\NP(G(w_k,t))^{\leq \dur_k}$. Thus by Corollary \ref{cor:mult_one} we have $c^{\sm}_{\rbar}(k) \geq \mu(k)$ and so the theorem is immediate from Proposition \ref{prop:near_steinberg_union} and the second estimate in Proposition \ref{prop:main_nSt_estimate}. The final assertion follows from the obvious fact that $D/\log(k)$ and $\dur_k/k$ are bounded as $k\rightarrow \infty$.
\end{proof}

\begin{rmk}
If $\lambda = (a,a+b+1)$ is a regular $p$-adic Hodge type, then $R_{\rbar,\crys}(\lambda) \simeq R_{\rbar'}^{b+2}$ where $\rbar' = \rbar\otimes \omega^{-a}$, and $\rbar'$ satisfies all the assumptions of Theorem \ref{thm:count_body}. Thus the estimate above also estimates the number of formally smooth components on $R_{\rbar,\crys}(\lambda)$.
\end{rmk}

\begin{rmk}\label{rmk:an_compare}
In \cite[Theorem~4.2]{An_crystabelline}, An proves that, for $\rbar$ as in Theorem~\ref{thm:count_body}, every irreducible component of a crystabelline deformation space for $\rbar$ of inertial type $\tau=\theta_1\oplus\theta_2$ is formally smooth whenever $\theta_1\theta_2^{-1}$ is wildly ramified.
These deformation spaces are related to $p$-adic modular forms with weight $\kappa$ such that $v_p(w_\kappa) < 1$ and such $\kappa$ are never near $k$-Steinberg for any classical weight $k$. By the analogue of Proposition \ref{prop:near_steinberg_union}, it follows that the slopes arising in the ghost series at weight $\kappa$ are {\em all} multiplicity one. So, the above arguments imply each component is formally smooth, recovering An's result. However, while An uses the multiplicity one observation, he avoids the analysis of Pa\v{s}k\={u}nas modules and Theorem \ref{thm:main_comm_alg}. Instead, he notes the total number of slopes is the total Hilbert--Samuel multiplicity of the deformation space, and hence by the pigeonhole principle each component has Hilbert--Samuel multiplicity one and must be formally smooth.

We {\em do} expect there exist examples of non-formally smooth components on crystalline deformation spaces, even when $\rbar$ is as in Theorem \ref{thm:count_body}. Examples with $\rbar$ reducible but having non-generic Serre weights can be found using explicit calculations in \cite{BhattacharyaGhateRozensztajn-Slope1}. Examples with generic weights would follow from an effective version of \cite{Ghate-ZigZag}, or they could be justified computationally using methods in \cite{Rozensztajn-2dlocus}.
\end{rmk}

\begin{rmk}\label{rmk:semistable}
Beyond Theorem~\ref{thm:count_body} and An's result discussed in Remark~\ref{rmk:an_compare},
the ghost-theoretic approach may be useful for understanding components in the non-crystalline locus of semistable deformation spaces. These loci are parametrized by $\cL$-invariants (rather than $a_p$) and An (\cite{An-LinvsDistribution}) showed how to extract those $\cL$-invariants from the ghost series. (In fact, the $\cL$-invariants in weight $k$ are essentially the $\delta_{k,\ell}$'s.) However, the strategy above cannot na\"ively be carried out.  The issue is that a semistable and non-crystalline lift of a fixed mod-$p$ representation has a discrete sign coming from the crystalline eigenvalue $\pm p^{\frac{k-2}{2}}$, and, in practice each sign is evenly represented in the $\cL$-invariant slope data. Since the ghost series approach relies on multiplicity one slopes, a new idea is needed to separate out the $\pm$-components.
\end{rmk}

\subsection{Complements on the split case}\label{subsec:split_case}
In this section, we state an analogue of Theorem \ref{thm:count_body} that concerns $\rbarss = \chi_1 \oplus \chi_2$. For a classical weight $k$, let $R_{\rbarss}^{\Box,k}
=
R_{\rbarss,\crys}^{\Box}(\lambda_k)$. Let $\rbar'$ be the unique non-split extension
\begin{equation*}
0 \rightarrow \chi_2 \rightarrow \rbar' \rightarrow \chi_1 \rightarrow 0,
\end{equation*}
with the order of characters reversed when compared with $\rbar$. We let $\dur_k(\rbar)=\dur_k$ as above, and also $\dur_k(\rbar') = (\Sym^{k-2}(\F^2) : \sigmabar_{m',n'})$ where $\sigmabar_{m',n'}$ is the (unique) Serre weight for $\rbar'$. Note that $(m',n') = (m + n + 1, p-3 - n)$, and because $1 \leq n \leq p-4$, it is well-known that $|\dur_k(\rbar) - \dur_k(\rbar')|\leq 1$, independent of $k$. The Breuil--M\'ezard cycle in Theorem \ref{thm:geometric_BM} is
\begin{equation*}
Z(\Rbar_{\rbarss}^{\Box,k}) = \dur_k(\rbar)\cC_{m,n} + \dur_k(\rbar')\cC_{m',n'},
\end{equation*}
and hence
\begin{equation*}
\dur_{k}(\rbarss) := \dur_k(\rbar) + \dur_k(\rbar') = e_{\Rbar_{\rbarss}^{\Box,k}}(\fm_{\rbarss},\Rbar_{\rbarss}^{\Box,k}).
\end{equation*}
In particular $\dur_{k}(\rbarss) = 2\dur_{k}(\rbar) + C$ where $C$ is bounded independent of $k$.

As above, for fixed $k$ we assume $\cO$ is large enough such that each component of $\Spec(R_{\rbarss}^{\Box,k})$ is geometrically integral. We call a component a formal annulus if its coordinate ring is isomorphic to a formal power series ring over $\Oh\llbracket x,y\rrbracket/(xy-\varpi^\nu)$ for some integer $\nu\ge 1$. We then define $c_{\rbarss}^{\mathrm{ann}}(k)$ to be the number of irreducible components of $\Spec(R_{\rbarss}^{\Box,k})$ that are formal annuli. Note that if $\Spec(A) \hookrightarrow \Spec(R_{\rbar}^k)$ is a formally smooth component away from the ordinary locus, then under Proposition \ref{prop:bijective_correspondence_irred_components} and Remark \ref{rmk:formal_annulus} it generates a component of $\Spec(R_{\rbarss}^{\Box,k})$ that is a formal annulus. (Strictly speaking, one has to technically fix determinants to fit into the context of Remark \ref{rmk:formal_annulus}, but unfixing determinants is a formally smooth operation and we omit any further discussion.)

\begin{thm}\label{thm:split_rbar}
Assume $p > 7$ and $2 \leq n \leq p-5$. Let $k$ be a classical weight. Then
\begin{equation*}
\frac{c^{\mathrm{ann}}_{\rbarss}(k)}{\dur_k(\rbarss)} \geq \frac{1}{2}\left(1 - \frac{2}{p^{c_n-1}}\frac{1}{(1-p^{-(\frac{p-3}{2})})^2}\right) + \epsilon(k)
\end{equation*}
where $\epsilon(k) = O(\frac{\log(k)^2}{k})$ as $k\rightarrow \infty$.
\end{thm}

\begin{proof}
The number of ordinary components on $\Spec(R_{\rbar}^k)$ or $\Spec(R_{\rbarss}^{\Box,k})$ is bounded independent of $k$. Hence, as above, it follows from Proposition \ref{prop:bijective_correspondence_irred_components} and Remark \ref{rmk:formal_annulus} that $c^{\mathrm{ann}}_{\rbar^{\rm ss}}(k) \ge c_{\rbar}^{\rm sm}(k)$ up to a bounded constant. So, this theorem's estimate follows directly from the one in Theorem \ref{thm:count_body}, using that $|\dur_k(\rbarss) - 2\dur_k(\rbar)|$ is bounded independent of $k$.
\end{proof}

\begin{rmk} 
Since $\dur_k(\rbarss) = e_{\Rbar_{\rbarss}^{\Box,k}}(\fm_{\rbarss},\Rbar_{\rbarss}^{\Box,k})$ and the special fibers of formal annuli have Hilbert--Samuel multiplicity two, it follows from Theorem \ref{thm:split_rbar} that the majority of the multiplicity on $Z(\Rbar_{\rbarss}^{\Box,k})$ is explained by special fibers of formal annuli. Moreover, since the total numbers of irreducible components on $\Spec(R_{\rbar}^k)$ and $\Spec(R_{\rbarss}^{\Box,k})$ differ by a bounded constant independent of $k$, it follows from the same argument that most irreducible components of the latter are formal annuli.
\end{rmk}

\section{Patching functors}\label{sec:GLn}

Here we discuss to what extent our results apply in more general settings. Rather than addressing the plethora of modularity frameworks, we use the abstract setup of a patching functor. For simplicity, we also focus on the crystalline case, for which the literature on patching functors is more extensive. Throughout this section, we assume that {\em all} $p$-adic Hodge types are regular.

\subsection{Weak patching functors} 

Let $F$ be a number field and $S_p$ be the set of places $v$ of $F$ that divide $p$. For each $v \in S_p$ we write $F_v$ for the completion with respect to $v$ and $\cO_v$ for its ring of integers.  Define $\cO_{F, p} := \cO_{F}\otimes_{\Z} \Z_p \simeq \prod_{v \in S_p} \cO_v$.

Let $\rbar := (\rbar_v)_{v \in S_p}$ be a collection of representations  $\rbar_v:G_{F_v} \rightarrow \GL_n(\F)$, and define
\begin{equation*}
R^{\Box}_{\rbar} := \widehat{\bigotimes_{v \in S_p}} R_{\rbar_v}^\square.
\end{equation*}
We also fix a (nonzero) complete local Noetherian $\cO$-algebra $R^p$ with residue field $\F$ that is reduced, $\cO$-flat, and equidimensional. (In practice, $R^p$ may be a power series ring over $\cO$ that accounts for patching variables.) Assume $E = \cO[1/p]$ is large enough to contain embeddings of $F_v$ for all $v \in S_p$.

 Define
\begin{equation*}
R_\infty = R^{\Box}_{\rbar} \mathbin{\widehat{\otimes}_{\cO}} R^p.
\end{equation*}
 Let $\lambda = (\lambda_v)_{v \in S_p}$ and $\tau = (\tau_v)_{v \in S_p}$ where $\lambda_v$ is a $p$-adic Hodge type for $F_v$ and $\tau_v$ is an inertial type for $F_v$ defined over $E$. Define
 \begin{equation*}
R^{\square}_{\rbar,\crys}(\lambda, \tau) := \widehat{\bigotimes_{v \in S_p}} R_{\rbar_v,\crys}^{\square}(\lambda_v,\tau_v), \quad R_\infty(\lambda, \tau) : = R^{\square}_{\rbar,\crys}(\lambda, \tau) \mathbin{\widehat{\otimes}_{\cO}} R^p.
\end{equation*}
Thus $R_\infty(\lambda,\tau)$ is a quotient of $R_{\infty}$ that is reduced, $\cO$-flat and equidimensional (by Section \ref{subsec:deformation_rings} and Lemma \ref{lemma:completed_tensor_product}). 

Let $\eta=(0,1,\ldots,n-1)$.  For $v \in S_p$ and a $p$-adic Hodge type
$\lambda_v=(\lambda_{v,\kappa})_{\kappa:F_v\hookrightarrow E}$, let
$W(\lambda_v)$ denote the restriction to $\GL_n(\cO_v)$ of the
algebraic representation of $\Res_{F_v/\Q_p}\GL_n$ of highest weight
$(\lambda_{v,\kappa}-\eta)_\kappa$. Given also an inertial type $\tau_v$ for $F_v$, we set $\sigma(\lambda_v, \tau_v) := W(\lambda_v) \otimes \sigma_{\crys}(\tau_v)$ of $\GL_n(\cO_{v})$ where $\sigma_{\crys}(\tau_v)$ is given by inertial local Langlands (see \cite[Theorem 2.5.4]{LLLM-Models} for instance). For $\tau = (\tau_v)_{v \in S_p}$ and $\lambda = (\lambda_v)_{v \in S_p}$ we define $\sigma(\lambda, \tau) := \otimes_{v \in S_p} \sigma(\lambda_v, \tau_v)$, a representation of $\GL_n(\cO_{F, p})$.

We now define weak patching functors. If $\sigma$ is an $E$-linear representation of $\GL_n(\cO_{F,p})$ then we call $\latt \subseteq \sigma$ an $\cO$-lattice if it is an $\cO$-linear lattice in the usual sense and $\GL_n(\cO_{F,p})$-stable. Given such a $\latt$, let $\lattbar=\latt/\varpi\latt$, which is now an $\F$-linear $\GL_n(\cO_{F,p})$-representation. We  define $\JH(\lattbar)$ as the set of Jordan--H\"older factors of $\lattbar$ as an $\F$-linear $\GL_n(\cO_{F,p})$-representation. Let $\Rep_{\cO}(\GL_n(\cO_{F, p}))$ be the category of finite $\cO$-modules equipped with a continuous $\cO$-linear representation of $\GL_n(\cO_{F, p})$, and let $\Mod_{R_\infty}$ be the category of (left) $R_\infty$-modules.

\begin{defn}\label{defn:weak_patch}
A \emph{weak patching functor} for $\rbar$ is a nonzero and exact covariant functor 
\begin{equation*}
M_\infty:\Rep_{\cO}(\GL_n(\cO_{F, p}))\ra \mathrm{Mod}_{R_{\infty}}
\end{equation*}
such that for all  $\lambda=(\lambda_v)_{v\in S_p}$ and $\tau=(\tau_v)_{v \in S_p}$, and all $\cO$-lattices $\latt \subseteq \sigma(\lambda, \tau)$, we have:
\begin{enumerate}[label=(\alph*)]
\item \label{defn_part:weak_patch:factor}
The $R_\infty$-module action on $M_\infty(\latt)$ factors through $R_\infty(\lambda, \tau)$ and $M_\infty(\latt)$ is a maximal Cohen--Macaulay module over  $R_\infty(\lambda, \tau)$.
\item \label{defn_part:weak_patch:CM_mod}
For all $V \in \JH(\lattbar)$, either $M_\infty(V) = (0)$ or $M_\infty(V)$ is a maximal Cohen--Macaulay module over $\Rbar_{\infty}(\lambda, \tau)$.
\end{enumerate}
A weak patching functor $M_\infty$ is called {\em minimal} if for all $\fP \in \Min(R_\infty(\lambda, \tau))$ we furthermore have $\rank_{R_\infty(\lambda, \tau),\fP}(M_\infty(\latt)) \leq 1$. 
\end{defn}

\begin{rmk}
In what follows, we only use part \ref{defn_part:weak_patch:factor} of Definition \ref{defn:weak_patch}. The second part was included to align with the literature.
\end{rmk}

Let $M_\infty$ be a weak patching functor and fix $\lambda$ and $\tau$ for a moment. Since $M_\infty$ is exact and any two $\cO$-lattices  in $\sigma(\lambda,\tau)$ can be arranged to contain each other up to powers of $\varpi$, we see $M_\infty(\lambda,\tau) = M_\infty(\Theta)[1/\varpi]$ is independent of $\Theta$. In addition, the Cohen--Macaulay property in Definition \ref{defn:weak_patch}\ref{defn_part:weak_patch:factor} implies the support of any $M_\infty(\Theta)$ is a union of components in $R_\infty(\lambda,\tau)$, and the support's generic fiber is independent of $\Theta$ by the previous observation. Since $R_\infty(\lambda,\tau)$ is $\cO$-flat we have
\begin{equation*}
R_\infty'(\lambda,\tau) = R_\infty(\lambda,\tau)/\Ann(M_\infty(\Theta))
\end{equation*}
is independent of $\Theta$. Note that $R_\infty'(\lambda,\tau)$ is reduced, $\cO$-flat, and equidimensional.

Weak patching functors arise from global automorphic setups, under certain technical hypotheses. The $\GL_2$-notion was formally introduced in \cite[Section 6]{EGS-Lattices} in the context of Shimura curves and definite unitary groups, though the idea originates in \cite{GeeKisin-PotBarsottiTate}. A $\GL_n$-example, also based on unitary groups, is constructed in \cite[Section 2]{six_author_patch_p_adic_llc}. The general principle and variants appear in \cite[Section 4]{GHS2018} and in \cite[Section 6.2]{LLLM-Models}. We do note:\ ``minimal'' in {\em loc.\ cit.}\ includes an auxiliary formally smooth constraint on $R^p$.

In such a global context, we conjecturally expect $R'_\infty(\lambda,\tau) = R_{\infty}(\lambda, \tau)$ for all $\lambda$ and $\tau$. The equality amounts to asserting automorphy of every irreducible component of the relevant local deformation rings and is not known in general.

\subsection{Counting automorphic points}

For patched modules constructed in a global automorphic setup, one recovers automorphic forms by quotienting by the augmentation ideal for an action of an algebra usually denoted $S_{\infty}$. In the literature on abstract patching functors, the $S_{\infty}$-structure is often implicit so we give it an additional name here.

\begin{defn}\label{def:uni_norm}
Let $M_\infty$ be a weak patching functor. A {\em uniform normalization} for $M_\infty$ is a regular $\cO$-subalgebra $S_\infty =  \cO\llbracket x_1,\dotsc,x_d\rrbracket \subseteq R_\infty$ such that for all $\tau=(\tau_v)_{v \in S_p}$ and $\lambda=(\lambda_v)_{v \in S_p}$, and all $\cO$-lattices $\latt \subseteq \sigma(\lambda,\tau)$, the $R_\infty$-module $M_\infty(\latt)$ is finite free over $S_\infty$.
\end{defn}

Given $S_\infty$ as in Definition \ref{def:uni_norm} we write $\fa = (x_1,\dotsc,x_d)$ for the augmentation ideal. When $M_\infty$ arises from a global setup, $S_{\infty}$ arises from patching variables. In that case, each $M_\infty(\latt)/\fa M_\infty(\latt)$ is a lattice in a vector space of automorphic forms $M_\infty(\lambda,\tau)/\fa M_\infty(\lambda,\tau)$ (similar to Section \ref{sec:count_modular}). The freeness in Definition \ref{def:uni_norm} then comes from the corresponding statement(s) for these spaces at finite level. 

Motivated by this, we generally interpret $M_\infty(\lambda,\tau)/\fa M_\infty (\lambda,\tau)$ as a space of automorphic forms, and our theorem describes how many such forms there are over components on the local deformation rings in terms of special fiber multiplicities. To prove the theorem, we note the following well-known argument.

\begin{lemma}\label{lem:uni_norm_finite}
Let $M_\infty$ be a weak patching functor and $S_\infty$ be a uniform normalization. Then, for all $\tau=(\tau_v)_{v\in S_p}$ and $\lambda=(\lambda_v)_{v \in S_p}$ such that $M_{\infty}(\lambda,\tau) \neq 0$, the natural inclusion $S_\infty \subseteq R_\infty'(\lambda,\tau)$ makes $R_\infty'(\lambda,\tau)$ a finite and torsion-free $S_\infty$-algebra.
\end{lemma}
\begin{proof}
Choose any $\cO$-lattice $\latt \subseteq \sigma(\lambda,\tau)$.
Since $M_{\infty}(\latt)$ is nonzero and (finite) free over $S_{\infty}$, the action of $S_{\infty}$ on $M_{\infty}(\latt)$ is faithful giving an inclusion $S_{\infty} \hookrightarrow R_\infty'(\lambda,\tau)$.   On the other hand, since  $R_\infty'(\lambda,\tau)$ also acts faithfully on $M_{\infty}(\latt)$, 
\[
R_\infty'(\lambda,\tau) \subseteq \End_{S_\infty}(M_\infty(\latt)).  
\]
It follows that $R_\infty'(\lambda,\tau)$ is a finite and torsion-free $S_\infty$-algebra.
\end{proof}

\begin{thm}\label{thm:wpf_dist_text}
Let $M_\infty$ be a minimal weak patching functor with uniform normalization $S_\infty=\cO\llbracket x_1,\dotsc,x_d\rrbracket$, having augmentation ideal $\fa$. For all $\tau = (\tau_v)_{v \in S_p}$ and $\lambda = (\lambda_{v})_{v \in S_p}$, we have the following.
\begin{enumerate}[label=(\roman*)]
\item \label{thm_part:wpf_dist_text:total}
$\displaystyle \dim_E \left(\frac{M_\infty(\lambda,\tau)}{\fa M_\infty(\lambda,\tau)}\right) = e_{\ovl S_\infty}(\fm_{\ovl S_\infty}, \ovl R_\infty'(\lambda,\tau))$.
\item \label{thm_part:wpf_dist_text:comp}
If every prime of $R_\infty'(\lambda,\tau)$ lying over $\fa$ belongs to a unique irreducible component of $\Spec(R_\infty'(\lambda,\tau))$, then for all $\fP \in \Min(R_\infty'(\lambda,\tau))$, we have
\begin{equation*}
\dim_E \left(\frac{M_\infty(\lambda,\tau)}{(\fa,\fP) M_\infty(\lambda,\tau)}\right) = e_{\ovl S_\infty}(\fm_{\ovl S_\infty}, \ovl R_\infty'(\lambda,\tau)/\fP \ovl R_\infty'(\lambda,\tau)).
\end{equation*}
\end{enumerate}
\end{thm}

\begin{proof} Let $S = S_\infty$ and $R=R_\infty'(\lambda,\tau)$. Choose an $\cO$-lattice $\latt \subseteq \sigma(\lambda,\tau)$ and let $M=M_\infty(\latt)$. If $M=0$, then $R=0$, so (i) is immediate and (ii) is vacuous. We may therefore assume that $M\neq 0$, in which case $M[1/\varpi]\neq 0$ by freeness over $S_\infty$. By minimality and the definition of $R$, the module $M$ has generic rank one over $R$, while the uniform normalization makes $M$ finite free over $S_\infty$. The ring $R$ is also reduced, $\cO$-flat, and equidimensional. Lemma \ref{lem:uni_norm_finite} gives the remaining hypotheses needed in Section \ref{subsec:mult_regular}. Part (i) follows from Proposition \ref{prop:mult_rank}\ref{prop_part:mult_rank:total}, since \[  \rank_{S_\infty}(M) = \rank_{S_\infty,\fa}(M) = \dim_E\left(M_\infty(\lambda,\tau)/\fa M_\infty(\lambda,\tau)\right). \] Similarly, part (ii) follows from Theorem \ref{thm:main_comm_alg}.
\end{proof}

\begin{rmk} \label{rmk:BMgen} Assuming $R^{p}$ is formally smooth, the geometric Breuil--M\'ezard conjecture (\cite{EmertonGee2014Geometric}) gives a representation-theoretic description of the total cycle $\ovl R_\infty(\lambda, \tau)$ in terms of Breuil--M\'ezard cycles. If we wanted a more explicit formula for $\dim_E \left(\frac{M_\infty(\lambda,\tau)}{(\fa,\fP) M_\infty(\lambda,\tau)}\right)$ in terms of low weight data, we would aim to expand the cycle associated with $\ovl R_\infty'(\lambda, \tau)/\fP$ in terms of the Breuil--M\'ezard cycles and then apply 
Proposition \ref{prop:S_mult_R_module_and_R_cycle_are_equal}. However, such an expansion seems to rely on a more general analogue of Theorem \ref{thm:main_cycle_exp}, which is itself not built into the Breuil--M\'ezard conjecture.
\end{rmk}

\begin{rmk}
Assuming $R^p$ is formally smooth, the assumption on $\fa$ in Theorem \ref{thm:wpf_dist_text}\ref{thm_part:wpf_dist_text:comp} is automatic because the crystalline deformation ring $R_{\rbar,\crys}^{\square}(\lambda,\tau)[1/p]$ is formally smooth by \cite[Theorem 3.3.8]{kisin2008potentially}.  We would expect the assumption on $\fa$ to hold quite generally in global contexts, by Theorem \ref{thm:smooth_generic} and Remark \ref{rmk:GL_n_genericity}. 
\end{rmk}

\bibliography{LGE_bibliography}
\bibliographystyle{abbrv}
    
\end{document}